\documentclass[11pt,a4paper]{amsart}
\usepackage{a4wide}
\usepackage{amsmath,amssymb,mathtools}
\usepackage{microtype}
\usepackage[unicode,hidelinks,bookmarksnumbered]{hyperref}
\hypersetup{pdftitle={Hyperbolic periodic orbits and homoclinic dynamics on contact and Finsler spheres},
  pdfauthor={Yuchen Wang},
  pdfsubject={Construction of Kupka--Smale flows with exponential orbit growth},
  bookmarksdepth=2}
\usepackage{bookmark}
\newtheorem{maintheorem}{Theorem}

\newenvironment{claims}
  {\begin{enumerate}}
  {\end{enumerate}}
\newtheorem*{whlconjecture}{Conjecture (Wang--Hu--Long)}
\newtheorem{theorem}{Theorem}[section]
\newtheorem{proposition}[theorem]{Proposition}
\newtheorem{lemma}[theorem]{Lemma}
\newtheorem{corollary}[theorem]{Corollary}
\theoremstyle{definition}
\newtheorem{definition}{Definition}
\newtheorem{example}[theorem]{Example}
\theoremstyle{remark}
\newtheorem{remark}[theorem]{Remark}

\numberwithin{equation}{section}
\allowdisplaybreaks[2]
\newcommand{\R}{\mathbb R}
\newcommand{\C}{\mathbb C}
\newcommand{\Z}{\mathbb Z}
\newcommand{\T}{\mathbb T}
\newcommand{\eps}{\varepsilon}
\newcommand{\ii}{\mathrm i}
\newcommand{\dd}{\mathrm d}
\newcommand{\cq}{\mathcal X}
\newcommand{\II}{\mathrm{II}}
\newcommand{\std}{\mathrm{std}}
\newcommand{\can}{\mathrm{can}}
\newcommand{\F}{F_\rho}
\newcommand{\Sig}{\Sigma_\rho}
\DeclareMathOperator{\Sp}{Sp}
\DeclareMathOperator{\spa}{\mathfrak{sp}}
\DeclareMathOperator{\Sym}{Sym}
\DeclareMathOperator{\spec}{spec}
\DeclareMathOperator{\diag}{diag}
\DeclareMathOperator{\tr}{tr}
\DeclareMathOperator{\Fix}{Fix}
\DeclareMathOperator{\dist}{dist}
\DeclareMathOperator{\sgn}{sgn}

\newcommand{\minus}{\sigma_{\min}}
\newcommand{\norm}[1]{\lVert #1\rVert}
\newcommand{\op}[1]{\lVert #1\rVert_{\mathrm{op}}}
\newcommand{\un}[1]{\lVert #1\rVert_{\infty}}
\newcommand{\one}[1]{\norm{#1}_{C^1}}
\newcommand{\two}[1]{\norm{#1}_{C^2}}
\newcommand{\arx}[1]{\href{https://arxiv.org/abs/#1}{arXiv:#1}}
\newcommand{\D}{\mathcal D}
\newcommand{\Pset}{\mathcal P}
\newcommand{\Rset}{\mathcal R}
\newcommand{\intr}{\operatorname{int}}
\newcommand{\supp}{\operatorname{supp}}
\newcommand{\pitch}{\mathrel{\pitchfork}}
\newcommand{\hent}{h_{\rm top}}
\newcommand{\Ws}{W^s}
\newcommand{\Wu}{W^u}
\newcommand{\rint}{\operatorname{relint}}
\title[Hyperbolic orbits and homoclinic dynamics]{Hyperbolic periodic orbits and homoclinic dynamics\\ on contact and Finsler spheres}
\author{Yuchen Wang}
\address{School of Mathematics, Tianjin Normal University, Tianjin, China}
\email{wangyuchen@mail.nankai.edu.cn}
\date{}
\begin{document}
\begin{abstract}
For $n\ge2$ we construct a strictly convex $C^2$ hypersurface in
$\R^{2n}$ and a nonreversible strongly convex $C^2$ Finsler metric
on $S^n$. Both the Reeb and geodesic flows are Kupka--Smale.
Every closed orbit is hyperbolic and has a transverse homoclinic
orbit. This disproves the original stability conjecture in every even
ambient dimension at least six. Both flows have positive topological
entropy and exponentially many simple orbits of period at most $T$
as $T\to\infty$. In each modified tube the first return realizes
every positive integer as a minimal period. On a compact hyperbolic
set it is conjugate to a mixing subshift of finite type, giving
exponentially many cycles of each sufficiently large minimal period.
We use a sharp dimension-independent estimate for symplectic returns
and local Hamiltonian perturbations. The induction preserves short closed
orbits and their linearized returns, while a separate displacement estimate
excludes unwanted periodic points in the limit. The regularity of the
resulting examples is $C^2$. We can arrange that all multipliers
tend to one along a sequence of cycles of prime return period.
\end{abstract}
\maketitle
\markboth{YUCHEN WANG}
         {HYPERBOLIC ORBITS AND HOMOCLINIC DYNAMICS}

\tableofcontents

\section{Introduction and main results}\label{sec:intro}

\subsection{The standard contact sphere and convex hypersurfaces}
Let $n \geq 2$ be a given integer. A \emph{contact form} on a $(2n-1)$-manifold $M$
is a one-form $\alpha$ for which $\alpha\wedge(d\alpha)^{n-1}$
is nowhere zero. The kernel $\xi=\ker\alpha$ is the associated
contact structure. On $\C^n=\R^{2n}$, with $z_j=x_j+\ii y_j$, denote by
\[
  \lambda_0=\tfrac12\sum_{j=1}^n(x_j\,dy_j-y_j\,dx_j),\qquad
  \omega_0=d\lambda_0=\sum_{j=1}^n dx_j\wedge dy_j .
\]
The \emph{standard contact sphere} is $(S^{2n-1},\xi_{\std})$,
where $\alpha_{\std}=\lambda_0|_{S^{2n-1}}$ and
$\xi_{\std}=\ker\alpha_{\std}$. We consider contact forms
$f\alpha_{\std}$ with $f>0$ on this fixed sphere.

A \emph{convex hypersurface} here is the $C^2$ boundary $\Sigma$
of a bounded convex domain $U\subset\R^{2n}$. We call $\Sigma$
\emph{strictly convex} if it contains no nontrivial line segment, following from positive definiteness of the second fundamental form. Up to a suitable translation we  assume that $0\in U$.
If $\nu(z)$ is the outward unit normal at $z\in\Sigma$, the origin
lies strictly on the inner side of the supporting hyperplane at
$z$, so $\langle z,\nu(z)\rangle>0$. The radial vector field $Y(z)=z/2$
is transverse to $\Sigma$, and $\iota_Y\omega_0=\lambda_0$ gives
\[
  \left.(\iota_Y\omega_0^n)\right|_\Sigma
          =n\,\alpha_\Sigma\wedge(d\alpha_\Sigma)^{n-1},         \qquad \alpha_\Sigma=\lambda_0|_\Sigma .
\]
Hence $\alpha_\Sigma$ is contact. Each ray from the origin meets
$\Sigma$ once, and transversality gives a $C^2$ radial parametrization
$\iota(u)=r(u)u$ satisfying
\[
\iota^*\alpha_\Sigma=r^2\alpha_{\std}.
\]
The geometry of a convex hypersurface determines a
contact form on the standard contact sphere.

\subsection{Closed Reeb orbits and their linearized returns}
The \emph{Reeb vector field} $R_\alpha$ of a contact form $\alpha$
is determined by
\[
              \alpha(R_\alpha)=1,\qquad \iota_{R_\alpha}d\alpha=0 .
\]
A \emph{closed Reeb orbit} of period $T>0$ is a map
$\gamma\colon\R/T\Z\to M$ satisfying $\dot\gamma=R_\alpha(\gamma)$.
It is \emph{simple} if $T$ is the minimal positive period. Two orbits are \emph{geometrically distinct} if their images are distinct.

On $\Sigma$ the characteristic line at $z$ is
$\ker(\omega_0|_{T_z\Sigma})=\R J\nu(z)$, where $J$ denotes multiplication by $\ii$. Since
$\lambda_0(J\nu(z))=\langle z,\nu(z)\rangle/2$, we have
\[
                    R_{\alpha_\Sigma}(z)
                =\frac{2J\nu(z)}{\langle z,\nu(z)\rangle}.
\]
Thus the closed integral curves of the characteristic line field,
called \emph{closed characteristics}, are precisely the closed Reeb
orbits up to orientation-preserving reparametrization, with the
orientation given by $J\nu$. The radial identification above
preserves the Reeb time for the pulled-back form.

Let $\varphi_t$ be the Reeb flow and $x=\gamma(0)$ a point of a
simple closed orbit of period $T$. The flow preserves $\alpha$, so
\[
        P_\gamma=D\varphi_T(x)|_{\xi_x}\in\Sp(\xi_x,d\alpha_x).
\]
Projection along $R_\alpha$ identifies the derivative of the
Poincar\'e return on a transverse section with $P_\gamma$.
Indeed, the derivative of the return time contributes only a
multiple of $R_\alpha(x)$, as in \eqref{eq:geo10}. The $2n-2$
eigenvalues of $P_\gamma$, counted with algebraic multiplicity,
are the \emph{multipliers} of $\gamma$.

A closed orbit is \emph{hyperbolic} if none of its 
multipliers has modulus one and \emph{elliptic} if all of them
have modulus one. Ellipticity allows repeated multipliers and
nontrivial Jordan blocks. The $k$th iterate has return
$P_\gamma^k$, so every iterate of a hyperbolic orbit is hyperbolic.
In contact dimension three the two multipliers form a reciprocal
pair, and every closed orbit is either hyperbolic or elliptic.
In higher dimensions a return can have multipliers both on and
off the unit circle. Such an orbit is of neither type.

To compare with the Hamiltonian formulation, write $\Sigma$ as
a regular level of an autonomous $C^2$ Hamiltonian $H$ with
outward gradient. Then $X_H=J\nabla H$ is a positive multiple
of $R_{\alpha_\Sigma}$. The linearized Hamiltonian flow over one
circuit preserves the flag
\[
           \R X_H(x)\subset T_x\Sigma\subset T_x\R^{2n}.
\]
It fixes the flow direction and acts trivially on
$T_x\R^{2n}/T_x\Sigma$ by conservation of $H$. Its action on
$T_x\Sigma/\R X_H(x)$ is conjugate to $P_\gamma$, since the two
flows have the same section return. Thus the Hamiltonian
monodromy has two additional multipliers equal to $1$, which does not affect the ellipticity.

Ekeland~\cite{Ek} raised the question of whether a convex Hamiltonian
system could admit an energy level without elliptic periodic orbits.
The existence of at least one elliptic closed characteristic on every
compact strictly convex $C^2$ hypersurface was subsequently referred
to as the \emph{stability conjecture} by Long~\cite[\S9, p.~30]{Long08}.
A more refined conjectural picture concerning both the multiplicity
and stability of closed characteristics was proposed by Wang, Hu and
Long~\cite[Conjectures~1.5 and~1.6]{WHL07}. Their two conjectures can
be combined as follows.
\begin{whlconjecture}
For $n\ge2$, every compact strictly convex $C^3$ hypersurface
$\Sigma\subset\R^{2n}$ carries either
\begin{enumerate}
\item exactly $n$ geometrically distinct closed characteristics, all
of which are irrationally elliptic, or
\item infinitely many geometrically distinct closed characteristics.
\end{enumerate}
\end{whlconjecture}
Here irrational ellipticity is understood in the sense of
\cite[discussion preceding Conjecture~1.6]{WHL07}, with the
trivial Hamiltonian block separated from the $n-1$ rotation
blocks of irrational angle in the symplectic normal form.

Long~\cite{Long00} proved that if a compact strictly convex $C^2$ hypersurface in $\R^4$ carries exactly two geometrically distinct closed characteristics, then both are elliptic.
In $\R^{2n}$ Long and Zhu~\cite[Theorem~1.2]{LZ} proved the existence of at least one elliptic closed characteristic under two additional hypotheses. The hypersurface has nowhere vanishing
Gaussian curvature and carries only finitely many geometrically distinct closed characteristics.

Shibata~\cite{Sh} gave a counterexample to the original $C^2$
stability conjecture in $\R^4$
($n=2$). His strictly convex $C^2$ hypersurface has positively definite second fundamental form, yet every closed Reeb orbit is hyperbolic. Radial pullback gives the corresponding flow on the standard contact $3$-sphere.

In this paper we extend Shibata's construction to every $n\ge3$.
Theorem~\ref{th:existence}\textup{(i)} disproves the original stability
conjecture in every even ambient dimension $2n\ge6$. At $C^2$
regularity it exhibits the alternative of infinitely many orbits.
Our argument makes no assertion at $C^3$ regularity. In our
examples all closed characteristics are
hyperbolic and the second fundamental form is positively definite.
Thus the theorem of Long and Zhu forces infinitely many geometrically
distinct closed characteristics. Recent results of \c{C}ineli, Ginzburg,
G\"urel and Mazzucchelli \cite{CGGM} for dynamically convex Reeb flows
also relate the presence of a hyperbolic closed orbit to infinite
multiplicity under their hypotheses. Here the construction controls the
linearized return at every closed orbit and supplies transverse homoclinic
orbits and quantitative growth. Moreover, Theorem~\ref{th:counts}
gives an exponential lower bound for their number as a function of the
period. Theorem~\ref{th:existence}\textup{(ii)} gives a parallel
construction on the unit cotangent bundle of $S^n$. In both settings
every closed orbit has a transverse homoclinic orbit.

\subsection{Transversality, entropy and the main existence theorem}
For submanifolds $A,B\subset M$ we write $A\pitch B$ if
$T_zA+T_zB=T_zM$ at every $z\in A\cap B$. For a hyperbolic
closed orbit $\gamma$ of a flow $\varphi$, let $\Ws_\varphi(\gamma)$
and $\Wu_\varphi(\gamma)$ be the stable and unstable manifolds of
the orbit. They consist of points $x$ for which
$\dist(\varphi_t(x),\gamma)\to0$ as $t\to+\infty$ and
$t\to-\infty$, respectively.

\begin{definition}[Kupka--Smale condition]\label{def:KS}
A nonsingular $C^1$ flow $\varphi$ on $M$ is \emph{Kupka--Smale}
if every closed orbit is hyperbolic and
\[
               \Wu_\varphi(\gamma)\pitch\Ws_\varphi(\gamma')
                       \quad\text{in }M
\]
for every ordered pair of closed orbits $\gamma,\gamma'$, including
$\gamma=\gamma'$.
\end{definition}

Here $M$ is the energy level. A \emph{transverse homoclinic orbit}
to $\gamma$ is an orbit off $\gamma$ along which $\Wu_\varphi(\gamma)$
and $\Ws_\varphi(\gamma)$ meet transversely. In our setting their
tangent spaces intersect precisely in the flow direction.

\begin{definition}[Topological entropy]\label{def:entropy}
Let $P$ be a continuous map and $\varphi$ a continuous flow on
a compact metric space $(X,\dist)$. For $\eps>0$, $m\in\mathbb N$
and $T>0$, let $s_P(m,\eps)$ and $s_\varphi(T,\eps)$ denote the
largest cardinalities of $(m,\eps)$-separated sets for $P$ and
$(T,\eps)$-separated sets for $\varphi$, respectively. Separation
means that any distinct points $x,y$ of the set satisfy the
corresponding inequality
\[
   \max_{0\le i<m}\dist(P^i x,P^i y)>\eps,\qquad
   \max_{0\le t\le T}\dist(\varphi_t x,\varphi_t y)>\eps .
\]
The \emph{topological entropies} per iterate and per unit time are
\[
   \hent(P)=\lim_{\eps\downarrow0}\limsup_{m\to\infty}
                         \frac{\log s_P(m,\eps)}{m},\qquad
   \hent(\varphi)=\lim_{\eps\downarrow0}\limsup_{T\to\infty}
                         \frac{\log s_\varphi(T,\eps)}{T}.
\]
\end{definition}

We use natural logarithms. To see that
$\hent(\varphi)=\hent(\varphi_1)$, fix $\eps>0$. Uniform continuity on $[0,1]\times X$ gives
$\delta>0$ with $s_{\varphi_1}(m,\eps)\le s_\varphi(m,\eps)
\le s_{\varphi_1}(m,\delta)$ for all integers $m\ge1$.
For $m\le T<m+1$, monotonicity in time bounds $s_\varphi(T,\eps)$
between $s_\varphi(m,\eps)$ and $s_\varphi(m+1,\eps)$, giving the
same exponential growth rate.

Throughout this paper, a $C^2$ Finsler metric $F\colon TS^n\to[0,\infty)$ is
positively homogeneous of degree one in each fiber, positive and $C^2$
off the zero section, and strongly convex. The last condition implies that the fundamental tensor
\[
 g_{x,v}=\tfrac12 D^2_{vv}(F^2)(x,v)
\]
is positively definite on $T_xS^n$ for every $v\in T_xS^n\setminus\{0\}$.
Nonreversibility means that $F(x,v)\ne F(x,-v)$ for some $(x,v) \in TS^n$.

\begin{maintheorem}\label{th:existence}
For each $n\ge2$ there exist
\begin{claims}
\item a bounded strictly convex domain $U\subset\R^{2n}$ containing
the origin, with $C^2$ boundary and positive definite second fundamental form,~and
\item a nonreversible strongly convex $C^2$ Finsler metric $F$ on $S^n$.
\end{claims}
The Reeb flow of $\lambda_0|_{\partial U}$ and the unit-speed
geodesic flow of $F$ are Kupka--Smale. Every closed orbit is hyperbolic and admits a transverse homoclinic orbit. Each flow $\varphi$ has infinitely many simple closed orbits and satisfies $\hent(\varphi)>0$.
In \textup{(i)} radial pullback gives a $C^2$ contact form
defining $\xi_{\std}$ with the same properties.
\end{maintheorem}

\begin{remark}
The ball model of Proposition~\ref{prop:local} also underlies the
construction in the companion manuscript~\cite{PB}. Let
$\pi\colon P\to(B^{2d},\omega)$ be a prequantization circle bundle
over a closed connected integral symplectic manifold, $d\ge1$,
with period-one connection form $\lambda$ and $d\lambda=\pi^*\omega$.
By \cite[Theorem~A]{PB}, there is a positive $C^2$ function $g$
such that the Reeb flow of $\lambda/g$ is Kupka--Smale, has
positive entropy and admits a transverse homoclinic orbit at
every closed orbit. Any prescribed fiber can be made the unique
shortest closed orbit. If the base admits a Hamiltonian circle
action with isolated fixed points, the construction in
\cite[Theorem~B]{PB} gives exponential growth of simple closed
orbits in every free homotopy class in each tube over a fixed point.
\end{remark}

For \textup{(i)} we perturb an irrational ellipsoid near its
coordinate axes. The construction also applies when $n=2$,
recovering Shibata's conclusion in $\R^4$ and giving the stated
homoclinic intersections. For \textup{(ii)} let $F^*$ denote
the dual norm. The Legendre transform identifies the unit-speed
geodesic flow with the Reeb flow of the canonical form on
\[
           S_F^*S^n=\{(x,p)\in T^*S^n:F^*(x,p)=1\}.
\]
We perturb a Katok co-sphere \cite{Zi} near its closed Reeb orbits.
Lemma~\ref{lem:vertical} verifies strong convexity in the cotangent fibers.

In either flow the stable and unstable manifolds of a closed orbit have dimension $n$. On a transverse section their traces have
dimension $n-1$, so a transverse intersection there lifts to a
one-dimensional intersection on the energy level.

\subsection{Symbolic dynamics and orbit growth}
We count simple Reeb orbits and oriented prime unit-speed geodesics
up to time translation. Write $T(\gamma)$ for the minimal period of
$\gamma$, equal to its length in the geodesic case, and $N(T)$ for
the number with $T(\gamma)\le T$.

In each construction the closed orbits lie in finitely many
pairwise disjoint invariant tubes. In a tube $V$ the section $S_V$
is a ball in $\C^d$, $d=n-1$. Its first return $P_V$ preserves
the disks cut out by the complex coordinate lines. Let $P_m(V)$
count simple orbits having exactly $m$ section crossings during one
minimal period. This integer is the minimal period of the return cycle.

For $L\ge2$ let $\sigma$ be the left shift, $(\sigma\alpha)_j=\alpha_{j+1}$,
on the space
\[
 X_L=\{\alpha\in\{0,1,\ldots,d\}^{\Z}:
  \ \alpha_i\alpha_j\ne0,\ i\ne j\ \Longrightarrow\ |i-j|\ge L\}.
\]
Thus consecutive nonzero symbols are separated by at least $L-1$
zeros. This is a two-sided subshift of finite type, since membership
is determined by the allowed blocks of length $L$. It is topologically
mixing, since any two admissible words can be joined by an arbitrary
number of zeros greater than or equal to $L-1$.

The exponential bounds below and the positivity of entropy in
Theorem~\ref{th:existence} come from the same conjugacy. Entropy
measures the separation of orbits, which need not close.
Here prime periodic words of each sufficiently large length
give the bounds in each tube. See Remark~\ref{rem:entropy} for the
distinction.

\begin{maintheorem}[Symbolic dynamics and orbit growth]\label{th:counts}
For the examples of Theorem~\ref{th:existence} there is an integer
$L\ge2$ such that in every tube $V$ the return $P_V$ has a compact
hyperbolic invariant set $K_V\subset\intr S_V$ and a homeomorphism
\[
   \Theta_V\colon X_L\longrightarrow K_V,\qquad
   P_V\circ\Theta_V=\Theta_V\circ\sigma .
\]
The point $\Theta_V(\alpha)$ lies on the $\ell$th coordinate disk
if and only if $\alpha\in\{0,\ell\}^{\Z}$. The flow on the union
of the orbits through $K_V$ is topologically conjugate to the
suspension of $\sigma$ with roof function $\tau_V(\alpha)$ equal
to the first return time of $\Theta_V(\alpha)$.
The following assertions hold.
\begin{claims}
\item Each flow has a unique shortest closed orbit up to time
translation. In every tube $V$ one has $P_1(V)=1$,
$P_m(V)\ge n-1$ for $m\ge2$, and $P_m(V)\ge2(n-1)$ for odd $m\ge3$.
\item There are constants $A,h,A_0,h_0>0$ such that
\[
  \begin{aligned}
   P_m(V)&\ge A_0 e^{h_0m} &&\text{for all sufficiently large $m>0$ in every tube},\\
   N(T)&\ge A e^{hT} &&\text{for all sufficiently large $T>0$}.
  \end{aligned}
\]
For each $0<\delta<1$, the number of simple orbits in each tube
with $(1-\delta)T\le T(\gamma)\le T$ also grows at least
exponentially in $T$.
\item If $n\ge3$, all the exponential lower bounds in
\textup{(ii)} hold even when we count only orbits whose section
points avoid every coordinate disk.
\end{claims}
\end{maintheorem}

The simple closed orbits in this suspension correspond bijectively
to prime periodic words modulo cyclic shift. If $\alpha$ has
minimal shift period $m$, the corresponding orbit $\gamma$ has $m$
crossings and period
\[
                    T(\gamma)=\sum_{j=0}^{m-1}\tau_V(\sigma^j\alpha).
\]
All its crossings avoid the coordinate disks if and only if
$\alpha$ contains two distinct nonzero symbols.

For a tube of central period $c$ we can control the mean time per
crossing. Given $\eps>0$, exponentially many orbits with exactly
$m$ crossings satisfy
\[
                    \left|T(\gamma)/m-c\right|<\eps
\]
for every sufficiently large $m$ by Corollary~\ref{cor:mean}.
Taking $m=\lfloor T/(c+\eps)\rfloor$ with $\eps$ small gives
the bound in the relative time interval of \textup{(ii)}.

For \textup{(iii)} it suffices to count orbits in this suspension.
To obtain the homoclinic conclusion of
Theorem~\ref{th:existence} for \emph{every} periodic orbit outside
the disks, we construct and preserve a connection for each newly
encountered cycle. On each disk, transversality excludes branch
connections and allows us to apply the genus-zero theorem of
Oliveira and Contreras~\cite{OC}.

\subsection{The local problem}
Put $d=n-1$, $\T=\R/\Z$, and let $D$ be the closed unit ball in
$\C^d$. We use $J(x,y)=(-y,x)$ in each coordinate plane and
$\iota_{X_H}\omega_0=-d_wH$, where $\omega_0=d\lambda_0$.
Let $f_H$ denote the time-one map of
\[
             \dot w=J\nabla_w H(t,w).
\]
Throughout the local construction a period is a positive integer
iterate of this map. A simple cycle of minimal period $q$ consists of
$q$ points. A fixed point of an iterate is nondegenerate if its
derivative has no eigenvalue $1$. All matrix norms are Euclidean
operator norms. The $C^k$ norm is the maximum of the sup norms of
the function and its derivatives through order $k$.
We write $\Psi_H^{t,s}$ for the evolution from time $s$ to
time $t$, so $f_H=\Psi_H^{1,0}$. On the real vector space
$\omega_0(v,w)=\langle Jv,w\rangle$. Put
$D_\ell=D\cap\C e_\ell$ and $\D=\bigcup_{\ell=1}^d D_\ell$.

For the section maps we use the following convention. A periodic
point $a$ of minimal period $q$ of a diffeomorphism $f$ is
\emph{hyperbolic} if $D(f^q)_a$ has no eigenvalue of modulus one.
Write $\Ws_f(a)$ and $\Wu_f(a)$ for the stable and unstable
manifolds of $a$ as a fixed point of $f^q$. The map is
\emph{Kupka--Smale} if every periodic point is hyperbolic and
$\Wu_f(a)\pitch\Ws_f(b)$ for every ordered pair of periodic points,
including phases of the same cycle. For a restriction to $D_\ell$
we take these manifolds and their transversality in $D_\ell$.

\begin{proposition}\label{prop:local}
Given $\beta_1,\ldots,\beta_d\in(3/4,4/3)\setminus\mathbb Q$,
there exists $H\in C^2(\T\times D)$ with
\begin{equation}\label{eq:local}
 H(t,w)=H_\beta(w):=\pi\sum_{j=1}^d\beta_j|w_j|^2
       \quad(|w|\ge4/5),\qquad D_w^2H\ge\frac{7\pi}{30}I .
\end{equation}
The flow preserves each coordinate disk. The map $f=f_H$ and
each restriction $f|_{D_\ell}$ are Kupka--Smale. For every $t$,
$H(t,0)=0$ and $\nabla_wH(t,0)=0$. The origin is the unique
fixed point of $f$, with a negative hyperbolic pair on
each disk. There is exactly one two-cycle on each disk and
none elsewhere. For each periodic phase $a$, $\Wu_f(a)$ and
$\Ws_f(a)$ meet transversely at some $z\ne a$. When $a\in D_\ell$
such an intersection can be taken in that disk, transverse
also in the disk.

Each disk contains cycles of all minimal periods, with at least
two of each odd minimal period greater than one and exponentially
many of each sufficiently large minimal period. For $d\ge2$ a
compact invariant hyperbolic set in $D\setminus\D$ has the
same exponential lower bound for all sufficiently large minimal
periods.
\end{proposition}
For $0<r_0<1$, a region $\{w\in D:r_0\le|w|\le1\}$ is called a
\emph{collar neighborhood} of $\partial D$, or simply a \emph{collar}.
By \eqref{eq:local}, $H$ agrees with $H_\beta$ on the collar with $r_0=4/5$.
Irrationality of each frequency suffices to exclude periodic
points on this collar. We impose no joint rational independence
condition on the $\beta_j$.

There is also a choice of the construction in which a sequence
of simple cycles has strictly increasing prime minimal periods and all multipliers tend to $1$. Proposition~\ref{prop:ind} prescribes
the linearized returns on these cycles. For $d\ge2$ they may all be chosen outside $\D$.

The returns in Shibata's construction lie in $\Sp(2,\R)$. In $\Sp(2n-2,\R)$ several pairs of multipliers on the unit circle can coexist with expanding and contracting directions.
For a nondegenerate return of period $q$, Lemma~\ref{lem:linear}
deforms the coefficient of the variational equation to give a hyperbolic return. The deformation avoids the multiplier $1$ and has operator norm cost strictly less than $\pi/q$.
Proposition~\ref{prop:sharp} shows that the constant $\pi$ is optimal as a uniform bound, even in each given dimension.

The remainder of this paper is organized as follows: Section~\ref{sec:hamiltonian} proves this estimate, localizes the
deformation and constructs the initial model. Section~\ref{sec:transverse}
treats nondegeneracy of returns, transversality of invariant manifolds
and the construction of homoclinic points. In Section~\ref{sec:limit}
we combine these perturbations, pass to a common limit and prove
Proposition~\ref{prop:local}. Section~\ref{sec:geometry} gives both
geometric applications and proves Theorems~\ref{th:existence}
and~\ref{th:counts}. Appendix~\ref{sec:variants} examines which
convexity conditions depend on the embedding.

\section{Hamiltonian perturbations and the initial model}\label{sec:hamiltonian}

The induction will use a perturbation supported near a finite
collection of periodic trajectories. We first estimate the change
of the variational equation along one trajectory. We then implement
the paths for all trajectories simultaneously, controlling the second derivative and excluding new orbits below the period cutoff.

\subsection{A sharp deformation estimate}\label{sec:linear}
Fix $d\ge1$ and $q>0$. Let $J$ be the standard complex structure
on $\R^{2d}$. Write
\[
  \T_q=\R/q\Z,\qquad
  \cq=C^0(\T_q,\Sym(2d,\R)),\qquad
  \un C=\max_{t\in\T_q}\op{C(t)} .
\]
For $C\in\cq$, let $\Phi_C$ be the fundamental solution of
\[
   \dot\Phi_C=JC(t)\Phi_C,\qquad \Phi_C(0)=I .
\]
The monodromy matrix $M(C)=\Phi_C(q)$ is the endpoint of the symplectic
path $\Phi_C\colon[0,q]\to\Sp(2d,\R)$.
We also write $M_q(C)$ when the period needs to be specified.
For a smooth coefficient $A$ with $1\notin\spec M(A)$, call a
jointly smooth path of symmetric perturbations $B(u,t)$,
$q$-periodic in $t$, \emph{admissible} if $B_0=0$,
$1\notin\spec M(A+B_u)$ throughout and $M(A+B_1)$ is hyperbolic.
Here $B_u=B(u,\cdot)$. Define its cost to be $\sup_{0\le u\le1}\un{B_u}$
and let $c(A)$ be the infimum of the costs of admissible paths.

\begin{lemma}\label{lem:linear}
With the maximum of the empty set interpreted as zero, one has
\begin{equation}
 c(A)\le r(A):=\frac1q\max_{\lambda\in\spec M(A)\cap S^{1}}
           \arccos(-\operatorname{Re}\lambda)<\frac{\pi}{q}. \label{eq:lin2}
\end{equation}
In particular there is an admissible path satisfying
\begin{equation}
 \begin{aligned}
 &B_0=0,\qquad \sup_{0\le u\le1}\un{B_u}<\pi/q,\\
 &1\notin\spec M(A+B_u)\quad (0\le u\le1),\\
 &\spec M(A+B_1)\cap S^1=\varnothing .
 \end{aligned} \label{eq:lin1}
\end{equation}
\end{lemma}
\noindent For an upper unit multiplier $e^{\ii\theta}$, the angle in
\eqref{eq:lin2} is $\pi-\theta$. The estimate extends the planar
deformation of \cite[Lemma~3.1]{Sh}. A single scalar perturbation
cannot in general move all pairs towards $-1$. Indeed,
for $q=1$ the matrix $\diag(\delta I_2,-2\delta I_2)$,
$0<\delta<\pi/4$, acquires a multiplier $1$ in one of the two
planes before the other angle reaches $\pi$ in absolute value.
We shall prescribe the velocities of the individual eigenvalues.

\subsubsection*{The initial perturbation}
If $\un C,\un{C'}\le R$, the integral equation and variation of constants give
\begin{equation}
 \op{M(C')-M(C)}\le q e^{qR}\un{C'-C}. \label{eq:lin3}
\end{equation}
Indeed, the two propagators on $[t,q]$ and $[0,t]$ have norms at most
$e^{(q-t)R}$ and $e^{tR}$. The monodromy is symplectic since $JC$ is
Hamiltonian. Spectral continuity and compactness of $S^1$ imply that
$r$ in \eqref{eq:lin2} is upper semicontinuous. To see this, take a
sequence of maximizing unit multipliers and pass to a convergent subsequence.
Its limit is a unit multiplier of the limiting matrix. If the limiting
spectrum misses $S^1$, all nearby spectra also miss it.

For $L\in\spa(2d,\R)$ choose a smooth real $\zeta$ on $[0,q]$, equal to zero near $0$ and to one near $q$. Put
\begin{equation}
 E_C(L)(t)=-\zeta'(t)J\Phi_C(t)L\Phi_C(t)^{-1}. \label{eq:lin4}
\end{equation}
The conjugate of $L$ is Hamiltonian, so $E_C(L)$ is real symmetric.
It vanishes near the marked points and extends periodically. Differentiating
$\Phi_C(t)\exp(\zeta(t)L)$ gives the fundamental solution and its endpoint
\[
 \Phi_{C+E_C(L)}(t)=\Phi_C(t)e^{\zeta(t)L},
 \qquad M(C+E_C(L))=M(C)e^L .
\]
Moreover,
\[
 \un{E_C(L)}\le \un{\zeta'}\max_{0\le t\le q}
       \big(\op{\Phi_C(t)}\op{\Phi_C(t)^{-1}}\big)\op L .
\]
This estimate depends on $C$. At each use we fix $C$ first
and take $L$ arbitrarily small. For a continuous $C$ the fundamental solution is $C^1$ in time, which suffices until the final smoothing step.

Fix $\eta>0$. Matrices with simple complex spectrum are dense in the
real symplectic group. Indeed the discriminant is real analytic and
nonzero on a symplectic diagonal matrix with distinct positive reciprocal
entries. The group is connected by polar decomposition. For completeness,
if $S$ is symplectic, $P=S^TS$ is positive symplectic and $J^{-1}PJ=P^{-1}$,
so all $P^a$ are symplectic by functional calculus. Thus $SP^{-a/2}$,
$0\le a\le1$, deforms $S$ to the orthogonal symplectic group, which
is isomorphic to the connected group $U(d)$.

The exponential is locally invertible at zero in the Lie algebra. By
density choose $L$ so small that $A_0=A+E_A(L)$ has simple monodromy
and
\begin{equation}
 \un{A_0-A}<\eta,\qquad r(A_0)\le r(A)+\eta. \label{eq:lin5}
\end{equation}
The entire segment $A+E_A(uL)$ avoids the multiplier $+1$ by \eqref{eq:lin3}.
A simple symplectic spectrum cannot contain $+1$ or $-1$, by the pairing
argument below. If $M(A_0)$ is already hyperbolic, this first segment
suffices.

\subsubsection*{A diagonal prescription in a moving basis}
For a coefficient $C$ with simple monodromy, let $e_j$ be an ordered
complex eigenbasis with eigenvalues $\lambda_j$. Write $\bar j$ for
the conjugate label and $j^\vee$ for the reciprocal label. Set
\[
 a_j(t)=\Phi_C(t)e_j,\quad F(t)=[a_1(t)\ \cdots\ a_{2d}(t)],\quad
 d_j(X)=(F(t)^{-1}XF(t))_{jj}.
\]
This diagonal is computed in the generally nonorthogonal moving basis.
Let $\omega(x,y)=-x^TJy$ denote the \emph{complex bilinear} symplectic
pairing. Symplecticity gives
$\omega(a_j,a_k)=\omega(e_j,e_k)=\lambda_j\lambda_k\omega(e_j,e_k)$.
Nondegeneracy forces a unique nonzero pairing for each $a_j$, with
$a_{j^\vee}$. In particular a self-reciprocal eigenvalue is impossible
in a simple spectrum since the form is alternating.

Fix real $v_j$ with $v_{\bar j}=v_{j^\vee}=-v_j$ and set $V=\max_j|v_j|$.
For $W_j=\operatorname{span}_{\C}(a_1,\ldots,a_j)$ let $\Pi_j$ be the
\emph{Hermitian orthogonal} projection onto $W_j$, with $\Pi_0=0$.
Define
\begin{equation}
             D=\sum_{j=1}^{2d}\ii v_j(\Pi_j-\Pi_{j-1}). \label{eq:lin6}
\end{equation}
The differences are mutually orthogonal projections summing to $I$,
so $\op D=V$. Moreover $Da_j-\ii v_j a_j\in W_{j-1}$, since $\Pi_k a_j=a_j$
for $k\ge j$ and $\Pi_k a_j\in W_{j-1}$ otherwise. This proves $d_j(D)=\ii v_j$
without a bound on $F^{-1}$. The projections are periodic because $a_j(t+q)=\lambda_j a_j(t)$.

Set
\[
 Z=(D+\overline D)/2,\qquad X^\sharp=J^{-1}X^T J,\qquad
 Y=(Z-Z^\sharp)/2 .
\]
The bar denotes entrywise conjugation. Since $\overline{a_j}$ is a
nonzero multiple of $a_{\bar j}$, we have $d_j(\overline D)=\overline{d_{\bar j}(D)}=\ii v_j$
regardless of ordering or scaling. For every $X$,
\[
 d_j(X^\sharp)\omega(a_{j^\vee},a_j)=\omega(Xa_{j^\vee},a_j)
             = d_{j^\vee}(X)\omega(a_{j^\vee},a_j).
\]
Thus $d_j(Z^\sharp)=-\ii v_j$. As $\sharp$ is an involution, $Y^\sharp=-Y$.
Both conjugation and $\sharp$ preserve the Euclidean operator norm,
so
\begin{equation}
 {\quad Y\in\spa(2d,\R),\quad d_j(Y)=\ii v_j,\quad
          -JY\in\Sym(2d,\R),\quad \op{-JY}\le V.\quad} \label{eq:lin7}
\end{equation}
The projections need not preserve triangularity. The diagonal identities
suffice. In particular \eqref{eq:lin7} contains neither a dimension
factor nor the condition number of $F$.

\begin{example}
In a plane take $P=\diag(k,k^{-1})$, $k\ge1$, and $M=Pe^{\theta J}P^{-1}$,
$0<\theta<\pi$. Requiring a matrix to act by $\pm\ii v$ on the two
1-dimensional invariant eigenspaces gives $vPJP^{-1}$ of norm $|v|k^2$.
If only the diagonal is prescribed, then $Y=2vJ/(k^2+k^{-2})$ works.
Indeed, the diagonal
of $P^{-1}JP$ in the complex eigenbasis of $J$ is $\pm\ii(k^2+k^{-2})/2$.
Allowing the lines to move removes the large factor.
\end{example}

\begin{remark}
For a fixed complex basis $F$, put $G(c)=F\diag(c_1,\ldots,c_{2d})F^{-1}$ and define a linear functional by
\[
             \mathcal L(G(c))=\sum_j c_j\ii v_j .
\]
Then $|\mathcal L(G(c))|\le V\sum_j|c_j|\le V\norm{G(c)}_* $, where
the star on the norm denotes the nuclear norm. For the last inequality,
take a unitary Schur triangularization and multiply by a diagonal unitary
aligning the phases of its diagonal entries. The resulting trace is
$\sum_j|c_j|$ and is bounded by the trace norm. Hahn--Banach and
trace duality give a matrix $D$ with $\op D\le V$ and $\tr(G(c)D)=\mathcal L(G(c))$
for every $c$. This is precisely $d_j(D)=\ii v_j$. Averaging with conjugation
and the symplectic adjoint then gives \eqref{eq:lin7}. The explicit
flag formula \eqref{eq:lin6} also supplies the local regularity needed
in \eqref{eq:lin8}.
\end{remark}

\subsubsection*{On the time-dependent coefficients}
At $A_0$, order the upper unit multipliers $e^{\ii\theta_j}$ by increasing
angle in $(0,\pi)$, followed by their conjugates in corresponding order,
and put all other multipliers last. Assign the \emph{fixed} speeds
\[
 v_j=(\pi-\theta_j)/q\ \text{on the upper semicircle},\qquad
 v_{\bar j}=-v_j,\qquad v_k=0\ \text{off }S^1 .
\]
Then $v_{j^\vee}=-v_j$ and $V=r(A_0)$. We now vary the coefficients while retaining these assigned speeds.

A simple unit multiplier of a real symplectic matrix stays on the circle
locally. Indeed $\lambda$ and $1/\bar\lambda$ would otherwise be two
distinct eigenvalues near the same simple root. Thus the number of
upper unit roots is locally constant and their angle order fixes their
labels. The remaining roots may be ordered arbitrarily since all their
terms in \eqref{eq:lin6} vanish and they occur last.

On this open set of coefficients the map $C\mapsto -JY(C,\cdot)$ is
locally Lipschitz into $\cq$. Fundamental solutions depend locally
Lipschitz continuously in the uniform norm by the argument for \eqref{eq:lin3}.
For a simple eigenvalue, the corresponding 1-dimensional invariant eigenspace
admits a smooth local nonzero section in the matrix variable, obtained by
applying the associated Riesz projection to a fixed vector.
For $F_j=[a_1\ \cdots\ a_j]$,
\[
                  \Pi_j=F_j(F_j^*F_j)^{-1}F_j^* .
\]
The star here is the Hermitian adjoint. For any fixed simple $C$, the
Gram matrices are invertible uniformly on $[0,q]$ by compactness, hence
on a neighborhood of $C$. The fields agree on overlaps because the
flags are independent of eigenvector scaling. This proves local well-posedness
of
\begin{equation}
                 \partial_s C_s=-JY(C_s,\cdot),\qquad C_0=A_0. \label{eq:lin8}
\end{equation}

Write $M=M(C_s)$ and $\Phi=\Phi_{C_s}$. The integral equation for $\Phi$
can be differentiated in $s$ because the coefficient path is $C^1$
in $\cq$. With $\Psi=\partial_s\Phi$ this gives
\[
        \dot\Psi=JC_s\Psi+Y\Phi,\quad \Psi(0)=0,\quad
        \tfrac{d}{dt}(\Phi^{-1}\Psi)=\Phi^{-1}Y\Phi .
\]
Here $J\partial_sC_s=Y$ fixes the sign. Integrating gives
\[
 M^{-1}\partial_sM=\int_0^q\Phi(t)^{-1}Y(t)\Phi(t)\,dt .
\]
Let $\ell_j$ be row $j$ of $F(0)^{-1}$. As in the simple eigenvalue
formula of \cite{GLO}, differentiating $Me_j=\lambda_j e_j$ and applying
$\ell_j$ cancels both eigenvector derivatives. Hence
\begin{equation}
 \frac{\partial_s\lambda_j}{\lambda_j}
   =\ell_j M^{-1}(\partial_s M)e_j
   =\int_0^q d_j(Y(t))\,dt=\ii q v_j . \label{eq:lin9}
\end{equation}
In particular the upper angles are $(1-s)\theta_j+s\pi$. Their differences
are multiplied by $1-s$, their conjugates remain below the real axis,
and all off-circle roots are fixed. No collision occurs for $s<1$.
This argument allows either Krein sign for each unit pair.

\subsubsection*{Continuation and the final collision}
By \eqref{eq:lin7}--\eqref{eq:lin8}, $\un{C_s-C_{s'}}\le V|s-s'|$.
If the maximal solution stopped at $s_*<1$, completeness of $\cq$ would
give a coefficient limit there. By \eqref{eq:lin3} and \eqref{eq:lin9}
its spectrum would be simple with the same ordering of unit roots,
permitting continuation. Thus $C_s$ exists for $0\le s<1$ and has a
uniform limit $C_1$ with
\[
 \un{C_s-A_0}\le V\quad(0\le s\le1),\qquad
 \spec M(C_1)\cap S^1\subseteq\{-1\}.
\]
Only the coefficients need to converge. Neither an eigenbasis at the
collision nor a uniform Lipschitz constant for the vector field near
it is required.

Let $N=M(C_1)$ and $W=\ker(N+I)^{2d}$ over $\R$. The space $W$ is symplectic,
as also follows from the generalized eigenspace pairing in \cite{Gutt}.
Indeed $\omega((N+I)^k x,y)=\omega(x,(N^{-1}+I)^k y)$, and $N^{-1}+I$
is invertible on the other generalized eigenspaces. Thus $W$ is orthogonal
to those spaces and nondegenerate. Its symplectic complement is invariant
and already hyperbolic. If $W=0$, skip this deformation.

There is an $N$-invariant real Lagrangian in $W$. Choose
$0\ne v\in\ker(N+I)$ and put $L_0=\R v$. This is a real
1-dimensional invariant eigenspace for the restriction $N|_{L_0}$.
The full eigenspace $\ker(N+I)$ may have higher dimension.
Since $N$ preserves $L_0$ and the pairing, it preserves
$L_0^\omega$ inside $W$. The induced symplectic map on
$L_0^\omega/L_0$ has only eigenvalue $-1$ whenever the quotient
is nonzero, since $(N+I)^{2d}$ vanishes on $W$. Lift an invariant
Lagrangian from that quotient by induction, starting with the
zero-dimensional case. Its inverse image is isotropic and
has half the dimension of $W$.

In a symplectic basis with this Lagrangian first, for $2m=\dim W$,
\[
 N|_W=\begin{pmatrix}P&Q\\0&P^{-T}\end{pmatrix},\qquad
 L_h|_W=\diag(hI_m,-hI_m),\qquad L_h|_{W^\omega}=0 .
\]
The block form follows from symplecticity and invariance. Since $\spec P=\{-1\}$,
the multipliers of $Ne^{uL_h}$ on $W$ are $-e^{uh}$ and $-e^{-uh}$.
For real $h\ne0$ this path avoids $+1$ and is hyperbolic at $u=1$.
The basis is fixed before $h$ is chosen. By \eqref{eq:lin4}, the family of
fundamental solutions $\Phi_{C_1}(t)e^{u\zeta(t)L_h}$ has monodromy
$Ne^{uL_h}$. For sufficiently small $|h|>0$, the cost of the corresponding
coefficient path relative to $C_1$ is less than $\eta$, even if the
basis is poorly conditioned.

\begin{proof}[Completion of the proof of Lemma~\ref{lem:linear}]
Concatenate the three coefficient paths, reparametrize to $[0,1]$ and
subtract $A$. The resulting continuous perturbation $E$ has $E_0=0$
and $\sup_u\un{E_u}\le r(A)+3\eta$ by \eqref{eq:lin5} and \eqref{eq:lin7}.
Mollify periodically in $t$, then take Bernstein polynomials in $u$.
Both operations are convex averages, preserve symmetry and $E_0=0$,
and converge uniformly without increasing the cost. Take
$3\eta<\pi/q-r(A)$ for the strict estimate. For the resulting
fixed continuous path put
\[
  \gamma=\min\left\{
     \min_{0\le u\le1}\minus(I-M(A+E_u)),
     \min_{|z|=1}\minus(zI-M(A+E_1))\right\}>0 .
\]
All smoothed coefficients and the original family have norm
at most $R=\un A+r(A)+3\eta$. Take the uniform approximation
error below $\gamma/(2qe^{qR})$. By \eqref{eq:lin3} both
singular-value bounds then remain at least $\gamma/2$.
The smooth path is admissible and has cost at most $r(A)+3\eta$.
Sending $\eta$ to zero proves \eqref{eq:lin2} and \eqref{eq:lin1}.
\end{proof}

\subsection{Sharpness of the uniform bound}\label{sub:sharp}
\begin{proposition}\label{prop:sharp}
For $d\ge1$ and $0<\theta<\pi$, the scalar coefficient
$A_\theta(t)=(\theta/q)I_{2d}$ satisfies
\begin{equation}
                   {c(A_\theta)=(\pi-\theta)/q.} \label{eq:lin10}
\end{equation}
\end{proposition}

\begin{proof}
The upper bound follows from \eqref{eq:lin2}, since
$M(A_\theta)=e^{\theta J}$.
Suppose an admissible path costs strictly less than $(\pi-\theta)/q$.
For $C=A_\theta+B_u$ one then has $\un C<\pi/q$ at every $u$. If $M(C)$
had a $-1$ multiplier, a real nonzero solution $x$ would satisfy $x(q)=-x(0)$.
The curve $z=x/|x|$ on the unit sphere obeys
\[
        \dot z=(I-zz^T)JC(t)z,\qquad
        \int_0^q|\dot z(t)|\,dt\le q\un C<\pi .
\]
This is impossible for a path joining antipodes. Thus all monodromies
$M_u$ along the path avoid $-1$. Admissibility also excludes $+1$.

Set
\[
 X_u=(M_u-I)(M_u+I)^{-1},\qquad S_u=-JX_u .
\]
Multiplying $X_u^TJ+JX_u$ on the left by $(M_u+I)^T$ and on the right
by $M_u+I$ gives $2(M_u^T J M_u-J)=0$. Hence $S_u$ is real symmetric.
Since $+1$ is absent, $S_u$ is nonsingular. Direct evaluation gives
\[
              S_0=\tan(\theta/2)I_{2d}>0 .
\]
Continuity forces $S_u>0$ throughout. Thus $X_u=JS_u$ is similar to
the real skew-symmetric matrix $S_u^{1/2}J S_u^{1/2}$. Its spectrum
is purely imaginary, so
\[
             M_u=(I-X_u)^{-1}(I+X_u)
\]
has its entire spectrum on the unit circle. This contradicts hyperbolicity at $u=1$ and proves \eqref{eq:lin10}.
\end{proof}

As $\theta\downarrow0$, the costs in \eqref{eq:lin10} tend to $\pi/q$.
In each fixed dimension the supremum of $c(A)$ over the allowed $A$
equals $\pi/q$. Each $A$ admits a strictly smaller cost. No constant
$C<\pi$ works uniformly in a bound $C/q$. There is no claim of optimality
of \eqref{eq:lin2} for general nonnormal monodromies.

For any admissible path of positive cost, the scaled path $(1-\delta)B_u$
remains admissible for sufficiently small $\delta>0$. This follows
from the two compactness estimates at the end of the proof of Lemma~\ref{lem:linear}.
Thus the positive value in \eqref{eq:lin10} is an infimum and is never
attained.

\begin{example}\label{ex:chord}
For $d=1$, let $A=(a/q)\diag(1,-1)$, $0<a<\pi/2$, and write $R_\alpha=e^{\alpha J}$. The path
\[
          A+B_u=R_{\pi u/2}^{T} A R_{\pi u/2}
\]
has constant hyperbolic monodromy spectrum $\{e^a,e^{-a}\}$ and costs
at most $2a/q<\pi/q$. Its endpoint is $-A$. The straight segment joining
these same endpoints passes through the zero coefficient, with monodromy
$I$. Thus replacing a valid path by its chord requires a separate argument.
The example concerns these endpoints only.
\end{example}

\subsection{Simultaneous localization}\label{sec:loc}
We now realize the coefficient paths by a single perturbation of a
nonlinear Hamiltonian. This is the analogue of \cite[Lemma~3.2]{Sh}
for a finite family of paths. Example~\ref{ex:chord} explains why
it is important to cut off the path parameter itself.

\begin{lemma}\label{lem:localize}
Let $D\subset\R^{2d}$ be the closed unit ball. Let $H$ be smooth on
$\T\times D$, $\T=\R/\Z$, with flow preserving $D$, and let $f_H$ be
the time-one map of $\dot w=J\nabla_w H$. Here $J$ is the orthogonal
complex structure with blocks $J_2(x,y)=(-y,x)$. Fix an integer $N>1$
and a finite family of distinct interior simple orbits of $f_H$. Choose
solution representatives $p_i$ with minimal \emph{integer} periods
\[
                        q_i<N\le 2q_i .
\]
Distinct orbits are counted modulo integer shifts. Let $A_i(t)=D_w^2H(t,p_i(t))$.
Prescribe smooth real symmetric $B_i(u,t)$, $q_i$-periodic in $t$,
such that
\begin{equation}
 B_i(0,t)=0,\qquad
 1\notin\spec M_{q_i}(A_i+B_i(u,\cdot))\quad (0\le u\le1), \label{eq:tube1}
\end{equation}
with the notation of Section~\ref{sec:linear}. Set
\[
 b=\max_{i,u,t}\op{B_i(u,t)},\qquad V=\un{\nabla_w H}.
\]

For every $\eps>0$ there is a smooth $1$-periodic $W$, supported in
arbitrarily small disjoint neighborhoods of the selected closed curves
in $\T\times D$, such that
\begin{align}
 \Fix(f_{H+W}^m)&=\Fix(f_H^m)\qquad(1\le m<N), \label{eq:tube2}\\
 D_w^2W(t,p_i(t))&=B_i(1,t),\qquad \norm W_{C^1}<\eps, \label{eq:tube3}\\
 \un{D_w^2W}&<b+\eps,\qquad \un{D^2W}<(1+V^2)b+\eps. \label{eq:tube4}
\end{align}
All old solutions in \eqref{eq:tube2} keep their parametrizations.
Hyperbolicity at $u=1$ is needed only for the application. In \eqref{eq:tube4}
the last Hessian includes time.
\end{lemma}

\begin{proof}
Use labels $a=(i,j)$, $0\le j<q_i$, and set
\[
  p_a(t)=p_i(t+j),\qquad B_a(u,t)=B_i(u,t+j),\qquad
  A_a(t)=D_w^2H(t,p_a(t)).
\]
An integer shift preserves the equation. Equality of two centers at
any common time would imply equality of the shifted solutions by uniqueness,
contradicting either distinctness of the orbits or minimality of $q_i$.
Thus
\begin{equation}
 \Delta=\min_{0\le t\le1}\min_{a\ne a'} |p_a(t)-p_{a'}(t)|>0 . \label{eq:tube5}
\end{equation}
Use $\Delta=+\infty$ for one branch. The set of centers is permuted
by $t\mapsto t+1$, so \eqref{eq:tube5} holds at every time. The
separation is in a common time slice. Images of the trajectories in
$D$ alone need not be disjoint.

The set $\mathcal P=\bigcup_{1\le m<N}\Fix(f_H^m)$ is compact. Each
selected point is isolated in $\Fix(f_H^{q_i})$ by \eqref{eq:tube1}
at $u=0$. It is absent from the other fixed sets in this union, since
the next multiple $2q_i$ is excluded. Hence the selected points form
a relatively open finite subset of $\mathcal P$. The remainder is compact,
even if some of its orbits are degenerate or occur in families.

Flow this remainder for times in $[0,1]$ in the extended space $\T\times D$.
The resulting compact set misses the selected curves by uniqueness.
It accounts for every time shift of every remaining short solution
because the remainder is invariant under $f_H$. Small enough tubes
miss this set, lie inside the prescribed neighborhoods and avoid the
boundary of $D$.

\smallskip
\noindent\emph{The cutoff.}
Take a smooth $\chi\colon\R\to[0,1]$, equal to $1$ on $(-\infty,-1]$,
equal to $0$ on $[0,\infty)$ and strictly decreasing with $\chi'<0$
on $(-1,0)$. For $L\ge1$ and $0<r<1$, put
\[
 \xi(s)=\chi\!\left(\frac{\log(s/r)}{L}\right)\quad(s>0),
 \qquad \xi(0)=1.
\]
Write $h_a=w-p_a(t)$ and define
\begin{equation}
 W(t,w)=\sum_a \tfrac12 h_a^TB_a\big(\xi(|h_a|),t\big)h_a . \label{eq:tube6}
\end{equation}
The sum is smooth, since the cutoff is constant on $s\le re^{-L}$,
and it is one-periodic by permutation of the summands. For $2r<\Delta$
at most one summand can contribute at a point. Every selected curve
has $W=dW=0$ along it with the prescribed spatial Hessian. The other
old short solutions have a neighborhood on which $W=0$. This proves
the inclusion from right to left in \eqref{eq:tube2} and preserves
the old parametrizations.

\smallskip
\noindent\emph{Derivative estimates.}
For one branch write $F(t,h)=\tfrac12 h^TB(u,t)h$, $s=|h|$, $u=\xi(s)$.
Treat $t,h$ as independent variables here. Write $\chi_k=\un{\chi^{(k)}}$
and $\mathcal B_k=\max\op{\partial_u^k B_a}$ for $k=1,2$, with maxima
over all parameters and labels. For $s>0$ the radial and tangential
eigenvalues of $D^2u$ are $\xi''$ and $\xi'/s$. Thus
\[
  s|Du|\le \chi_1/L,\qquad s^2\op{D^2u}\le \chi_1/L+\chi_2/L^2 .
\]
The complete spatial derivative formulas, with subscripts denoting partial derivatives, are
\begin{align*}
 \nabla_hF &= Bh+\tfrac12(h^TB_u h)\nabla u,\\
 D_h^2F &= B+(B_uh)\otimes\nabla u+\nabla u\otimes(B_uh)\\
 &\hspace{9mm}+\tfrac12(h^TB_{uu}h)\nabla u\otimes\nabla u
               +\tfrac12(h^TB_u h)D^2u .
\end{align*}
In particular the curved path contributes a $B_{uu}$ term. The estimates,
also valid at $s=0$ and outside the support, are
\begin{equation}
 \begin{aligned}
 |\nabla_hF-Bh|&\le \frac{\mathcal B_1\chi_1}{2L}s,\\
 \op{D_h^2F-B}&\le
 \frac{5 \mathcal B_1\chi_1}{2L}+\frac{\mathcal B_1\chi_2+\mathcal B_2\chi_1^2}{2L^2}=:\mathcal E_L .
 \end{aligned} \label{eq:tube7}
\end{equation}
No number of branches appears as a multiplier. The parameters $\mathcal B_1,\mathcal B_2$
may be large and are fixed before $L$.

Set $P(a,v)=v-a\dot p(t)$ and let $\tau(a,v)=a$ for a tangent vector
$(a,v)$ to the time-space cylinder. Here $p$ denotes the chosen branch.
For $W_p(t,w)=F(t,w-p(t))$ the chain rule gives, for vectors $X,Y$,
\begin{align*}
 D^2 W_p[X,Y]={}&D_h^2F[PX,PY]+\tau(X) F_{th}[PY]+\tau(Y) F_{th}[PX]\\
 &+\tau(X)\tau(Y)\big(F_{tt}-\langle\nabla_hF,\ddot p\rangle\big).
\end{align*}
The explicit partials satisfy $\op{F_{th}}\le(\un{B_t}+\un{B_{tu}}\chi_1/(2L))s$
and $|F_{tt}|\le\un{B_{tt}}s^2/2$. Consequently, since $PP^T=I+\dot p\dot p^T$,
\[
 \norm W_{C^1}\le C r,\qquad
 \un{D^2 W}\le (1+V^2)(b+\mathcal E_L)+Cr .
\]
Here and below $C$ may depend on the fixed finite family but is independent
of $r,L$. This proves \eqref{eq:tube3}--\eqref{eq:tube4} for large
$L$ and small $r$. We record a one-sided consequence for the spatial
Hessian. If $A_a+B_a\ge\lambda I$ along every path, the mean value
theorem and \eqref{eq:tube7} give, inside any tube,
\[
  D_w^2(H+W)\ge\big(\lambda-\un{D_w^3H}r-\mathcal E_L\big)I .
\]

\smallskip
\noindent\emph{Exclusion of new periodic points.}
Choose $L$ so $\mathcal E_L<1$. A spatial Lipschitz bound for the full
perturbed vector field, valid on the convex ball independently of $r$
and such $L$, is
\[
 K=\un{D_w^2H}+b+1,\qquad E=e^{KN}.
\]
Suppose a new $m$-periodic solution $w$, $1\le m<N$, exists. It must
meet a support at some $t_0\in[0,m]$. Follow the corresponding \emph{same
lifted branch} $p_a(t)$ for the entire interval, without relabeling
at integer times. Both curves solve the perturbed equation. Their difference
$h=w-p_a$ never vanishes by uniqueness, and
\begin{equation}
  |\dd(\log|h|)/\dd t|\le K,\qquad |h(t)|\le E r\quad(0\le t\le m).
 \label{eq:tube8}
\end{equation}
This estimate applies even after the solution leaves the tube.

Impose $2Er<\Delta$. Each other center is then at distance at least
$\Delta-Er>r$ from $w(t)$, even after $w$ leaves its first tube. Also
$|p_a(m)-p_a(0)|\le2Er$. These two points are centers at time zero
since $m$ is an integer. They must agree. Thus $q_i\mid m$ and $q_i<N\le2q_i$
forces $m=q_i=:q$.

Set $u_0=\xi(|h(0)|)$, $T=\un{D_w^3H}$. From \eqref{eq:tube8}, $|\xi(|h(t)|)-u_0|\le \chi_1KN/L$.
Apply Taylor's formula only to $\nabla_w H$. For $\nabla_w W$ use \eqref{eq:tube7}
directly, since $D_w^3 W$ need not stay bounded as $r$ shrinks. This
gives
\begin{align}
 \dot h&=J(A_a(t)+B_a(u_0,t))h+R(t),\notag\\
 |R(t)|&\le \left(\tfrac12 TEr+\frac{\mathcal B_1\chi_1(KN+1/2)}{L}\right)|h(t)| . \label{eq:tube9}
\end{align}
This holds outside the tube as well because $\xi=0$ and $B_a(0,t)=0$
there. Write $M_a(u)=M_{q_i}(A_a+B_a(u,\cdot))$ and
\[
  \gamma=\min_{a,\,0\le u\le1}\minus(I-M_a(u))>0 .
\]
Integer shifts conjugate monodromy. The minimum uses every shift because
singular values can change under conjugation. Positivity follows from
\eqref{eq:tube1}, continuity and finiteness. Since $|h(t)|\le e^{Kt}|h(0)|$
and the propagator from $t$ to $q$ is bounded by $e^{K(q-t)}$, variation
of constants and $h(q)=h(0)$ imply
\begin{equation}
 \gamma\le \frac{|(I-M_a(u_0))h(0)|}{|h(0)|}
 \le NE\left(\tfrac12 TEr+\frac{\mathcal B_1\chi_1(KN+1/2)}{L}\right). \label{eq:tube10}
\end{equation}
Take $L$ large, then $r$ small. The right side falls below $\gamma$, proving \eqref{eq:tube2} by contradiction.
\end{proof}

\subsubsection*{The upper endpoint of the period interval}
If a candidate period $m=kq_i$ with $k\ge2$ is included, the relevant
matrix in \eqref{eq:tube10} is $I-M_a(u)^k$. To repeat the proof one
needs the analogue of \eqref{eq:tube1} for every such power below the
cutoff. Avoiding $+1$ for the simple return alone permits a crossing
at $-1$ and hence degeneracy of the double cover.

\begin{example}\label{ex:double}
This problem occurs already in one plane. Take $q=1$, irrational $\beta\in(3/4,1)$,
$\theta=2\pi\beta$, and $H(w)=\theta |w|^2/2$. Only the origin is fixed
by $f_H^2$. Choose $\theta_-\in(\theta-\pi,\pi)$. We construct a path
of total coefficients $C(u,t)=\theta I+B(u,t)$ using smooth reparametrizations
flat at the joins.

On $0\le u\le1/2$ use $C=\alpha(u)I$, where $\alpha$ decreases from
$\theta$ to $\theta_-$ with zero derivative at the ends. Next increase
the angle from $\theta_-$ to $\pi$ by the same type of interpolation.
Finally, writing $R_\phi=e^{\phi J_2}$ and $Z=\diag(h,-h)$, deform
the coefficient from $\pi I$ by
\[
           C_v(t)=\pi I-vJ_2R_{\pi t}ZR_{-\pi t},\qquad 0\le v\le1 .
\]
This is symmetric and one-periodic. Its fundamental solution is $R_{\pi t}e^{vtZ}$,
hence the return is $-e^{vZ}$. Take $0<h<\min(\pi,2\pi-\theta)$. The
entire path is positive definite, avoids multiplier $+1$, ends hyperbolically,
and has $\sup\op B<\pi$.

Apply \eqref{eq:tube6} at the origin. In the annulus $0\le u=\xi(s)\le1/2$
the new Hamiltonian is $\alpha(\xi(s))s^2/2$. Radius is constant and
angular speed is
\[
             \Omega(s)=\alpha(\xi(s))+
                         \tfrac12s\alpha'(\xi(s))\xi'(s).
\]
At the outer edge this is $\theta>\pi$. Where $\xi=1/2$ it is $\theta_-<\pi$.
Thus at an intermediate radius $\Omega=\pi$, giving a circle of new
points of minimal period two. This works for arbitrarily small support
and arbitrarily large $L$. By Lemma~\ref{lem:localize} with $N=2$ the
fixed point set is unchanged for the indicated choices of parameters.

For any such modified map $f$ that agrees with the old rotation near
the boundary and fixes the origin with derivative $-e^Z$, the degree
of $I-f^2$ on the disk is $+1$. The local index at the origin is $\operatorname{sign}\det(I-e^{2Z})=-1$.
Thus $f^2$ must have other fixed points. If the origin remains the
only fixed point of $f$, a new two-cycle is unavoidable.
\end{example}

\subsection{The orbits of periods one and two}\label{sec:low}
Summing $\pi/Q$ for $Q=1,2,4,\ldots$ would cost $2\pi$ in the
spatial Hessian. Following \cite[Lemma~4.1]{Sh}, we start the
doubling procedure at $Q=3$. The main issue in dimension $2d$ is
to prevent several coordinate planes from becoming critical at the
same radius.

\begin{proposition}\label{prop:base}
For the frequencies of Proposition~\ref{prop:local}, there is a
smooth $H_0$ agreeing with $H_\beta$ outside $|w|<1/4$ and satisfying
\[
                D_w^2H_0\ge (97\pi/100)I.
\]
Its time-one map has exactly one fixed point and $d$ cycles of
minimal period two. Each of these orbits is hyperbolic.
\end{proposition}

\begin{proof}
\emph{The rotating coordinates.}
Take $\beta_j\in(3/4,4/3)\setminus\mathbb Q$, $1\le j\le d$. The prescribed
Hamiltonian near the boundary is $H_\beta(w)=\pi\sum_j\beta_j|w_j|^2$.
Choose
\[
 (c_j,\sigma_j)=
 \begin{cases}(1/2,+1)&\beta_j<1,\\(3/2,-1)&\beta_j>1,\end{cases}
 \quad b_j=2\pi|\beta_j-c_j|,\qquad
 U(t)=\bigoplus_j R_{-2\pi c_jt}.
\]
We have $0<b_-:=\min b_j\le b_+:=\max b_j<\pi$ and $2\pi c_j+\sigma_j b_j=2\pi\beta_j$.

Set
\[
 \delta=\pi/100,\qquad \kappa_j=1-\frac{d+1-j}{200d},\qquad g=\frac{1}{200d}.
\]
Then $199/200\le\kappa_j<1$, the gaps are at least $g$, and $b_j(\kappa_j^{-1}-1)<\delta$.
Use a common radial cutoff $\xi_0(s)=\chi(\log(s/r_0)/L_0)$ as in the
proof of Lemma~\ref{lem:localize} with $0<r_0<1/4$. The parameters
$r_0,L_0$ are fixed \emph{before} the separate localization parameters
$r,L$.

With $z_j=(x_j,y_j)$ and $s=|z|$, define
\begin{align}
 K_0(z)&=\tfrac12\sum_j \sigma_j b_j
       \big[(1-\xi_0(s)/\kappa_j)x_j^2+y_j^2\big],\notag\\
 H_*(t,w)&=\pi\sum_j c_j |w_j|^2+K_0(U(t)w). \label{eq:tube11}
\end{align}
Evenness of $K_0$ and $U(t+1)=-U(t)$ give time-one periodicity. For
$|w|\ge r_0$, the Hamiltonian agrees with $H_\beta$.

Write $C=\bigoplus_j\diag(\sigma_j b_j/\kappa_j,0)$. The cutoff term
is $-\xi_0(s)z^TCz/2$. Applying \eqref{eq:tube7} to the linear path
$-uC$ gives
\[
 \begin{aligned}
 D^2K_0&=\bigoplus_j \sigma_j b_j\diag(1-\xi_0/\kappa_j,1)+E_0,\\
 \op{E_0}&\le \op C\left(\frac{5\chi_1}{2L_0}+\frac{\chi_2}{2L_0^2}\right)=:\epsilon_0 .
 \end{aligned}
\]
Choose $L_0$ so that $\epsilon_0<\min(\delta,\pi-b_+,b_-g/4)$. Then
$\un{D^2K_0}<\pi$. Adding $2\pi c_j I_2$ in the original coordinates
gives principal block lower bounds $\pi-\delta$ for $\sigma_j=+1$ and
$2\pi$ for $\sigma_j=-1$, before the error. Consequently
\begin{equation}
                      D_w^2H_*\ge(\pi-2\delta)I . \label{eq:tube12}
\end{equation}

\smallskip
\noindent\emph{The fixed points of the square.}
Set $z(t)=U(t)w(t)$. The constant rotation cancels and $\dot z=J\nabla K_0(z)$.
If $\varphi^t$ denotes this autonomous flow, then $f_{H_*}=-\varphi^1$
and $f_{H_*}^2=\varphi^2$, since $U(2)=I$. For $z(2)=z(0)$ the derivative
$\dot z$ is two-periodic with mean zero. The first nonzero Fourier
frequency is $\pi$, so componentwise Wirtinger gives
\[
             \pi\norm{\dot z}_{L^2}
             \le\norm{\ddot z}_{L^2}
             \le\un{D^2K_0}\norm{\dot z}_{L^2}.
\]
The strict inequality $\un{D^2K_0}<\pi$ forces $z$ constant. Thus every
point fixed by the square is a critical point of $K_0$. This is the
Euclidean period estimate of Yorke \cite{Yo}, applied without any nonresonance
hypothesis between different planes.

At $s=|z|>0$ define
\[
 a(z)=-\frac{\xi_0'(s)}{2s}\,z^TCz,\qquad
 |a(z)|\le \frac{\op C\,\un{\chi'}}{2L_0}< b_-g/4 .
\]
The exact gradient equations are
\[
 (K_0)_{y_j}=(\sigma_j b_j+a)y_j,\qquad
 (K_0)_{x_j}=\frac{\sigma_j b_j}{\kappa_j}
       \big(\kappa_j-\xi_0+\kappa_j a/(\sigma_j b_j)\big)x_j .
\]
All $y_j$ must vanish. Each nonzero $x_j$ requires $|\xi_0-\kappa_j|<g/4$.
These intervals are disjoint. This argument remains valid if the $\sigma_j$
have both signs, even when the terms in $z^TCz$ nearly cancel.

For the $i$th $x$-axis write $\ell=\log(s/r_0)/L_0$ and
\[
 F_{L_0}(\ell)=\chi(\ell)+\frac{\chi'(\ell)}{2L_0},\qquad
 (K_0)_{x_i}=\sigma_i b_i x_i\big(1-F_{L_0}(\ell)/\kappa_i\big).
\]
The function $\chi$ crosses each fixed level $\kappa_i$ once, with
strictly negative derivative. In a small closed interval around that
root the derivative is bounded above by a negative number. On its complement
$|\chi-\kappa_i|$ has a positive lower bound, using the constant tails.
Since $F_{L_0}\to\chi$ in $C^1$, a further increase of $L_0$ gives
precisely one root $\ell_i$ at that level, with $F_{L_0}'(\ell_i)<0$.
This is a local argument and needs no global monotonicity of $F_{L_0}$.

Now fix $L_0$. Put $v_i=r_0 e^{L_0\ell_i}e_{x_i}$. The square fixes
exactly $0,\pm v_1,\ldots,\pm v_d$. On this set $f_{H_*}$ acts by negation.
There is one fixed point and exactly $d$ prime two-cycles.

\smallskip
\noindent\emph{The return matrices.}
The cutoff equals one on a neighborhood of zero. There the Hessian of $K_0$ is block diagonal with blocks
\[
             S_{0j}=\sigma_j b_j\diag(1-\kappa_j^{-1},1).
\]
Each determinant is negative. The derivative at zero equals
$-\exp(JD^2 K_0(0))$. In each plane it has a reciprocal pair of
negative real eigenvalues off the unit circle. Hence both the fixed
point and its second iterate are hyperbolic.

Write $S_i=D^2 K_0(v_i)=D^2 K_0(-v_i)$. Evenness in each real coordinate
makes every mixed entry vanish at an axis point. Write $S_{ij}$ for
the $j$th two-dimensional block and $a_i=a(v_i)$. Every $y_j$ entry
equals $\sigma_jb_j+a_i$, with sign $\sigma_j$. On the active axis
exact differentiation gives
\begin{equation}
 (S_{ii})_{11}=-\frac{\sigma_i b_i}{L_0\kappa_i} F'_{L_0}(\ell_i),
 \qquad (S_{ii})_{22}=\sigma_i b_i+a_i . \label{eq:tube13}
\end{equation}
The first entry can be very small. A rough $O(1/L_0)$ estimate would
lose its sign. Formula \eqref{eq:tube13} establishes definiteness with
sign $\sigma_i$.

For $j\ne i$ the $x_j$ entry is exactly
\[
 (S_{ij})_{11}=\frac{\sigma_j b_j}{\kappa_j}
 \left(\kappa_j-\kappa_i+\kappa_i-\xi_0(|v_i|)
                   +\frac{\kappa_j a_i}{\sigma_j b_j}\right).
\]
The two corrections to $\kappa_j-\kappa_i$ have combined modulus less
than $g/2$ by the bounds on $a(v_i)$ and $|\xi_0(|v_i|)-\kappa_i|$.
The thresholds are increasing with $j$. Therefore
\[
  {\quad S_{ij}\text{ is indefinite for }j<i,\qquad
           \sigma_j S_{ij}>0\text{ for }j\ge i.\quad}
\]
All blocks are invertible. No separation of the return angles across distinct blocks is necessary.

Follow $p_i(t)=U(t)^{-1}v_i$. Set $\Omega=\bigoplus_j2\pi c_j I_2$. The coefficient in the original coordinates is
$A_i(t)=\Omega+U(t)^TS_i U(t)$. In the rotating frame the fundamental
solution is $e^{tJS_i}$, hence the return at time two is $\bigoplus_j e^{2J_2S_{ij}}$.

For any symmetric $2\times2$ matrix $S$, $(J_2S)^2=-(\det S)I$. An
indefinite block gives a positive hyperbolic pair $e^{\pm 2\sqrt{-\det S}}$.
A definite block gives $e^{\pm 2\ii\sqrt{\det S}}$, with $0<\sqrt{\det S}\le\op S<\pi$.
Thus no block has a $+1$ multiplier. A multiplier $-1$ is allowed at
this stage.

\smallskip
\noindent\emph{A deformation preserving the lower bound.}
Fix $i$. Keep every indefinite block $j<i$ unchanged. For $j\ge i$
put $T_j=\sigma_j(\pi/2)I_2$. For Lemma~\ref{lem:localize} we construct
a path in two stages.
The uniform bound in Lemma~\ref{lem:linear} alone would allow
a loss of order $\pi/2$ at this step.

In rotating coordinates use $S_{ij}(u)=(1-u)S_{ij}+uT_j$ on each definite
plane. Its sign is $\sigma_j$ and its norm is strictly below $\pi$.
The entire return path avoids $+1$ by the determinant calculation above
and ends at $-I_2$ on this plane. In the original coordinates the coefficient
is
\[
          \Omega+U(t)^T\Big(\bigoplus_j S_{ij}(u)\Big)U(t).
\]
The unchanged planes retain \eqref{eq:tube12}. For each changed plane
the endpoint coefficient is $(2\pi c_j+\sigma_j\pi/2)I_2$, equal to
$3\pi I_2/2$ or $5\pi I_2/2$. Convex interpolation preserves the lower
bound $(\pi-2\delta)I$.

Set $D_*=\max_{i,\,j\ge i}\op{S_{ij}-T_j}$. For $j\ge i$, each eigenvalue
of $\sigma_j S_{ij}$ belongs to $(0,\pi)$, so $D_*<\pi/2$. Choose $0<h<\min(\delta,\pi/2-D_*)$,
and define $Z=\diag(h,-h)$ and $R_j(t)=e^{tJ_2 T_j}$. On each changed
plane use the rotating coefficient
\begin{equation}
           \widehat S_j(v,t)=T_j-vJ_2R_j(t)Z R_j(t)^{-1},
           \qquad 0\le v\le1 . \label{eq:tube14}
\end{equation}
It is real symmetric, since $Z$ is Hamiltonian and $R_j$ symplectic.
It is two-periodic since $R_j(t+2)=-R_j(t)$. Its fundamental solution
$R_j(t)e^{vtZ}$ has return $-e^{2vZ}$. This avoids $+1$ and is hyperbolic
at $v=1$. The correction has norm at most $h$ because $R_j$ is orthogonal.
In original coordinates each changed block is bounded below by $(3\pi/2-h)I_2$.

Concatenate the two stages using smooth parameter changes flat at the
join, conjugate back by $U(t)$ and subtract $A_i(t)$ to obtain $B_i$.
The two-periodic paths satisfy \eqref{eq:tube1}, $\max\op{B_i}\le D_*+h<\pi/2$
and $A_i+B_i\ge(\pi-2\delta)I$ throughout. Apply Lemma~\ref{lem:localize}
with $q_i=2,N=3$ to all $d$ cycles at once. Take the supports inside
$|w|<1/4$, away from zero. Choose the new $L,r$ also to satisfy $\mathcal E_L+\un{D_w^3H_*}r<\delta$.
Within a tube, with the appropriate branch $a$, \eqref{eq:tube7} gives
\[
 D_w^2(H_*+W)\ \ge\ A_a(t)+B_a(\xi(|h_a|),t)-\delta I
                 \ \ge\ (\pi-3\delta)I .
\]
Outside, \eqref{eq:tube12} applies. Thus $H_0=H_*+W$ has the asserted
lower bound, with exactly the original fixed point and $d$ prime two-cycles,
all hyperbolic.
\end{proof}

\begin{remark}
First choose $\beta_j,\kappa_j,r_0$ and fix $L_0$ to finish the smooth
base model. The centers at time $t$ are $\pm U(t)^{-1}v_i$. Orthogonality
gives $\Delta\ge\sqrt 2\min_i|v_i|$, and their distance from zero is
at least $\min_i|v_i|$. These radii can be exponentially small. Next
choose the paths, including $h$ in \eqref{eq:tube14}. Compute the separation
$\Delta$, the path derivative bounds, $K,E$ and the singular-value
margin $\gamma$. Only then choose the localization parameters $L$ large
and $r$ small. No estimate requires a positive lower bound on $r$ or
a uniform lower bound on $\Delta$ as $L_0$ varies.
\end{remark}

\begin{remark}
The boundary map of $f_{H_0}^2$ is the product of rotations through
$4\pi\beta_j$, with no fixed point on the boundary. The degree of $I-f_{H_0}^2$
on the ball equals $+1$ because its boundary values agree with the
corresponding linear map, for which the determinant is positive.

At zero the square has $d$ positive hyperbolic reciprocal pairs, giving
local index $(-1)^d$. At either point of the $i$th two-cycle the return
has $i-1$ positive hyperbolic pairs and $d-i+1$ negative hyperbolic
pairs. Their contributions to $\operatorname{sign}\det(I-M)$ are $-1$
and $+1$, respectively. The total is
\[
             (-1)^d+2\sum_{i=1}^{d}(-1)^{i-1}=1 .
\]
The index sum alone would allow additional pairs with opposite indices.
Their exclusion uses \eqref{eq:tube8}--\eqref{eq:tube10}.
\end{remark}

\section{Transversality and homoclinic intersections}\label{sec:transverse}

We need three perturbations at a smooth stage of the construction.
The first makes the new periodic returns hyperbolic. The second
extends a compact piece of each unstable manifold and makes it
transverse to the chosen stable pieces. The third produces a
transverse homoclinic orbit for a prescribed cycle outside the
coordinate disks. In the induction we create the new connections
before extending the pieces, so that the extension can preserve
those connections.

\subsection{Preparing the periodic returns}\label{sec:prepare}
We double the period cutoff as in
\cite[Section~4.2]{Sh}. The perturbations of the periodic
returns must preserve a prescribed compact family of trajectories
and pieces of invariant manifolds.

\subsubsection*{Invariant disks and the initial model}
Use the constant orthogonal symplectic splitting
$\C^d=L_\ell\oplus N_\ell$, where $L_\ell$ is the $\ell$th coordinate
line and $N_\ell=L_\ell^\perp$. Write $w=(x,y)$ in this splitting and put
$\mathcal D=\bigcup_\ell D_\ell$. The condition we impose on each
Hamiltonian $G$ is
\begin{equation}\label{eq:invariant}
             D_yG(t,x,0)=0\qquad (x\in D_\ell,\ 1\le\ell\le d).
\end{equation}
It makes $J\nabla G$ tangent to every disk. Uniqueness gives invariance
in both time directions. Differentiating in $x$ gives $D^2_{xy}G=0$
there. Consequently the Hessian, the variational equation and the
return matrix split into tangential and normal blocks along every
disk trajectory. Each block of the return is symplectic.
Condition~\eqref{eq:invariant} is closed in $C^1$.

The Hamiltonian $H_*$ of \eqref{eq:tube11} has this property by
the separate symmetries $w_j\mapsto-w_j$. Each of its two-cycles
lies in one disk and avoids the others. In Proposition~\ref{prop:base}
the coefficient paths along that cycle are block diagonal. In the
coordinates above, each summand in \eqref{eq:tube6} then has the form
\begin{equation}\label{eq:splitcut}
 \begin{split}
 W_a(t,x,y)&=\tfrac12\langle B_a^\parallel(u,t)(x-p_a),x-p_a\rangle
             +\tfrac12\langle B_a^\perp(u,t)y,y\rangle,\\
 u&=\xi\big((|x-p_a|^2+|y|^2)^{1/2}\big).
 \end{split}
\end{equation}
It is even in $y$, so its normal derivative vanishes on the whole
disk, including the transition region. Take the support disjoint
from the other disks and the origin. This is possible by compactness
and the positive distance of each center from zero.
Thus $H_0$ satisfies \eqref{eq:invariant}. On every $D_\ell$ its time-one map has
one fixed point at zero, with two negative real reciprocal multipliers
off the unit circle, and one two-cycle. Also $H_0(t,0)=0$ and
$\nabla_wH_0(t,0)=0$.

\subsubsection*{The protected set}
Fix an integer $Q\ge2$ and a smooth Hamiltonian $G$ satisfying
\eqref{eq:invariant} and equal to $H_\beta$ outside some radius
strictly smaller than $4/5$. For a solution $z$ of minimal integer
period $q$, write
\[
  \Gamma_z=\{(t\bmod1,z(t)):0\le t\le q\}.
\]
It contains all $q$ branches. Prescribe finitely many periodic
orbits of $f_G$ including the origin and all cycles of period
less than $Q$. Call these the protected orbits. We assume that
at every protected phase fixed by an iterate $m<2Q$ the
derivative of this iterate has no eigenvalue $1$. Hyperbolicity
suffices. Only nondegeneracy of the finitely many relevant
iterates enters the argument.

Let $\mathcal E\subset\T\times D$ be compact, contain these
traces, and have the following property. For $G$ and for any
modification agreeing with $G$ near $\mathcal E$, every periodic
trajectory meeting $\mathcal E$ is one of the protected orbits.
The union of the prescribed traces has this property by
uniqueness. In Section~\ref{sec:ind} we will use a larger set.

For the next lemma we work first on the disks and then in their
complement. The splitting along each disk also requires a separate
perturbation of the normal return.

\begin{lemma}\label{lem:prepare}
For every $\eps>0$ there is a smooth $\widehat G$ satisfying \eqref{eq:invariant},
unchanged near $\mathcal E$ and outside some radius $<4/5$, such that
$\two{\widehat G-G}<\eps$. No fixed set of an iterate
$m<Q$ changes. For every $Q\le m<2Q$ all fixed points of
$f_{\widehat G}^m$ are nondegenerate in the full ball.
\end{lemma}

\begin{proof}
Every proper divisor of $m\in[Q,2Q)$ is less than $Q$. Hence an
unprotected fixed point of the $m$th iterate has minimal period $m$,
provided that the old fixed sets are preserved. For $m<Q$ each
old zero is protected and nondegenerate. It remains locally unique
under sufficiently small $C^2$ changes by $C^1$ dependence of the
return and the inverse function theorem. Off these neighborhoods
compactness gives a positive displacement. We take the sum of the
three changes below small enough for this argument to hold for
every $m<Q$ at each intermediate step. In the new window every
protected zero is also nondegenerate, both in the ball and on any
disk containing it, by the splitting in \eqref{eq:invariant}.
This is the only use of nondegeneracy at the protected
points. It applies also to a protected elliptic cycle whose
iterates under consideration are nondegenerate.

\smallskip
\noindent\emph{The parameter argument.}
For a smooth family $G(u)=G+\sum_{a=1}^k u_a W_a$ preserving
the disks and fixed on the collar, consider the equations
\begin{equation}\label{eq:transverse}
 \mathcal F_{m,E}(u,x)=f_{G(u)}^m(x)-x=0,\qquad
 x\in E\cap\operatorname{int}D,\quad \mathcal F_{m,E}(u,x)\in E .
\end{equation}
We use finitely many pairs $(m,E)$, with $E=L_\ell$ or $E=\R^{2d}$.
Suppose $D_{(u,x)}\mathcal F_{m,E}$ is onto at every zero $(0,x)$.
This remains true at all zeros with $u$ in some open ball $B$
about zero. Otherwise there would be zeros $(u_i,x_i)$ of
deficient rank with $u_i\to0$. Compactness and the absence of
zeros on the collar give a subsequence converging to an interior
zero $(0,x)$, contradicting openness of surjectivity.

For each pair the zero set over $B$ is a smooth $k$-manifold.
The projection $\pi$ to $B$ has
\[
 \ker d\pi_{(u,x)}
   =\{0\}\times\ker\big(D(f_{G(u)}^m)(x)|_E-I_E\big).
\]
Since the dimensions agree, $u$ is a regular value precisely
when $D_x\mathcal F_{m,E}(u,x)$ is invertible at every solution.
This means that the graph of the restricted iterate is transverse
to the diagonal in $E\times E$. By Sard's theorem the exceptional
parameters for each pair form a null set \cite[Theorem~1.1]{Trans}.
Their finite union leaves common regular values arbitrarily close
to zero.
For $x\in D_\ell$ all parameter derivatives of $f_{G(u)}^m(x)$
belong to $L_\ell$. Thus a normal multiplier $+1$ obstructs
surjectivity of the ambient equation there.

\smallskip
\noindent\emph{Step 1. Tangential returns.}
Fix a disk $D_\ell$. For each $m$ in the window, remove the protected
points from the fixed set of the restricted $m$th iterate. The
remainder is compact because the removed points are isolated.
Each remaining trajectory $z$ has minimal period $m$, stays in the
interior $|w|<4/5$ and avoids the origin. In particular it misses
the other disks. Denote by $P(m,t)$ its tangential linearized
propagator from $t$ to $m$.

Choose a smooth function $\tau$ supported in $(0,1)$ with integral
one. For each vector $v$ of a basis of $L_\ell$ and $0<t<1$ use
\[
 G_v(t,x,y)=\tau(t)\,\psi(|x-z(t)|^2+|y|^2)
      \langle-J_\ell P(m,t)^{-1}v,x-z(t)\rangle ,
\]
where $J_\ell=J|_{L_\ell}$ and $\psi$ is a cutoff equal to one near
zero. Extend by one-periodicity. At a fixed time the $m$ points
$z(t+k)$, $0\le k<m$, are distinct by uniqueness and minimality.
On the compact support of $\tau$ we can therefore choose the
cutoff to miss the other $m-1$ branches, $\mathcal E$,
the other disks and the collar. Evenness in $y$ gives
\eqref{eq:invariant}. In the variation of constants formula on
$[0,m]$ only the first passage contributes. Indeed,
\[
 \left.\frac{d}{ds}\right|_{s=0}
 f_{G+sG_v}^m(z(0))
     =\int_0^1 P(m,t)J_\ell\nabla_xG_v(t,z(t),0)\,dt=v .
\]
These two parameter derivatives still span $L_\ell$ for nearby
initial points at parameter zero. Compactness gives a finite
subcover for each $(m,L_\ell)$. Combine the resulting functions
for all pairs, with a separate parameter for each function.
Supports chosen at different initial points may overlap. At zero
parameter the columns just computed are unchanged when other
parameters are added. At protected zeros the $x$ derivative
alone is invertible. Applying \eqref{eq:transverse} on the disks
gives a Hamiltonian $G_1$ with all these restricted returns
nondegenerate. Their fixed sets are compact and discrete, hence
finite.

\smallskip
\noindent\emph{Step 2. Normal returns.}
For $d=1$ the first step proves the lemma. Suppose $d>1$.
Take one representative $z(t)$ of each unprotected disk cycle
of $G_1$ of minimal period $q\in[Q,2Q)$. Write
$M^\parallel\oplus M^\perp$ for its return on $L_\ell\oplus N_\ell$.
Only the normal block can still have eigenvalue $+1$.

Write $J_\perp=J|_{N_\ell}$ and $\omega_\perp=\omega_0|_{N_\ell}$.
We claim that $M^\perp e^{sJ_\perp}-I$ is invertible for all
sufficiently small $s\ne0$, even for a nonsemisimple eigenvalue
$+1$. Otherwise take $s_i\ne0$ tending to zero and unit fixed
vectors $v_i$ of $M^\perp e^{s_iJ_\perp}$ converging to $v$.
Then $M^\perp v=v$. Since $\omega_\perp(v,M^\perp w)=\omega_\perp(v,w)$,
\[
  0=\omega_\perp\left(v,\frac{e^{s_iJ_\perp}-I}{s_i}v_i\right)
   \longrightarrow \omega_\perp(v,J_\perp v)=|v|^2=1 ,
\]
a contradiction. This argument requires no choice of eigenbasis.

Put $A^\perp(t)=D^2_{yy}G_1(t,z(t),0)$. Formula~\eqref{eq:lin4}
with $L=sJ_\perp$ gives a symmetric $q$-periodic perturbation
$E(t)=E_{A^\perp}(sJ_\perp)(t)$. The fundamental solution for the
perturbed normal coefficient $A^\perp+E$ is
$\Phi_{A^\perp}(t)e^{s\zeta(t)J_\perp}$, with monodromy
$M^\perp e^{sJ_\perp}$.

In the full ball add
\begin{equation}\label{eq:normaladjust}
 \frac12\sum_{k=0}^{q-1}
  \psi\big(|x-z(t+k)|^2+|y|^2\big)
           \langle E(t+k)y,y\rangle .
\end{equation}
Disjoint compact graphs in $\T\times D$ and separation of the
branches at each time allow disjoint supports for this finite
collection, avoiding $\mathcal E$, other disks and collar.
A unit time shift permutes the summands. On $y=0$ the value,
first derivatives and tangential and mixed Hessians vanish.
On the selected trajectory the normal Hessian is precisely $E(t)$.
The dynamics on every disk are therefore unchanged and the
return at $z(0)$ becomes
\[
             M^\parallel\oplus\big(M^\perp e^{sJ_\perp}\big).
\]
The returns at the other $q-1$ points are conjugate to this one.
No higher multiple of $q$ lies in the window. With the supports
fixed, the full $C^2$ norm of \eqref{eq:normaladjust} is at most
$C_z|s|$ by smoothness and linearity in $s$. Thus the total cost
can be arbitrarily small. Call the result $G_2$.

\smallskip
\noindent\emph{Step 3. Returns off the disks.}
For each $m$ in the window form the set
\[
 K_m=\Fix(f_{G_2}^m)\setminus
   \big(\mathcal D\cup\{\text{protected points at time zero}\}\big).
\]
The removed zeros are now isolated in the full fixed set, so $K_m$
is compact. Each of its trajectories avoids $\mathcal D$ and the
collar by two-sided invariance, and avoids $\mathcal E$
by uniqueness. The image of $K_m\times[0,m]$ under the map
$(x,t)\mapsto(t\bmod 1,z_x(t))$, where $z_x(0)=x$, is compact.
When nonempty it has positive distance from all these closed sets.
This separation uses the normal adjustment in Step~2.

Use the construction of Step~1 on the sets $K_m$ with the full
propagator, $J$ and a basis of $\R^{2d}$. Every point of $K_m$
has minimal period $m$, so the same single passage calculation
gives all $2d$ directions. A finite subcover gives perturbations
supported away from the disks, $\mathcal E$ and the collar.
Apply \eqref{eq:transverse} with $E=\R^{2d}$ on the entire ball.
At each omitted zero the $x$ derivative already suffices. Thus
the regular value controls even zeros which move during this step.
All changes preserve \eqref{eq:invariant}. Taking each smaller
than $\eps/3$ in $C^2$ gives the required $\widehat G$.
\end{proof}

\subsection{Simultaneous deformation of the remaining returns}\label{sub:window}
\begin{lemma}\label{lem:window}
Let $\widehat G$ be the prepared Hamiltonian of
Lemma~\ref{lem:prepare}, and put $V=\un{\nabla_w\widehat G}$.
For every $\eps>0$ there is a smooth $W$ vanishing near
$\mathcal E$, compactly supported in $|w|<4/5$, such that
$\widehat G+W$ satisfies \eqref{eq:invariant}, preserves all
the fixed sets of the prepared map for $m<2Q$, and makes
every unprotected cycle of period less than $2Q$ hyperbolic.
Moreover
\begin{equation}\label{eq:ind4}
 \begin{split}
 \one{W}&<\eps,\qquad
 \un{D_w^2 W}<\pi/Q+\eps,\\
 \un{D^2 W}&<(1+V^2)\pi/Q+\eps .
 \end{split}
\end{equation}
\end{lemma}
\begin{proof}
Take one representative of each unprotected nonhyperbolic
cycle of $f_{\widehat G}$
with minimal period $q\in[Q,2Q)$. This includes orbits having both hyperbolic
and unit-modulus multipliers. Each return avoids $+1$ by preparation.
For each orbit off $\mathcal D$ apply Lemma~\ref{lem:linear}
in the full space. For an orbit on $D_\ell$, split its coefficient
as $A^\parallel\oplus A^\perp$. Both returns avoid $+1$ by
Lemma~\ref{lem:prepare}. Apply Lemma~\ref{lem:linear} to each
nonhyperbolic block, using the zero path on any hyperbolic block.
Use the same parameter $u$ on both paths. Their direct sum avoids
$+1$ and ends hyperbolically. In this orthogonal splitting, taking
suprema over both $u$ and $t$ gives
\[
  \un{B^\parallel\oplus B^\perp}
   =\max\{\un{B^\parallel},\un{B^\perp}\}<\pi/q .
\]
Omit the normal block in dimension two. The maximum over all
targets is less than $\pi/Q$, with zero cost for an empty list.

Set $N=2Q$, so that $q<N\le2q$ for every target. The prepared
fixed sets for $m<2Q$ are finite by compactness and transversality.
Thus the target traces have pairwise disjoint neighborhoods
missing $\mathcal E$ and every other trajectory of period
below $2Q$. They lie away from the unchanged outer region.
A target off $\D$ has positive distance from it.
Each target on a disk avoids the other disks. Shrink the neighborhoods
accordingly. Formula~\eqref{eq:splitcut} ensures that the localized
perturbation along each disk preserves \eqref{eq:invariant} even
where the cutoff varies. The zero orbit stays protected.
Apply Lemma~\ref{lem:localize} with this choice of $N$. It gives
\eqref{eq:ind4}, the desired final derivatives and equality of
the fixed sets for every $m<N$. The double covers of the
targets lie outside the window.
\end{proof}

The distinction between the two perturbations is important.
The preparation can change the fixed sets for $Q\le m<2Q$.
Localization preserves the fixed sets of the \emph{prepared}
map throughout the range $m<2Q$. The latter assertion depends
on avoiding $+1$ along the entire coefficient path.

\subsection{Extending an unstable disk by one iterate}\label{sec:step}

Let $f=f_G$ for a smooth Hamiltonian satisfying \eqref{eq:invariant}
and equal to $H_\beta$ on an outer collar. Write $\omega=\omega_0$.
Let $\Pset$ be a
finite invariant set of hyperbolic periodic points containing $0$.
We keep track of the phase of a point. Thus $x\in\Ws(a)$ means
$|f^k x-f^k a|\to0$ as $k\to+\infty$, and $\Wu(a)$ uses negative
time. These are the stable and unstable manifolds of $a$ for the
iterate by its minimal period.

\subsubsection*{Compact pieces of invariant manifolds}
For each $a\in\Pset$ choose smoothly embedded compact $d$-disks
$S_a\subset\Ws(a)$ and $U_a\subset\Wu(a)$ containing $a$ in
their relative interiors. We take compact disks in the intrinsic
manifold topology, with smooth extensions across their boundaries.
In particular, each disk has a finite iterate, forward for $S_a$
and backward for $U_a$, contained in a local disk. Indeed the
iterates of the interiors of local disks in the opposite direction
give a nested open cover in the intrinsic topology. We require
\begin{equation}\label{eq:nest}
 f(S_a)\subset\rint S_{fa},\qquad
 f^{-1}(U_a)\subset\rint U_{f^{-1}a},\qquad U_a\pitch S_b
 \quad(a,b\in\Pset).
\end{equation}
All transversality assertions at the boundary of a compact piece
use its full tangent space in the corresponding invariant manifold.
Write $S=\bigcup_a S_a$ and $U=\bigcup_a U_a$.
Here and below $\rint$ denotes manifold interior.

Small local disks satisfy \eqref{eq:nest} by the stable manifold
theorem \cite[Theorems~A and~3.1]{AM}. For the one-step inclusions choose inner products in
which the stable derivative and the inverse unstable derivative
contract at every phase. For instance, on stable vectors take
$\sum_{k\ge0}\mu^{-2k}|Df^k(a)v|^2$ as squared norm, with $\mu<1$
larger than the finitely many asymptotic contraction rates.
Small disks of common radius in the resulting charts work. They
can meet only at their own centers. Later the disks $U_a$ may
be large. The intrinsic compactness condition persists under finite
images. We verify its persistence under the changes of map below.

\begin{lemma}\label{lem:split}
At a point $z\in D_\ell$ of one of these disks, the germ of its
invariant manifold meets $D_\ell$ in a curve. Its tangent space
is the direct sum of the tangent line to the curve and a Lagrangian
subspace of $N_\ell$. This assertion also holds for $f(U_a)$.
\end{lemma}
\begin{proof}
If $z\in\Ws(a)\cap D_\ell$, the iterates by the period of $a$
show that $a\in D_\ell$. The restricted fixed point is a saddle.
In a small stable disk at $a$ the points in $D_\ell$ form exactly
the local stable curve of the restriction, by the local stable
manifold theorem. Pull this description back along a finite orbit
segment to $z$. This gives the asserted germ, also for extensions
past the boundary of a compact piece. The same proof in backward
time treats unstable disks.

The stable tangent space is Lagrangian. Indeed the symplectic
pairing of two tangent vectors is preserved, yet their forward
images tend to zero. The dimension is $d$ by symplectic
hyperbolicity. The inverse argument applies to the unstable
space. If a Lagrangian space $V$ contains the tangent line
$\ell_0\subset L_\ell$, its orthogonal projection to $L_\ell$
is contained in $\ell_0^{\omega|_{L_\ell}}=\ell_0$. Thus
$V=\ell_0\oplus(V\cap N_\ell)$, as claimed.
\end{proof}

We now extend each $U_a$ by one more iterate while preserving
the stable pieces and previously chosen homoclinic orbits.
\begin{lemma}\label{lem:step}
Assume \eqref{eq:nest}. Let $C$ be the union of finitely many
complete transverse homoclinic orbits to cycles in $\Pset$,
together with their limiting cycles. This is a compact invariant
set, possibly empty. There is an arbitrarily $C^2$-small smooth
Hamiltonian change of $G$ preserving \eqref{eq:invariant} and the
collar, whose time-one map $F$ satisfies
\begin{equation}\label{eq:step}
 F=f\ \text{near } S,\qquad
 F^{-1}=f^{-1}\ \text{near } U,\qquad
 F(U_a)\pitch S_b\quad(a,b\in\Pset).
\end{equation}
The changes vanish near the entire trajectories of $\Pset\cup C$.
The selected homoclinic orbits remain transverse.
With $U'_{fa}=F(U_a)$ and $S'_a=S_a$ the conditions
\eqref{eq:nest} hold for $F$, and $U_a\subset\rint U'_a$.
\end{lemma}

\begin{proof}
Put $A_a=f(U_a)$, $A=\bigcup_a A_a$ and
\begin{equation}\label{eq:protected}
                         B=U\cup f(S)\cup C.
\end{equation}
We will use $F=h\circ f$, where $h$ is Hamiltonian and supported
away from $B$. This gives the two equalities in \eqref{eq:step}.
The choice of $B$ leaves room for every necessary perturbation.

Indeed, at $z\in A\cap S\cap U$ the tangent of $A$ equals that
of $U$, since $U_a\subset\rint A_{f^{-1}a}$ and unstable
manifolds of distinct phases are disjoint. At $z\in A\cap S\cap f(S)$
pull back once. The point $f^{-1}z$ belongs to $U\cap S$ and
the two tangent spaces push forward to those of $A$ and $S$.
At $z\in A\cap S\cap C$ the two asymptotic phases are unique.
Thus we have either the stable and unstable spaces at a periodic
point or the tangents at a selected transverse intersection.
This accounts for all intersections in $B$, including the common
origin of the coordinate disks.
The set of nontransverse intersections is compact, by compactness
of the pieces and continuity of their tangent spaces, and misses
$B$. It also misses the collar, where radii are constant and
nonzero points cannot be asymptotic to the cycles in $\Pset$.

\smallskip
\noindent\emph{First, make the disk curves transverse.}
Work on $D_\ell$ away from zero. By Lemma~\ref{lem:split}
the relevant pieces are portions of smooth curves in this disk.
At any tangency $z$ take a ball missing $B$, the collar and the
other coordinate disks. In it use Hamiltonians
\begin{equation}\label{eq:kick}
 K_v(x,y)=\psi(|x-z|^2+|y|^2)\langle -Jv,x-z\rangle,
                 \qquad v\in L_\ell ,
\end{equation}
where $\psi$ is one near zero and supported in the chosen ball
in the indicated radial coordinate. The vector field at $z$ is
$v$. Evenness in $y$ gives \eqref{eq:invariant}. A basis of $L_\ell$
supplies two independent parameter derivatives of the image
of $z$ under the time-one map at zero parameter.

Here is the finite-dimensional transversality argument, also
used below in the full ball. Write $a(p),s(q)$ for local
parametrizations of the pieces to be intersected, extended
slightly across boundaries. At a zero of
\[
          (u,p,q)\longmapsto h_u(a(p))-s(q)
\]
the point derivatives suffice when the intersection is transverse.
At every other zero for $u=0$ the two functions in \eqref{eq:kick}
give surjectivity in the disk. Take finite subcovers of the
compact sets of tangencies, and take $h_u$ to be the time-one map
of a linear combination of all the selected functions. The
parameter columns at zero are unchanged by putting the families
together. Surjectivity persists near the compact set of coincidences.
For small $u$ every coincidence of the compact pieces is in these
neighborhoods, by passage to a subsequence if necessary. We use
open extensions only in these neighborhoods. Sard's theorem
applied to the projections of the zero manifolds to parameter
space gives common regular values arbitrarily close to zero
\cite[Theorem~1.1]{Trans}. At such a value the derivatives in
$(p,q)$ span the target. This proves transversality also at the
edges of the compact pieces. Only the full tangent spaces of the
extensions are used. No assertion about transversality of the
boundary strata is required. Denote the resulting map by $h_1$.

\smallskip
\noindent\emph{Next, make the normal spaces complementary.}
There are now only finitely many disk intersections of $h_1(A)$
with $S$, by isolation in the disk and compactness. Near zero
the pieces are unchanged. The splitting of Lemma~\ref{lem:split}
still holds for the images, since $h_1$ is symplectic and preserves
the disks. At each disk intersection outside $B$ where a normal
correction is needed, let $V^u,V^s\subset N_\ell$ be the two
normal Lagrangians. For $J_\perp=J|_{N_\ell}$,
\begin{equation}\label{eq:rotate}
           e^{sJ_\perp}V^u\cap V^s=\{0\}
                   \quad\text{for all sufficiently small }s\ne0 .
\end{equation}
Otherwise there are unit $v_i\in V^u$ with
$e^{s_iJ_\perp}v_i\in V^s$, $s_i\ne0$, $s_i\to0$. Passing to a
subsequence, $v_i\to v\in V^u\cap V^s$. Isotropy of both spaces
gives
\[
  0=\omega\left(v,\frac{e^{s_iJ_\perp}-I}{s_i}v_i\right)
       \longrightarrow\omega(v,J_\perp v)=1 .
\]
Use disjoint balls as in the first step, each containing just one
of the finitely many disk intersections. At the intersection $z$
the time-one map of
\[
                 \tfrac s2\,\psi(|x-z|^2+|y|^2)|y|^2
\]
fixes the whole disk pointwise and has derivative
$I_{L_\ell}\oplus e^{sJ_\perp}$ at $z$. The sum gives a map $h_2$.
Since the map and its inverse preserve the disks, no new disk
intersection is created. For $d=1$ the first step suffices.

\smallskip
\noindent\emph{Finally, treat the complement.}
All disk intersections of $h_2h_1(A)$ with $S$ are now transverse
in the full space. The remaining set of nontransverse intersections
is compact and disjoint from $\D\cup B$ and the collar. Repeat
the parameter argument using all $2d$ translation directions in
balls with closure in this complement, now with full $d$-dimensional
pieces. The resulting $h_3$ completes the construction of
$h=h_3h_2h_1$. Each of the three Hamiltonians may be made
arbitrarily small in $C^2$, choosing supports before coefficients.
An empty step uses the identity.

\smallskip
\noindent\emph{Hamiltonian perturbation in continuous time.}
Let $K_i$ generate $h_i$. Choose nonnegative smooth functions $\tau_i$
of integral one with disjoint supports in $(0,1)$, ordered by $i$.
For $0\le t\le1$ put
\begin{equation}\label{eq:realize}
        \widetilde G(t,w)=G(t,w)+
        \sum_{i=1}^3 \tau_i(t)K_i\big(\Psi_G^{1,t}(w)\big)
\end{equation}
and extend periodically. Along a solution $w(t)$ for $\widetilde G$,
the variable $v(t)=\Psi_G^{1,t}(w(t))$ solves
$\dot v=\sum_i\tau_i(t)X_{K_i}(v)$ by symplecticity and the chain
rule. Since $v(0)=f(w(0))$ and $v(1)=w(1)$, the return is exactly
$h\circ f$. The derivative of $\Psi_G^{1,t}$ preserves the normal
spaces along each disk, so \eqref{eq:invariant} holds. The collar is
unchanged. For fixed $G$ and time cutoffs the full $C^2$ cost is
bounded by $C_G\sum_i\two{K_i}$.

The perturbation vanishes near the compact set
\begin{equation}\label{eq:trace}
 \begin{aligned}
 \Rset_G(S,U)
   ={}&\big\{(t\bmod1,\Psi_G^{t,0}(x)):0\le t\le1,\ x\in S\big\}\\
      &{}\cup
       \big\{(t\bmod1,\Psi_G^{t,1}(z)):0\le t\le1,\ z\in U\big\}.
 \end{aligned}
\end{equation}
Indeed, the endpoint coordinates of these two sets lie in $f(S)$
and $U$, respectively. This includes all phases of $\Pset$.
The perturbation also vanishes near
\begin{equation}\label{eq:Ctrace}
   \mathcal C_G(C)=
   \{(t\bmod1,\Psi_G^{t,0}z):z\in C,\ 0\le t\le1\},
\end{equation}
since $f(C)=C$. To check the disk assertions, use
$f(S)\subset S$ and $f^{-1}(U)\subset U$ together with
\eqref{eq:step}. All forward iterates of $S$ and all backward
iterates of $U$ agree pointwise for $F$ and $f$. On each compact
disk the corresponding convergence to the phase cycle for $f$ is
uniform, by the finite-iterate property above and local contraction.
It follows that a sufficiently late iterate of that disk lies
in a local invariant disk for $F$, since the whole subsequent tail
stays local and converges. Pulling back gives a compact disk in the
intrinsic manifold for $F$. This also applies to the images $U'_{fa}$
under $F$. Finally
\[
  U_{fa}=F(f^{-1}(U_{fa}))\subset F(\rint U_a)=\rint U'_{fa},
  \qquad F^{-1}(U'_{fa})=U_a.
\]
Together with $F(S_a)=f(S_a)$ and the transversality just proved,
these inclusions give \eqref{eq:nest} for the new family.

We record the tangent-space criterion that will also be used in
the limit. Let $g$ be a $C^1$ diffeomorphism and $a$ a hyperbolic
phase of minimal period $q$. Then
\begin{equation}\label{eq:tangentdecay}
 \begin{aligned}
 T_z\Ws_g(a)&=\{v:|Dg^k(z)v|\to0\ \text{as }k\to+\infty\}
      &&(z\in\Ws_g(a)),\\
 T_z\Wu_g(a)&=\{v:|Dg^{-k}(z)v|\to0\ \text{as }k\to+\infty\}
      &&(z\in\Wu_g(a)).
 \end{aligned}
\end{equation}
Indeed, put $G_0=g^q$. A sufficiently late $G_0$-iterate of a
stable point $z$ and all subsequent iterates lie in a small local
stable disk at $a$ \cite[Theorems~A and~3.1]{AM}. Choose a norm
at $a$ in which the stable derivative and the inverse unstable
derivative of $G_0$ have norms less than $\lambda<1$. Over the
disk use continuous trivializations of its tangent bundle and
of the quotient of the ambient tangent bundle by these tangents.
At $a$ the induced quotient map identifies with the unstable
derivative. By continuity, on a smaller disk the derivative on
the stable tangent and the inverse induced map on the quotient
have norms at most $\lambda'<1$. A nonzero quotient component
therefore grows at least as $(\lambda')^{-k}$ in $k$ further
returns, whereas the stable tangent contracts. The finite initial
segment is invertible, and the derivatives of the finitely many
residue iterates modulo $q$ are bounded near the cycle. This
proves the first identity. Applying it to $g^{-1}$ proves the second.

The orbit and derivatives of $F$ agree with those of $f$ on $C$,
including the limiting cycles. Formula~\eqref{eq:tangentdecay}
identifies both tangents at each selected point for $F$ and $f$.
Thus every selected intersection remains transverse.
\end{proof}

\subsection{A relative homoclinic perturbation off the disks}\label{sec:connect}
Transversality at an existing intersection does not provide
one away from the periodic orbit. We now construct such an
intersection before prescribing the local stable and unstable
pieces of a new saddle.

\begin{proposition}\label{prop:connect}
Let $G$ be smooth, preserve the coordinate disks by
\eqref{eq:invariant} and equal $H_\beta$ on an outer collar.
Let $p\notin\D$ be a hyperbolic point
of minimal period $q$ of $f_G$. Let $\Gamma$ be its full trace
in $\T\times D$, and let $E$ be compact and disjoint from $\Gamma$.
For any open neighborhood $\mathcal O$ of $\Gamma$ and any $\eps>0$
there is a smooth $G_1$ with $\two{G_1-G}<\eps$ whose change
has compact support in $\mathcal O$, away from $E$, the coordinate
disks and the collar. The trajectory is unchanged, remains
hyperbolic, and has a transverse homoclinic point of the same
phase for $f_{G_1}$. If $D(f_G^q)(p)$ has simple spectrum over
$\C$, one may also keep $G_1=G$ near $\Gamma$.
\end{proposition}

For $d=1$ the off-disk hypothesis is empty. The proof uses
recurrence as in Xia \cite[Lemma~2]{Xi} and local perturbation
domains as in Bonatti and Crovisier \cite{BC}. The support and
regularity assertions need their own verification. In particular
the suspension theorem of Bessa and Lopes Dias
\cite[Theorem~1]{BD} assumes $C^3$ proximity of section maps.
Only specific translations and quadratic Hamiltonians will be
suspended here.

\subsubsection*{The cost of a Hamiltonian change}
Let $\mathcal O'$ be open with $\Gamma\subset\mathcal O'$ and
$\overline{\mathcal O'}$ contained in the part of $\mathcal O$
disjoint from $E$, the coordinate disks and the prescribed collar.
Such a choice uses two-sided invariance of the disks and the absence
of periodic points on the collar. Choose a section ball $V$ about
$p$ of diameter less than one whose closure misses the other phases.
We can shrink $V$ and choose $0<\eps_0<\eps$ so that for every
smooth $G'$ with $\two{G'-G}<\eps_0$ used below,
\[
 \big\{(t\bmod1,\Psi_{G'}^{t,i}(z)):
            0\le t\le1,\ z\in\overline V,\ i=0,1\big\}
                           \subset\mathcal O'.
\]
Indeed at $z=p$ both segments for $G$ belong to $\Gamma$, and
the evolution depends continuously on the field on this fixed
time interval. We allocate less than $\eps_0/4$ in $C^2$ to each
of the spectral adjustment, recurrence, connection and final
rotation. Thus even the closure of the union of the supports of
the changes lies in the permitted region.

For $i=0,1$, set $P_i(t,w)=\Psi_{G'}^{i,t}(w)$, with $G'$
the current smooth Hamiltonian. For $K$ supported in $V$,
let $\tau$ be smooth of integral one supported in $(0,1)$ and put
\[
  W_i(t,w)=\tau(t)K(P_i(t,w)).
\]
Extend periodically. Along a perturbed solution, differentiating
$P_i(t,w(t))$ cancels the original vector field. Symplecticity
leaves $\tau(t)X_K(P_i(t,w(t)))$. For $h=\varphi_K^1$ this gives
\begin{equation}\label{eq:lift}
 f_{G'+W_0}=f_{G'}\circ h,\qquad
 f_{G'+W_1}=h\circ f_{G'}.
\end{equation}
In all time and spatial variables the second derivative is
\begin{align*}
 D^2 W_i={}& K(P_i)D^2\tau
 +D\tau\otimes D(K\circ P_i)+D(K\circ P_i)\otimes D\tau\\
 &+\tau\big(D^2K(P_i)[DP_i,DP_i]+DK(P_i)D^2P_i\big).
\end{align*}
Hence $\two{W_i}\le C(G',\tau)\two K$. The constant can depend
on higher derivatives of $G'$. This estimate is used only
\emph{after} fixing $G'$ and only at smooth stages. More generally,
for each fixed integer $l\ge2$ the chain rule gives
$\norm{W_i}_{C^l}\le C_l(G',\tau)\norm K_{C^l}$. We shall use
this estimate for the recurrence construction, with no uniform
bound on $C_l(G',\tau)$ as the background changes.

For $|v|\le r/4$, $0<r\le1$, $\overline B(a,r)\subset V$, use
\[
 K_{a,r,v}(z)=\chi(|z-a|^2/r^2)\langle-Jv,z-a\rangle ,
\]
where $\chi$ is smooth, one on $[0,1/4]$ and zero on $[3/4,\infty)$.
The trajectory through $a$ translates by $v$ in one unit.
Rescaling $z=a+r u$ gives
$\norm{K_{a,r,v}}_{C^j}\le C_j |v|r^{1-j}$ for $j\ge1$.
For a finite sum on disjoint balls the estimate of interest is
\begin{equation}\label{eq:cost}
     \two{W_i}\le C(G',\tau,\chi)\max_\nu |v_\nu|/r_\nu .
\end{equation}
All cross terms are absent because at each point only one
summand can be nonzero in a neighborhood. This explains why
a large finite number of visits is affordable.

\subsubsection*{A simple return and a recurrent unstable point}
Let $A_0=D(f_G^q)(p)$. If necessary replace it by $A_0e^L$
with simple spectrum. The discriminant is real analytic on the
connected symplectic group and is nonzero at a diagonal matrix
with distinct positive reciprocal pairs. The exponential gives
local coordinates near the identity. Thus the Hamiltonian
matrix $L$ can be arbitrarily small. Use \eqref{eq:lift} with
$i=0$ and a cutoff of
$\langle-JL(z-p),z-p\rangle/2$ missing all other phases.
The center is fixed throughout the isotopy. The factor appears
exactly once on the right of $A_0$. Hyperbolicity is open.
Skip this operation if the spectrum is already simple.

Denote the Hamiltonian after this step by $G^{(0)}$ and its
return by $g_0$. Choose $x\ne p$ on the local unstable disk of
$p$ in $V$. Put
\[
 \mathcal P^-=\{g_0^{-k}x:k\ge1\}\cup\{g_0^i p:0\le i<q\}.
\]
This is compact and misses $x$. Fix a closed ball $B_*$ centered
at $x$ in $V\setminus\mathcal P^-$. Each precomposition $g\circ h$
with $\supp h\subset B_*$ (support of a map means the closure of
its nonfixed set) has the same negative iterates of $x$ as $g$,
provided these agree with those of $g_0$. Indeed
$h^{-1}g^{-1}$ acts as $g^{-1}$ at every step of this backward
orbit. The same holds for all phases of $p$. This keeps $x$
nonperiodic and on the unstable manifold of the same phase.

Inductively let $g=g_{j-1}=f_{G^{(j-1)}}$ for $j\ge1$. Choose $M$
larger than the previous return time, with initial time zero.
Take $r<2^{-j-1}$ so that $\overline B(x,r)\subset\intr B_*$
and $g^i B(x,r)\cap B(x,r)=\varnothing$ for $1\le i\le M$.
This is possible since the first $M$ images of $x$ miss $x$.
Poincar\'e recurrence for the finite invariant volume of $D$
gives a recurrent $x'$ as close as desired to $x$ in $B(x,r)$.
Let $n_j>M$ be its first positive return time to this ball.
Use \eqref{eq:lift} with $i=0$ and $K_{x,r,x'-x}$ to obtain
$G^{(j)}$ with return $g_j$. Since $g^i x'$ misses $B(x,r)$ for
$1\le i<n_j$, we have
\[
   g_j^i x=g^i x'\quad (1\le i\le n_j),\qquad
   |g_j^{n_j}x-x|<2^{-j-1}.
\]
The cost can be made arbitrarily small with $G^{(j-1)}$ and $r$
fixed, independently of $n_j$.

More precisely, put $W^{(j)}=G^{(j)}-G^{(j-1)}$. Choose $x'$ with
$|x'-x|<r/4$ so that
\[
 \norm{W^{(j)}}_{C^{j+2}}<2^{-j-3}\eps_0,\qquad
 \two{W^{(j)}}<2^{i-j-1}b_i\quad(1\le i<j).
\]
Here $b_i>0$ was chosen after step $i$ so that
$|f_{\widetilde G}^{n_i}x-x|<2^{-i}$ whenever
$\two{\widetilde G-G^{(i)}}<b_i$. Such a $b_j$ exists at
the end of the present step by continuity for the fixed time $n_j$.
For each fixed derivative order the series of increments has
a summable tail, and its limit $G_*$ is smooth. The $C^2$ tail
after step $i$ is at most $b_i/2$, so $f_{G_*}^{n_i}x\to x$.
The negative iterates and the cycle persist by continuity for
each fixed iterate.

There is a common neighborhood of $\Gamma$ untouched by all the
recurrence changes. In fact the support of $W^{(j)}$ is contained in
the trace from $B_*$ under $G^{(j-1)}$ over $[0,1]$. The backgrounds
$G^{(j)}$ together with $G_*$ form a compact family in $C^2$
and all have the same parametrized cycle. The union of these
traces over this family is compact by continuous dependence.
It misses $\Gamma$ by uniqueness and the choice of $B_*$. This
also keeps the simple return matrix at $p$ unchanged.

\subsubsection*{The stable target and the order of choices}
Write $f=f_{G_*}$ and $g=f^q$. Since $x$ is recurrent and $f$
is invertible, the closed invariant set $\omega_f(x)$ contains
$x$, all its predecessors and their limit point $p$.
We need a point in $\omega_f(x)\cap\Ws_f(p)$ different from $p$.

First choose a small closed ball $B$ around $p$ in an adapted
norm for $g$, missing $x,\ldots,f^{q-1}x$. We verify that forward
trapping under $g$ in $B$ implies convergence to $p$. In coordinates
centered at $p$ write $g(z)=A z+R(z)$, where $A=A_s\oplus A_u$
in the stable and unstable splitting. Use the maximum of the two
adapted norms, with $\op{A_s},\op{A_u^{-1}}\le\lambda<1$ in these
norms. Shrink $B$ so that $|R(z)|\le\gamma|z|$ there, with
$\lambda+\gamma<1$. For any forward orbit $z_k=(s_k,u_k)$
remaining in $B$, set $M=\limsup_{k\to\infty}|z_k|$. The stable
equation and the unstable equation solved backwards yield
\[
  \limsup_k |s_k|\le(\lambda+\gamma)M,\qquad
  \limsup_k |u_k|\le\lambda(1+\gamma)M.
\]
Thus $M=0$. Such a point lies in the local stable disk for $g$
by \cite[Theorem~3.1]{AM}.

Take $n_i\to\infty$ with $f^{n_i}x\to p$ and take the longest
string of nonnegative times
\[
   f^{a_i}x,\ f^{a_i+q}x,\ \ldots,\ f^{n_i}x\quad\text{in }B .
\]
Its length tends to infinity by continuity of each fixed inverse
iterate of $g$. If some $a_i$ stayed bounded along a subsequence,
one fixed iterate of $x$ would be forward trapped under $g$.
Convergence to $p$ along that residue class and continuity of
$f^l$, $0\le l<q$, would imply that the forward orbit of $x$
approaches the cycle, contradicting recurrence of $x$ off it.
Thus $a_i\to\infty$. A subsequential limit $y$ of $f^{a_i}x$
belongs to $\omega_f(x)$. For every fixed $k\ge0$, closedness
of $B$ gives $g^k y\in B$, whereas $g^{-1}y\notin\intr B$ by
maximality of the strings. Hence $y\ne p$ and $g^k y\to p$.
Each $g^k y$ is nonperiodic and belongs to both $\omega_f(x)$
and $\Ws_f(p)$. Replacing $y$ by such a point lets us choose it
arbitrarily close to $p$.

Put $b=2d$ and $A=D(f^q)(p)$. Simplicity gives a real basis $T$
and orthogonal $O_r$ such that
\[
   A^r T=T O_r\diag(\lambda_i^r),\qquad
   \lambda_1\ge\cdots\ge\lambda_b>0 .
\]
Each conjugate pair is a rotation times its modulus in a real
two-plane. Repeated moduli are allowed. The following order
avoids a circular choice of constants.
\begin{enumerate}
\item Fix $0<\delta<1/4$ so that the constant in \eqref{eq:cost}
at the fixed background $G_*$, multiplied by $\delta$, is less
than $\eps_0/4$. Set $c_0=\sigma_{\min}(T)/2$, $C_0=2\op T$,
$M_*=40^b$, $D_*=12/\delta$. Fix a finite integer $k$ so large
that
\begin{equation}\label{eq:k}
                C_0 D_*^{M_*}/(\delta k)<c_0/4 .
\end{equation}
\item Set $N=bk$, $a_1=1$ and
\[
 a_{i+1}=a_i(\lambda_i/\lambda_{i+1})^{ik},\qquad
 w_r=\min_i a_i\lambda_i^r\quad(1\le r\le N).
\]
Since
\[
  \frac{a_i\lambda_i^r}{a_{i+1}\lambda_{i+1}^r}
       =(\lambda_i/\lambda_{i+1})^{r-ik},
\]
the minimum on the block $(i-1)k<r\le ik$ is attained at $i$.
\item With $D_a=\diag(a_i)$ and $U=(-1,1)^b$, choose $u_*\in U$
in the interior of a tile as below. Take $y$ sufficiently near
$p$, then $\rho>0$ small, and put
\[
 \Phi(u)=y+\rho T D_a(u-u_*),\quad
 \Phi_r=f^{rq}\circ\Phi,\quad s_r=\rho w_r .
\]
By continuity one can impose, for all $1\le r\le N$,
\[
 \sup_{z\in\Phi(\overline U)}
 \norm{(Df^{rq}(z)-A^r)T D_a}<c_0 w_r .
\]
There are only finitely many inequalities with fixed positive
right hand sides. For $u,v\in\overline U$, integration on the
segment from $v$ to $u$ gives
\[
 \left|\Phi_r(u)-\Phi_r(v)-\rho T O_r
         \diag(a_i\lambda_i^r)(u-v)\right|\le c_0s_r|u-v|.
\]
The linear term has norm at least $2c_0s_r|u-v|$. In direction
$e_i$ in block $i$ its norm is at most $\op T s_r|u-v|$. Thus
\begin{align}
 |\Phi_r(u)-\Phi_r(v)|&\ge c_0s_r|u-v|,\label{eq:lower}\\
 |\Phi_r(u)-\Phi_r(v)|&\le C_0s_r|u-v|
 \quad (u-v\in\R e_i,\ (i-1)k<r\le ik).\label{eq:upper}
\end{align}
The lower estimate is a bound for pairs of points on the whole
cube, as needed to control inverse images of balls.
\end{enumerate}

Let $V_j=f^j(\Phi(U))$ for $0\le j\le Nq$. Call precisely the
levels $V_{rq}$, $1\le r\le N$, active. Taking $y$ sufficiently
far along its forward $g$-orbit places every $f^{rq}y$ in $V$.
The points $f^j y$, $0\le j\le Nq$, are distinct and miss the
closed past $\{x\}\cup\mathcal P^-$ of $x$. Indeed a common
point would make the forward orbit of $x$ approach the cycle,
and none of these points is periodic. Also
$y\notin\overline{\{f^j y:j>0\}}$, since the only accumulation
points of this forward orbit belong to the cycle. By compactness
and continuity for finitely many iterates, we may now decrease
$\rho$ so that the closures of all levels are pairwise disjoint,
miss $\{x\}\cup\mathcal P^-$, and the active closures lie in $V$.
At the same time $\overline V_0$ misses the strict future of $y$.
In particular $f^{Nq+j}y\notin\overline V_l$ for $j>0$ and
$0\le l\le Nq$, by pulling back $l$ times. At this point all
levels are fixed, before any waiting time for a visit of $x$ is
chosen.

\subsection{Realizing all visits by one perturbation}\label{sub:interference}
We must realize all the prescribed moves by a \emph{single}
postcomposition. To this end we retain a label for each move
and keep a complete list of the steps on which that map is
evaluated.

Tile $U$ by maximal dyadic cubes $Q$ whose closed concentric
eightfold dilates lie in $U$. Assign each visit on a common
face to one incident cube. Write $l_Q$ for its side length.
For every $u\in\overline Q$ the eightfold dilate and failure
of the parent test give
\begin{equation}\label{eq:whit}
 \tfrac72 l_Q \le \dist_\infty(u,\partial U)\le 9l_Q .
\end{equation}
For $v\in\overline{Q'}$ with $|v-u|_\infty\le l_Q$, the distance
to the boundary lies between $\tfrac52 l_Q$ and $10 l_Q$.
Consequently
\[
  \tfrac5{18}l_Q\le l_{Q'}\le\tfrac{20}7 l_Q .
\]
In particular all tiles whose closures meet that closed ball
have side between $l_Q/4$ and $4l_Q$ and are contained in the
sup norm ball of radius $5l_Q$. Comparing volumes of disjoint
interiors gives at most $40^b=M_*$ such tile labels. This also
covers all boundary coincidences.

Stop at a positive visit of $x$ to $\Phi(\intr Q_*)$, where
$Q_*$ is the tile containing $u_*$. Such a visit exists since
$y\in\omega_f(x)$. List all visit times to $V_0$ through this
stopping time as $t_1<\cdots<t_l$, with the assigned tile of
each visit. Consecutive times differ by more than $Nq$, by
disjointness of the levels. Starting with $i_1=1$, let $j_h$
be the last index carrying the label of $i_h$. If $j_h<l$,
put $i_{h+1}=j_h+1$. The resulting pairs $(i_h,j_h)$ have
distinct labels, allow $i_h=j_h$, and end with $j_h=l$.
Write $\Phi(u)=f^{t_{i_h}}x$, $\Phi(v)=f^{t_{j_h}}x$ for a pair
of label $Q$. For the final pair replace $v$ by $u_*$, which
lies in the same tile since the stopping visit has label $Q_*$.
We prescribe a passage from $\Phi(u)$ to $\Phi_N(v)$.

Join $u$ to $v$ within $\overline Q$ by $N$ coordinate steps
$u_0,\ldots,u_N$, changing coordinate $i$ in $k$ equal steps
in block $i$. Use $q$ applications of $f$ followed at the last
output by
\[
  \Phi_r(u_{r-1})\longmapsto\Phi_r(u_r),\qquad
  |\Phi_r(u_r)-\Phi_r(u_{r-1})|\le C_0 s_r l_Q/k
\]
by \eqref{eq:upper}. Retain the label $Q$ even when $u_r$ lies
on a face. Before the first pair follow the original orbit from
$x$ to $f^{t_1}x$. Between two pairs follow that orbit from
$f^{t_{j_h}+Nq}x$ to $f^{t_{i_{h+1}}}x$. After the final passage
the prescribed endpoint is $f^{Nq}y$. Record each of the $N$
moves per pair, including moves with zero displacement.

\begin{lemma}\label{lem:record}
Write the resulting finite list of unit steps as
\[
    b_i \overset{f}{\longmapsto} c_i
         \longmapsto b_{i+1},\qquad b_0=x,\quad b_m=f^{Nq}y.
\]
Every $c_i$ in an active level has a recorded move, even when
$c_i=b_{i+1}$. In each active level the original recorded
moves have distinct labels. When two moves in one level occur
at $i<j$, replace steps $i,\ldots,j$ by the single recorded step
$b_i\mapsto c_i\mapsto b_{j+1}$ with the earlier label.
After any number of such splices every output in an active
level is still recorded, and its terminal prescription lies
in that same level. The two endpoints of the list are unchanged.
\end{lemma}

\begin{proof}
A complete passage stays in its successive levels. The $q-1$
intermediate outputs in each group lie in inactive levels.
A hit of an unchanged step to $V_{rq}$ at original time $t$
forces $f^{t-rq}x\in V_0$. On the initial segment $1\le t\le t_1$
this is impossible by exclusion of the closed past and the
definition of $t_1$. On a segment between pairs the output
time satisfies
\[
      t_{j_h}+Nq<t\le t_{j_h+1},\qquad
      t_{j_h}<t-rq<t_{j_h+1},
\]
contradicting consecutiveness of these two visit times.
In particular the output at the resumption time itself belongs
to the preceding recorded passage. This covers all residues
modulo $q$, and each label occurs just once per active level.

In a splice only the prescription at $c_i$ changes. Both $c_i$
and $b_{j+1}$ lie in the same active level by the inductive
hypothesis. If a successor remains, it starts at precisely
$b_{j+1}$, so its evaluation under $f$ is unchanged. Every
unrecorded step that survives is an original unrecorded step.
Thus no new input to the postcomposition is introduced and no
label is duplicated. The same argument applies when the deleted
block includes the last step, since its endpoint is retained.
\end{proof}

\subsubsection*{Disjoint balls with uniform relative displacement}
At each recorded move in $V_{rq}$ start with the closed Euclidean
ball of center $c_i$ and radius $R_0(Q,r)=C_0s_r l_Q/(\delta k)$.
Thus the required displacement is at most $\delta R_0(Q,r)$.
Whenever two current balls in the same level intersect, order
their steps by time, call their radii $R,S$ in that order, and
apply the splice of Lemma~\ref{lem:record}. Give the new move
the earlier center, its current label, and radius
\begin{equation}\label{eq:grow}
                      R'=3\max(R,S)/\delta .
\end{equation}
The centers are at distance at most $R+S$. Hence the new ball
contains both old balls, and the distance from the earlier center
to the later target is at most $R+S+\delta S\le\delta R'$.
Delete all intermediate steps and their balls on every level.
Continue until no intersecting pair in a common level remains.
This terminates since the list strictly shortens. It has at least
one step throughout. Each surviving ball has a binary tree of
mergers, with the original balls as leaves. At one level the
trees have disjoint sets of original labels, by
Lemma~\ref{lem:record} and deletion of all discarded trees.

\begin{lemma}\label{lem:pack}
All balls arising in this algorithm lie inside their own active
levels. A current ball of label $Q$ at level $rq$ has radius
at most $D_*^j R_0(Q,r)$, where $j$ is the depth of its binary
merger tree and $j<M_*$.
\end{lemma}

\begin{proof}
For a ball satisfying the radius bound with $j\le M_*$,
\eqref{eq:k} makes its radius less than $c_0 s_r l_Q/4$.
Its center is $\Phi_r(u)$ with $u\in\overline Q$.
Since $\Phi_r$ is a diffeomorphism on a neighborhood of the
closed cube, the boundary of $V_{rq}$ is $\Phi_r(\partial U)$.
Equations \eqref{eq:lower} and \eqref{eq:whit} place this boundary
farther away than the radius. The inverse image of the whole
ball thus lies within sup distance $l_Q/4$ of $u$. This implication
holds also for the candidate depth $M_*$.

The initial balls have depth zero. For intersecting balls
already covered by the induction, pull a point in their
intersection back by $\Phi_r$. The two center coordinates then
differ by at most $(l_Q+l_{Q'})/4$ in the sup norm. Applying
\eqref{eq:whit} from the larger tile gives comparability within a
factor four. If the earlier label is $Q$ and the depths are
$j_1,j_2$, put $j=1+\max(j_1,j_2)\le M_*$. Then
\[
 R'\le \frac{3}{\delta}D_*^{j-1}
       \max\{R_0(Q,r),R_0(Q',r)\}\le D_*^j R_0(Q,r).
\]
The bound at this candidate depth already places the new ball
in $V_{rq}$. It contains every leaf center. All their inverse
images lie within $l_Q/4$ of the earlier center coordinate, so
each leaf tile meets that same ball in the sup norm. The packing
bound after \eqref{eq:whit} and distinctness of the leaf labels
give at most $M_*$ leaves. A binary tree of depth $j$ in which
each internal vertex has two children has at least $j+1$ leaves,
by counting the siblings along a longest path. Thus $j<M_*$.
This closes the induction independently of the number of visits.
\end{proof}

All surviving closed balls are disjoint, also across levels by
Lemma~\ref{lem:pack}. Relabel the final list by $0\le i<m$.
For the remaining recorded indices $I$, let $R_i$ be the
corresponding radii and $v_i=b_{i+1}-c_i$. Put
\[
        K=\sum_{i\in I}K_{c_i,R_i,v_i},\qquad h=\varphi_K^1 .
\]
This includes zero moves with zero Hamiltonian. By construction
$|v_i|\le\delta R_i<R_i/4$ for a nonzero move. The whole
translation segment is inside the region where its cutoff is
one and all other summands vanish. Hence $h(c_i)=b_{i+1}$
for $i\in I$. For $i\notin I$ the output $c_i$ is outside
all active levels by Lemma~\ref{lem:record}, so again
$h(c_i)=c_i=b_{i+1}$. These identities verify the entire list
for the single map $F_0=h\circ f$. Formula~\eqref{eq:lift} with
$i=1$ realizes it with cost less than $\eps_0/4$ by
\eqref{eq:cost}, uniformly in $m$ and the number of translations.

The closed past of $x$ misses the supports. Thus
$F_0^{-1}=f^{-1}h^{-1}$ gives the old predecessors, starting
at $x$ itself. At the final endpoint $f^{Nq}y$ the next
unperturbed output and every subsequent one miss all levels.
It follows that
\begin{equation}\label{eq:tails}
 F_0^{-j}x=f^{-j}x,\qquad
 F_0^{m+j}x=f^{Nq+j}y\qquad (j\ge0).
\end{equation}

\smallskip
\begin{proof}[Completion of the proof of Proposition~\ref{prop:connect}]
By \eqref{eq:tails} the two tails accumulate only on the cycle.
In particular $x$ cannot be periodic, since its past tends to
the cycle and $x$ is off it. Take a ball about $x$ compactly
contained in $V$ and missing the cycle and all other iterates of
$x$. Postcompose $F_0$ with the time-one map of a cutoff of
$s|z-x|^2/2$ in this ball. Denote the result by $F$. The whole
orbit of $x$ is fixed as a sequence and only the incoming
derivative at $x$ changes. More precisely, for $k\ge1$,
\[
   DF^k(x)=DF_0^k(x),\qquad
   DF^{-k}(x)=DF_0^{-k}(x)e^{-sJ}.
\]
Thus \eqref{eq:tangentdecay} keeps the stable tangent fixed and
rotates the unstable tangent by $e^{sJ}$.

Both tangents are Lagrangian by symplectic invariance and
contraction in the respective time directions. For any two
Lagrangians $P,Q$, one has $e^{sJ}P\cap Q=0$ for all sufficiently
small nonzero $s$. Otherwise choose unit $v_i\in P$,
$e^{s_iJ}v_i\in Q$ with $s_i\to0$, $s_i\ne0$, and $v_i\to v$.
Then $v\in P\cap Q$, and
\[
 0=\omega_0\big(v,(e^{s_iJ}-I)v_i/s_i\big)
           \longrightarrow\omega_0(v,Jv)=1 .
\]
This handles multiple tangencies. Apply \eqref{eq:lift} at the
smooth background realizing $F_0$, keeping the ball fixed and
choosing $s\ne0$ small enough for a cost below $\eps_0/4$.

The length $m$ after splicing may have any residue modulo $q$.
With $p_i=F^i p=f^i p$, \eqref{eq:tails} gives
\[
 F^{-kq}x\longrightarrow p,\qquad
  F^{kq}x=f^{(N+k)q-m}y\longrightarrow p_{-m}
 \quad(k\to\infty),
\]
where the displayed equality holds for $kq\ge m$. Thus for
$G_0=F^q$ we have obtained a transverse intersection from $p$
to $p_{-m}$. Put $L=q/\gcd(q,m)$. For $0\le j<L$, the points
$F^{-jm}x$ are transverse intersections from $p_{-jm}$ to
$p_{-(j+1)m}$ for $G_0$, since $F$ commutes with $G_0$.

For clarity, suppose a transverse intersection from $p$ to
$p_{-jm}$ has already been obtained, with $1\le j<L$.
Take a small $d$-disk in $\Wu_{G_0}(p)$ through this intersection
and a compact $d$-disk in $\Wu_{G_0}(p_{-jm})$ containing
$F^{-jm}x$ in its interior, disjoint from the cycle.
By the inclination lemma \cite[Theorem~12.6.1]{FH}, some forward
$G_0$-iterate of the first disk contains a subdisk arbitrarily
$C^1$ close to the second. Its transverse crossing with a local
piece of $\Ws_{G_0}(p_{-(j+1)m})$ persists by the implicit
function theorem. The new crossing is off the cycle and lies
on $\Wu_{G_0}(p)$ by invariance. Induction gives a transverse
intersection from $p$ to $p_{-Lm}=p$, using $x$ directly if
$L=1$. We retain the full orbit of this same-phase point.

The four costs sum to less than $\eps_0$. Every lift after the
possible spectral adjustment misses $\Gamma$ on a common
neighborhood, by the compact trace argument for recurrence
and finiteness of the remaining supports. In particular a
simple initial spectrum permits the entire perturbation to
vanish near $\Gamma$.
\end{proof}

\section{Construction of the limiting return map}\label{sec:limit}

We prove Proposition~\ref{prop:local} in two steps. The induction
gives a single $C^2$ limit and controls all periodic points off
the coordinate disks. We then use the disk dynamics to obtain the
remaining homoclinic intersections and the precise counts of cycles.

\subsection{Doubling the period cutoff}\label{sec:ind}
We combine the preceding operations in the period induction
of \cite[Section~4.2]{Sh}. At each stage we retain two kinds
of data. We keep the short periodic returns with their first
derivatives, and we keep pieces of invariant manifolds and
specific connecting trajectories. The latter data will allow
us to pass to the limit at individual intersections.

\begin{proposition}\label{prop:ind}
Put $Q_j=3\cdot 2^j$. Starting from Proposition~\ref{prop:base},
one can construct smooth Hamiltonians $H_j$ satisfying
\eqref{eq:local} and converging in $C^2$ to a Hamiltonian $H$.
Their flows preserve every $D_\ell$, as does the limiting flow.
They keep the value, gradient and spatial Hessian of $H_0$ at the
origin for every time. Write $f_j=f_{H_j}$. All periodic points
of $f_j$ of period $m<Q_j$ are hyperbolic, and for each such $m$,
\begin{equation}
 {\quad\Fix(f_H^m)=\Fix(f_j^m),\qquad
 D(f_H^m)(x)=D(f_j^m)(x)\quad(x\in\Fix(f_j^m)).\quad} \label{eq:ind1}
\end{equation}
The limiting map $f=f_H$ and each $f|_{D_\ell}$ are
Kupka--Smale. Every periodic point outside $\D$ has a
transverse homoclinic point of the same phase.

Optionally, at each step one can retain a cycle of sufficiently
large prime period $p_j>2Q_j$, with $p_j$ strictly increasing.
Its return at a chosen phase is $e^{h_jZ}$ with
$0<h_j<2^{-j}$. One can take either
\begin{equation}\label{eq:markZ}
 \begin{aligned}
 Z&=\bigoplus_{\ell=1}^d\diag(1,-1)
     &&\text{on a cycle in }D_1,\\
 Z&=\bigoplus_{\ell=1}^d\diag(\ell,-\ell)
     &&\text{on a cycle off }\D,
 \end{aligned}
\end{equation}
where the second choice applies for $d\ge2$.
\end{proposition}

\subsubsection*{Data kept at a finite stage}
A marked cycle is one of the additional cycles in
\eqref{eq:markZ}. At the beginning of stage $j$ let
$\mathcal M_j$ contain all phases of earlier marks, including
those beyond the current cutoff, and put
\[
  \Pset_j=\mathcal M_j\cup\bigcup_{1\le m<Q_j}\Fix(f_j^m).
\]
This is a finite hyperbolic set. We maintain \eqref{eq:invariant}, a
rotation collar beginning strictly inside $|w|=4/5$, and disks
$S_{j,a},U_{j,a}$ satisfying \eqref{eq:nest} for all $a\in\Pset_j$.
For each cycle of $\Pset_j$ outside $\D$ we also keep one
complete transverse homoclinic orbit, including the limiting
cycle. Denote their finite union by $C_j$. For the initial
Hamiltonian, Proposition~\ref{prop:base} and
Section~\ref{sec:prepare} give the fixed point, the two-cycles,
the splitting at zero, and
$D_w^2H_0\ge(97\pi/100)I$. Choose small initial disks as
above. We have $C_0=\varnothing$ since all these cycles are
on the disks.
The optional marks are inserted at the end of a stage, after
the new short cycles have been treated.

For brevity put $Q=Q_j$, $S=S_j$, $U=U_j$. Protect the compact
set
\begin{equation}\label{eq:union}
             E_j=\Rset_{H_j}(S,U)\cup\mathcal C_{H_j}(C_j).
\end{equation}
Any periodic trajectory meeting it belongs to $\Pset_j$.
Indeed, intersection in space and time forces equality of the
two solutions through that point, up to an integer shift.
One of the section points thus belongs to $S$, $U$ or $C_j$.
A periodic point asymptotic in either direction to a given
periodic phase equals that phase, by taking a common multiple of
the two periods. The argument continues to hold after any
modification vanishing near $E_j$. All its segments are still
solutions, with the same forward dynamics on $S$, backward
dynamics on $U$, and two-sided dynamics on $C_j$.
This proves the protection property of Section~\ref{sec:prepare},
including for marks of period above the cutoff. The compact
set $E_j$ misses the rotation collar, since no point of that
collar is asymptotic to an interior periodic cycle.

\subsubsection*{Choice of the tolerances}
At the start of stage $j$, the smooth $H_j$ agrees with $H_\beta$ for
$|w|\ge R_j$ for some $R_j<4/5$. All periodic points of $f_j$ of period
$m<Q_j$ and all earlier marks are hyperbolic, regardless of
the periods of the marks. The following displacement tests
involve the actual fixed sets for $m<Q_j$.

Put $P_{j,m}=\Fix(f_j^m)$ for $1\le m<Q_j$. This is a compact
set of isolated points, hence finite. Define
\begin{align*}
 L_j&=\un{D_w^2H_j},\qquad C_{j,m}=m e^{mL_j},\\
 E_{j,m}&=\{x\in D:\dist(x,P_{j,m})\ge 1/(j+1)\},\\
 \mu_{j,m}&=\min_{x\in E_{j,m}} |f_j^m(x)-x| .
\end{align*}
Ignore empty $E_{j,m}$ and set the distance to an empty $P_{j,m}$ equal
to infinity. Every remaining minimum is positive by compactness.

For any $C^2$ Hamiltonian $G$ with the same outer condition, compare
the two trajectories from $x$. Add and subtract $J\nabla_wH_j$ at the
$G$-trajectory. Gronwall's inequality gives
\begin{equation}
      \un{f_G^m-f_j^m}\le C_{j,m}\one{G-H_j}. \label{eq:ind2}
\end{equation}
Only $H_j$ supplies the Lipschitz constant. No uniform bound on the
Hessian of the comparison Hamiltonians is needed here.

Take $0<e_0<\pi/40$, $0<e_j<e_{j-1}/2$ for $j>0$, imposing in addition
$2e_j C_{j,m}<\mu_{j,m}$ for each applicable $m<Q_j$. This finite list
is feasible, however small the displacements become. Then
\begin{equation}
 \one{G-H_j}<2e_j\quad\Longrightarrow\quad
 \Fix(f_G^m)\subset\{x:\dist(x,P_{j,m})<1/(j+1)\}. \label{eq:ind3}
\end{equation}

\subsubsection*{Preparing and connecting the new cycles}
Apply Lemma~\ref{lem:prepare} with $\mathcal E=E_j$ and
tolerance $e_j/16$ to obtain $\widehat H_j$. Apply
Lemma~\ref{lem:window} with tolerance $e_j/4$ to obtain $W_j$.
Write $V_j=\un{\nabla_w\widehat H_j}$. The hyperbolic marks
are already protected in both steps, including when their
periods first enter the new window.

Let $G=\widehat H_j+W_j$ and $g=f_G$. The old pieces still
satisfy \eqref{eq:nest}. All fixed points of $g^m$ for $m<2Q$
are hyperbolic. Enlarge the list of phases to include all of
them. The cycles that have not previously been listed form a finite
family of minimal periods
in $[Q,2Q)$.

For each new cycle outside $\D$, apply Proposition~\ref{prop:connect}
in turn. In its protected set $E$ include $E_j$, the trajectories
of all other cycles on the enlarged list, and the complete traces
of all homoclinic orbits already chosen at this stage together
with their limiting cycles. This is compact and disjoint from
the current cycle, by the argument for \eqref{eq:union}. The
proposition preserves the current trajectory but may change
its linearization slightly. This is why we use it before freezing
the new derivatives. Take one resulting same-phase transverse
homoclinic point and retain its full orbit and limiting cycle.
Adjoin all these sets to $C_j$ to form the provisional
$C_{j+1}$. A mark inserted at the end of this stage may add
one more connection.

Require the sum of these changes to cost less than $e_j/16$
in $C^2$. Throughout, the fixed sets for $m<2Q$ are unchanged.
Indeed all their trajectories are fixed. To justify the exclusion
of new zeros, fix $m<2Q$ and a zero $z$ of $g^m-I$, and put
$A_z=Dg^m(z)-I$. On a small convex ball about $z$ any sufficiently
nearby return $\widetilde g$ satisfies
\[
 \sup_x\op{D\widetilde g^m(x)-I-A_z}
                  <\tfrac12\minus(A_z).
\]
Here we use $C^1$ dependence of the fixed finite iterates in the
$C^2$ topology of Hamiltonians. Since $\widetilde g^m(z)=z$,
integration along segments bounds the displacement at $x$
below by $\minus(A_z)|x-z|/2$. Off these finitely many balls
the original displacement has a positive minimum. Take a common
tolerance over all $m<2Q$, also preserving hyperbolicity, before
apportioning it among the finitely many connections.

Each new phase is outside $S\cup U$, by periodicity and
asymptoticity. Choose the new local stable and unstable disks
so small that they avoid all old disks and meet one another
only at their own centers. The new phases form complete cycles,
so the one-step inclusions can be arranged simultaneously.
Intersection of these disks with $C_{j+1}$ is allowed.

Apply Lemma~\ref{lem:step} to this enlarged family with
$C=C_{j+1}$ and cost less than $e_j/16$ in $C^2$. Denote by $G_j^+$ the resulting Hamiltonian.
As above, choose the change small enough to preserve the
fixed sets for $m<2Q$. Take the enlarged stable family as
$S_{j+1}$ and the images of the enlarged unstable family as
$U_{j+1}$. These satisfy \eqref{eq:nest}. All old trajectories,
their linearizations, the indicated stable and unstable segments,
and the complete previously chosen connections are unchanged.
All changes at this finite stage are compactly supported in
$|w|<4/5$. If there is no further insertion put $H_{j+1}=G_j^+$.

\subsection{An optional marked orbit of prime period}\label{sub:prime}
There is a closed annulus $A=\{a\le|w|\le b\}$ contained in
the region where $G_j^+=H_\beta$, strictly inside $4/5$ and
farther out than all earlier marked annuli. Take $a>0$. This
annulus misses the protected pieces and connections. All
changes in this subsection are supported in its interior.
The boundary spheres stay invariant and the dynamics outside
are unchanged. For $g^+=f_{G_j^+}$,
\[
 \min_{\substack{x\in A\\1\le m<2Q}} |(g^+)^m(x)-x|
 \ \ge\ 2a\min_{\substack{1\le \ell\le d\\1\le m<2Q}}
             |\sin(\pi m\beta_\ell)|>0 .
\]
By \eqref{eq:ind2} based at $G_j^+$, fix $\delta_j>0$ with
$\delta_j<e_j/16$ so that every change supported in $\intr A$
of $C^1$ norm less than $\delta_j$ preserves positive displacement
there for $1\le m<2Q$. Require the \emph{sum} of the full $C^2$
norms of the changes in this insertion to be below $\delta_j$.
In particular the bound controls the rational approximation
and the change of the linearized return separately.

Choose a radial cutoff $\chi$ in the interior of $A$ equal
to one on a smaller open annulus. For an off-disk mark multiply
this cutoff by a smooth function of the ratios $|w_i|^2/|w|^2$
which is one near $(1/d,\ldots,1/d)$ and supported away from
the vertices of the simplex. Denote the result again by $\chi$.
For a prime $p=p_j>2Q$ greater than all earlier marked periods,
take $k_\ell$ nearest to $p\beta_\ell$, set $\gamma_\ell=k_\ell/p$
and add $\chi(H_\gamma-H_\beta)$. Its full $C^2$ norm is bounded
by $C(A,\chi,d)/p$. In the interior of the plateau $\chi=1$
the coordinate moduli are constant along orbits and the flow is
\begin{equation}\label{eq:plateau}
 \Phi(t)=\bigoplus_{\ell=1}^{d} e^{2\pi\gamma_\ell tJ_2},
                    \qquad \Phi(p)=I .
\end{equation}
For large $p$ no $k_\ell$ is divisible by $p$, since each
$\beta_\ell$ has positive distance from $\Z$. Choose $w_*$
in the open plateau on the first complex axis in the first
case of \eqref{eq:markZ}, and with all coordinate moduli equal
and nonzero in the second. Then $z(t)=\Phi(t)w_*$ has minimal
integer period $p$. A neighborhood follows the same linear
flow. The derivative of the $p$th return is $I$, so
Lemma~\ref{lem:localize} cannot be applied at this point.

\subsubsection*{Quadratic changes along the branches}
Fix a smooth function $\psi$ on $[0,\infty)$ supported in $[0,1)$
and equal to one near zero. For a smooth symmetric $p$-periodic
profile $B(t)$ and $0<r\le1$ put
\begin{equation}\label{eq:branch}
 \begin{aligned}
 F(t,v)&=\tfrac12\psi(|v|^2/r^2)\langle B(t)v,v\rangle,\\
 \mathcal W_{B,r}(t,w)&=\sum_{k=0}^{p-1}
            F\big(t+k,w-z(t+k)\big).
 \end{aligned}
\end{equation}
For fixed $p$ choose the radius so that the closed branch balls
in each time slice are pairwise disjoint and lie inside the open
plateau. This is possible by compactness and minimality of $p$.
The sum is one-periodic by permutation. At each center the value
and first derivatives vanish and the spatial Hessian is the
corresponding shifted profile. For a mark on a disk use block
diagonal profiles and balls disjoint from all other disks.
Evenness in the normal variables as in \eqref{eq:splitcut} gives
\eqref{eq:invariant}. For an off-disk mark the supports can avoid
$\D$ altogether. Write $M_a=\sup_t\op{B^{(a)}(t)}$ for
$a=0,1,2$, $V=\un{\dot z}$ and $A_2=\un{\ddot z}$.

\begin{lemma}\label{lem:moving}
With a constant depending only on $\psi$ and the dimension,
the full derivatives satisfy
\begin{equation}\label{eq:moving}
 \begin{aligned}
 \un{\mathcal W_{B,r}}&\le C r^2 M_0,\\
 \un{D\mathcal W_{B,r}}&\le C\big((1+V)rM_0+r^2M_1\big),\\
 \un{D^2\mathcal W_{B,r}}&\le C\big(((1+V)^2+rA_2)M_0\\
                  &\hspace{35mm}{}+(1+V)rM_1+r^2M_2\big).
 \end{aligned}
\end{equation}
The constant is independent of the period, the separation of the
branches and the radius of the balls.
\end{lemma}
\begin{proof}
Substituting $v=r\xi$ gives
\[
  \op{\partial_t^a D_v^b F}\le C r^{2-b} M_a\qquad (a+b\le2),
\]
where the time derivatives hold $v$ fixed. Suppress the integer
shift and write $W(t,w)=F(t,w-z(t))$. Then
\[
 \begin{aligned}
 D_wW&=F_v,& W_t&=F_t-F_v[\dot z],\\
 D_w^2W&=F_{vv},& D_wW_t&=F_{tv}-F_{vv}[\dot z,\cdot],
 \end{aligned}
\]
\[
 W_{tt}=F_{tt}-2F_{tv}[\dot z]+F_{vv}[\dot z,\dot z]-F_v[\ddot z].
\]
In particular $F_{vv}[\dot z,\dot z]$ can be of order $V^2M_0$
even for very small balls. Substitution gives \eqref{eq:moving}.
At every point at most one summand has a nonzero jet, including
at the time seam. Taking suprema therefore costs no factor $p$.
\end{proof}

\subsubsection*{The hyperbolic return}

With $Z$ as in \eqref{eq:markZ} prescribe
\begin{equation}\label{eq:markedprofile}
       B_h(t)=-\frac hp J\Phi(t)Z\Phi(t)^{-1}.
\end{equation}
This profile is symmetric and $p$-periodic since $Z$ is Hamiltonian
and $\Phi(p)=I$. The fundamental matrix of the system obtained by
adding $\mathcal W_{B_h,r}$ along $z$ is $\Phi(t)e^{thZ/p}$, with
return $e^{hZ}$. The skew matrix
$\Omega=\dot\Phi\Phi^{-1}=\bigoplus_\ell 2\pi\gamma_\ell J_2$ is
constant and uniformly bounded in $j$, by the choice of the rational
approximants. We have $V\le\op\Omega$ and $A_2\le\op\Omega^2$.
Since $\Phi$ is orthogonal and $\op Z\le d$,
\[
 \un{B_h}\le dh/p,\quad
 \dot B_h=[\Omega,B_h],\quad
 \un{B_h^{(a)}}\le (2\op\Omega)^a dh/p\quad(a=1,2).
\]
Lemma~\ref{lem:moving} therefore gives
\begin{equation}\label{eq:markcost}
 \two{\mathcal W_{B_h,r}}\le C_{d,\psi}\frac{dh}{p},\qquad
 \one{\mathcal W_{B_h,r}}\le C_{d,\psi}\,r\frac{dh}{p}
\end{equation}
for every admissible radius. By \eqref{eq:moving} the same
constant can be taken for any constant profile $B$, with $dh/p$
replaced by $\op B$.

Choose $p$ large enough that the rational change has full $C^2$
norm less than $\delta_j/3$. Fix an admissible radius $r_j$.
Next choose $0<h=h_j<2^{-j}$ with
$C_{d,\psi}dh_j/p_j<\delta_j/3$. For an off-disk mark the
eigenvalues $e^{\pm\ell h}$ are distinct. Proposition~\ref{prop:connect}
in $\intr A$ now gives the connection at cost less than
$\delta_j/3$ without changing the Hamiltonian near the mark.
The repeated blocks in the first case of \eqref{eq:markZ} would
not give simple spectrum for $d>1$.
For a mark in a coordinate disk the surface argument in
Section~\ref{sub:diskhom} will give the required connection.

Adjoin the new phases to $\mathcal M_{j+1}$ and their small
local stable and unstable disks to the families at stage $j+1$.
For an off-disk mark include the complete transverse homoclinic
orbit and the mark in $C_{j+1}$. These families satisfy
\eqref{eq:nest} since the annulus misses all earlier pieces.
Call the resulting Hamiltonian $H_{j+1}$. All later changes
vanish near the marked trajectory at each finite stage.
It follows that the full two-jet along this trajectory is
the same at every subsequent stage and in the limit.

\subsubsection*{Induction identities}
Whether or not a mark was inserted, for $m<Q_j$ we have
\begin{equation}\label{eq:ind5}
 P_{j+1,m}=P_{j,m},\qquad
 D(f_{j+1}^m)|_{P_{j,m}}=D(f_j^m)|_{P_{j,m}} .
\end{equation}
Every cycle of period less than $2Q$ and every marked cycle is
hyperbolic. For each phase $a\in\Pset_j$ we also have
\begin{equation}\label{eq:exhaust}
 S_{j+1,a}=S_{j,a},\qquad
 U_{j,a}\subset\rint U_{j+1,a},\qquad
 f_{j+1}(U_{j,a})=U_{j+1,f_j a}.
\end{equation}
Here the new family is indexed by the enlarged list of phases,
including all earlier marks. All supports at this stage lie
strictly inside $4/5$, so the next stage again has an outer
rotation annulus.

\subsection{Convergence and the limiting invariant manifolds}\label{sub:converge}
In a tube centered on $z(t)$, the leading term of $D^2W_j$ is $P^TBP$
with $P(a,v)=v-a\dot z(t)$. Thus $\op P^2=1+|\dot z(t)|^2\le 1+V_j^2$.
The remaining terms are bounded in Lemma~\ref{lem:localize} by first
choosing a sufficiently slow logarithmic cutoff and then a sufficiently
small tube. The sizes of derivatives of a coefficient path, the orbit
separations and the inverse return estimates can depend on $j$. They
affect these choices. At a given time and point at most one summand
acts, so \eqref{eq:ind4} uses a maximum over orbits.

Write $\Delta_j=H_{j+1}-H_j$. Preparation, the connections
for the whole new list, the extension of pieces and the optional
insertion cost less than $e_j/16$ each in $C^2$. The remaining
change is $W_j$. By \eqref{eq:ind4} with $\eps=e_j/4$,
\begin{align}
  \one{\Delta_j}&<e_j/2,\notag\\
  \un{D_w^2\Delta_j}&<\pi/Q_j+e_j/2,\notag\\
  \un{D^2\Delta_j}&<(1+V_j^2)\pi/Q_j+e_j/2 . \label{eq:ind6}
\end{align}
By the first estimate and the preparation bound,
\[
   V_j\le\un{\nabla_w H_0}+\sum_{i<j}e_i/2+e_j/16
                  <\bar V:=\un{\nabla_w H_0}+\pi/20 .
\]
Since $Q_{i+1}=2Q_i$ and $e_{i+1}<e_i/2$, the three tails satisfy
\begin{equation}\label{eq:ind7}
 \begin{aligned}
 \sum_{i\ge j}\one{\Delta_i}&<e_j,\\
 \sum_{i\ge j}\un{D_w^2\Delta_i}&\le \frac{2\pi}{Q_j}+e_j,\\
 \sum_{i\ge j}\two{\Delta_i}&\le
            \frac{2(1+\bar V^2)\pi}{Q_j}+e_j\longrightarrow0 .
 \end{aligned}
\end{equation}
Only the first estimate is needed for the displacement tests.
The full $C^2$ tail need not be less than $e_j$.
Completeness gives $H_j\to H$ in $C^2$ up to the boundary, with the
same outer values and \eqref{eq:invariant}. All increments vanish
near the zero orbit. Passage to the limit preserves its value,
gradient and spatial Hessian for every time, even if the common
neighborhood shrinks. No uniform third-derivative estimate follows.

For a spatial unit vector $v$, bound each $D_w^2\Delta_j[v,v]$ from
below by $-\un{D_w^2\Delta_j}$. Since $\sum_j e_j<\pi/20$ and $\sum_j 1/Q_j=2/3$,
the lower bound $97\pi/100$ of Proposition~\ref{prop:base} gives
\begin{equation}\label{eq:ind8}
 D_w^2H\ \ge\
 \pi\left(\frac{97}{100}-\frac23-\frac1{40}\right)I
       =\frac{167\pi}{600}I>\frac{7\pi}{30}I .
\end{equation}
This holds for all partial sums as well. In particular the spatial
Hessian exceeds the lower bound in \eqref{eq:local} by at least
\begin{equation}\label{eq:reserve}
           \sigma_0:=\frac{167\pi}{600}-\frac{7\pi}{30}
                    =\frac{9\pi}{200}.
\end{equation}
The factor $1+\bar V^2$ arising from time derivatives affects
convergence in $C^2$ and does not enter this spatial bound.

\smallskip
\begin{proof}[Completion of the proof of Proposition~\ref{prop:ind}]
\emph{Stabilization of each iterate.}
Fix an integer $m\ge1$. Choose $j_0$ with $m<Q_{j_0}$ and write
$P_m=P_{j_0,m}$. From \eqref{eq:ind5} we have $P_{j,m}=P_m$ and
identical derivatives on $P_m$ for every $j\ge j_0$.
There are two separate inclusions to prove.

For $x\in P_m$, the entire trajectory $z$ starting at $x$ is unchanged
at every later stage. Every later increment vanishes on a neighborhood
of its graph. Those neighborhoods may shrink to the graph. Still, for
$0\le t\le m$, convergence in $C^2$ gives the pointwise identities
\[
  \nabla_w H(t,z(t))=\nabla_w H_{j_0}(t,z(t)),\qquad
  D_w^2H(t,z(t))=D_w^2H_{j_0}(t,z(t)).
\]
The first shows that $z$ solves the limiting equation. The second makes
the variational equations identical along $z$. Consequently $f_H^m(x)=x$
and $D(f_H^m)(x)=D(f_{j_0}^m)(x)$, with the same hyperbolic matrix. This
argument also applies to every marked orbit, from its creation onward.

One can instead use convergence of the return maps in $C^1$ for fixed
$m$. Indeed, \eqref{eq:ind2} with the limiting field as reference gives
uniform trajectory convergence on $[0,m]$. Uniform convergence of the
Hessians and uniform continuity of $D_w^2H$ give convergence of the
coefficients in the variational equations. Gronwall's inequality then
yields uniform convergence of their fundamental matrices.

If $x\in\Fix(f_H^m)$, the first inequality in \eqref{eq:ind7}
gives $\one{H-H_j}<e_j$ for every $j\ge j_0$.
Apply \eqref{eq:ind3} with $G=H$ at each such stage. If $P_m$
is empty the displacement test excludes every such $x$.
Otherwise
\[
         \dist(x,P_m)=\dist(x,P_{j,m})<\frac{1}{j+1}
                             \qquad(j\ge j_0).
\]
Since $P_m$ is closed, $x\in P_m$. This proves \eqref{eq:ind1}.
Applying it also to the proper divisors of $m$ shows that the
minimal periods agree. In particular at every limiting fixed point
of the $m$th iterate,
\[
   \det\big(I-D(f_H^m)(x)\big)
      =\det\big(I-D(f_{j_0}^m)(x)\big)\ne0 .
\]
Thus the graph of every iterate is transverse to the diagonal.
The same is true on each invariant disk by the block decomposition.
Here $m$ is fixed before $j_0$ is chosen. We use no uniform spectral
gap over all periods and make no assertion of uniform hyperbolicity.

With the construction of Section~\ref{sub:prime}, each chosen $p$-cycle
retains its $p$ distinct points and its matrix $e^{hZ}$ at the chosen
representative. The primes increase strictly. Accumulation of these
cycles does not change the argument for any fixed $m$.

\smallskip
\noindent\emph{The selected homoclinic orbits.}
Put $f=f_H$ and fix an arbitrary periodic phase $a\notin\D$ of
minimal period $q$. By \eqref{eq:ind1} there is a finite stage $s$
at which its cycle $\mathcal O$ belongs to $\Pset_s$ and the
construction of its connection has been completed. This includes
a mark, whose connection is made at insertion. By translating the
selected point along its orbit if necessary, take
\[
  z\in\Wu_{f_s}(a)\cap\Ws_{f_s}(a),\qquad z\notin\mathcal O .
\]
This point is transverse for $f_s$. Define
\begin{equation}\label{eq:retained}
 \begin{gathered}
 z_k=f_s^kz,\qquad K=\mathcal O\cup\{z_k:k\in\Z\}\subset C_s,\\
 \widehat K=\{(t\bmod1,\Psi_{H_s}^{t,0}y):
                         y\in K,\ 0\le t\le1\}.
 \end{gathered}
\end{equation}
Both sets are compact, since both tails accumulate only on the cycle.
If a point of the orbit lay on a coordinate disk, two-sided
invariance and convergence along multiples of $q$ would place
$a$ on that disk. Thus $K$ and $\widehat K$ have positive distance
from $\D$ and $\T\times\D$, respectively. These distances may
depend on the cycle.

At stage $s$ the set $\widehat K$ is part of the trace
\eqref{eq:Ctrace} in \eqref{eq:union}. Preparation and localization
avoid it. When further cycles are connected it is in their protected
set. The extension of the unstable disks avoids it by
Lemma~\ref{lem:step}, since the endpoint set \eqref{eq:protected}
contains $C_s$. The new marked annulus misses all these traces.
Consequently the same trajectories remain solutions, and the same
$\widehat K$ is protected at the next stage. Inductively, writing
$\mathcal J^2$ for the two-jet in time and space, we obtain
\begin{equation}\label{eq:frozen}
 \left.\mathcal J^2(H_{j+1}-H_j)\right|_{\widehat K}=0
 \quad(j\ge s),\qquad
 \left.\mathcal J^2H\right|_{\widehat K}
       =\left.\mathcal J^2H_s\right|_{\widehat K}.
\end{equation}
The second equality follows from $C^2$ convergence even if the
untouched neighborhoods shrink at every step. Uniqueness for the
equation and its variational equation gives
\begin{equation}\label{eq:cocycle}
 f^k z=z_k,\qquad Df^k(z)=Df_s^k(z)\quad(k\in\Z).
\end{equation}
For $k<0$ use the same predecessors and invert the corresponding
forward derivatives. Both equalities hold also with $f_j$ in place
of $f$ for every $j\ge s$. Hence $f^{kq}z\to a$ as $k\to\pm\infty$.
The point $z$ remains off $\mathcal O$, since $z$ and the cycle
are unchanged as points of the section. Now \eqref{eq:tangentdecay}
and \eqref{eq:cocycle} give
\[
 T_z\Wu_f(a)=T_z\Wu_{f_s}(a),\qquad
 T_z\Ws_f(a)=T_z\Ws_{f_s}(a).
\]
Their sum is the entire tangent space at $z$. This proves the
homoclinic assertion for \emph{every} off-disk periodic phase of
the chosen limit. Each intersection is identified at one fixed
stage, with no uniform bound on the angles for different cycles.

\smallskip
\noindent\emph{All intersections of invariant manifolds.}
We next prove transversality for every pair of phases, including
intersections never selected during the induction. This gives
a second proof of transversality at the points in
\eqref{eq:retained} once their two-sided asymptotics are known.
For $a\in\Pset_j$, the points of its cycle and their order
are unchanged from stage $j$ on. The segments from $S_j$ in
forward time and those ending in $U_j$ in backward time are
unchanged at the next stage by \eqref{eq:trace}. Since
$S_j\subset S_{j+1}$ and $U_j\subset U_{j+1}$, the very same
segments occur in the next protected family. Induction and
convergence of the evolution on $[-1,1]$ give
\begin{equation}\label{eq:persist}
 f|_{S_j}= f_j|_{S_j},\qquad
 f^{-1}|_{U_j}= f_j^{-1}|_{U_j},\qquad
 f(U_{j,a})=U_{j+1,f a}.
\end{equation}
For the third equality apply the second at $j+1$ to the whole
of $U_{j+1,fa}$ and use \eqref{eq:exhaust}. This requires
only the protected backward map on the enlarged disk.

We verify that the finite-stage disks are intrinsic pieces of
the limiting manifolds and that their centers are interior
points in the intrinsic topology. By \eqref{eq:nest} and
\eqref{eq:persist}, for all $k\ge0$,
\[
 f^k|_{S_j}=f_j^k|_{S_j},\qquad
 f^{-k}|_{U_j}=f_j^{-k}|_{U_j}.
\]
Fix a phase $a$ of period $q$. On $S_{j,a}$ the maps
$f^{kq}$ converge uniformly to $a$ because the corresponding
compact piece for $f_j$ enters a contracting local disk after
finitely many iterates. Choose a local stable chart for $f^q$.
For some $k_0$, every point of $f^{k_0q}S_{j,a}$ and all
subsequent $q$-iterates lie in the chart and converge to $a$.
Hence this image is contained in the local stable disk for
$f^q$. Its inclusion has rank $d$, so it contains a relative
neighborhood of $a$ by the inverse function theorem. Pulling
back gives the required intrinsic inclusion and tangent equality,
also at the boundary by continuity. The same proof for $f^{-q}$
applies to $U_{j,a}$. No common local chart over all stages is
needed.

In fact for each fixed $j$ and $a\in\Pset_j$ one has
\begin{equation}\label{eq:intrinsic-exhaustion}
 \begin{aligned}
 \Wu_f(a)&=\bigcup_{k\ge0}\rint U_{j+k,a},\\
 \Ws_f(a)&=\bigcup_{k\ge0}f^{-k}(\rint S_{j,f^k a}).
 \end{aligned}
\end{equation}
The right sides are contained in the left sides by the preceding
argument. Conversely any $z\in\Wu_f(a)$ has a sufficiently late
backward $q$-iterate in $\rint U_{j,a}$, since the tail converges
in the local unstable disk. Iterating \eqref{eq:persist} gives
\[
  f^k(\rint U_{j,f^{-k}a})=\rint U_{j+k,a}.
\]
Taking $k$ a sufficiently large multiple of $q$ proves the first
equality. The stable assertion follows by taking a sufficiently
late forward $q$-iterate in $\rint S_{j,a}$.

Now let $z\in\Wu_f(a)\cap\Ws_f(b)$. Choose $j$ containing both
cycles. By \eqref{eq:intrinsic-exhaustion}, for some $r,s\ge0$,
$z\in\rint U_{j+r,a}$ and $f^s z\in\rint S_{j,f^s b}$.
The image $f^s z$ belongs to
\[
       \rint U_{j+r+s,f^s a}\cap\rint S_{j+r+s,f^s b}
\]
by \eqref{eq:persist} and the constancy of the stable pieces.
The two tangents there are the limiting manifold tangents and
are transverse by \eqref{eq:nest} at that finite stage.
Pulling back by $f^s$ proves transversality at $z$. This uses
a finite stage depending on the intersection and requires no
uniform angle bound.

For an intersection on a coordinate disk the splitting in
Lemma~\ref{lem:split} also applies to the $C^1$ limit by the same
stable manifold argument. Full transversality forces the two
tangent lines in that disk to be distinct. Since the periodic
derivatives split, each restricted return is hyperbolic. This
proves the Kupka--Smale assertions and completes the proof.
\end{proof}

\begin{corollary}\label{cor:approx}
Suppose $K_j$ are smooth Hamiltonians preserving the disks,
agreeing with $H_\beta$ outside radii $R_j<4/5$ and converging
in $C^2$ to $K$. Assume that all returns for $m<Q_j$ are
hyperbolic, the origin is fixed and
$D_w^2K_j\ge(7\pi/30+\sigma)I$ for a fixed $\sigma>0$.
Then $K$ can be approximated in $C^2$ by Hamiltonians satisfying
\eqref{eq:local} whose returns are Kupka--Smale and have a
transverse homoclinic point at every off-disk periodic phase.
At a sufficiently late starting stage one may retain all the
trajectories in any prescribed finite period range of that
stage.
\end{corollary}
\begin{proof}
Choose $j$ large and start at $K_j$. The list of periodic
points below $Q_j$ is finite and hyperbolic. For each of its
off-disk cycles apply Proposition~\ref{prop:connect} in turn,
protecting the other cycles and the full connections already
obtained with their limiting cycles. This changes the Hamiltonian
by an arbitrarily small amount. It preserves those trajectories
and their hyperbolicity, although an initial linearization may
change. Take fresh local stable and unstable pieces satisfying
\eqref{eq:nest}. Restart the induction at $Q_j$ with this
initial data, using no marks. The gradients of $K_j$ are
uniformly bounded by convergence. After increasing $\bar V$
for the restart, \eqref{eq:ind7} bounds the cost of the new
tail by $2(1+\bar V^2)\pi/Q_j+e_j$. Choose $j$ large and the
initial change and new errors small enough that the spatial
loss is less than $\sigma$. The displacement and exhaustion
arguments are unchanged.
\end{proof}

This applies, for example, to the sequence obtained by omitting
the creation of homoclinic connections and retaining only
the spectral and transversality steps with the same budgets.
If a prescribed short trajectory has already stabilized along
the starting sequence, the approximation keeps it. The assertion
about approximating systems leaves open whether every fixed
limit obtained without the connecting step already has the
off-disk homoclinic property.

\begin{example}\label{ex:limit}
A sequence of smooth, spatially strictly convex Hamiltonians can converge
even in $C^\infty$ while keeping exactly the same hyperbolic points
and derivatives for periods one and two at every finite stage. The
limit can nevertheless acquire an open annulus of degenerate fixed
points.

Choose all $\beta_\ell=1+b$ with $0<b<1/3$ irrational, to be made small.
Use the low-period model $H_0$ with all changes inside $|w|<1/4$. Choose
a smooth $0\le\psi\le1$ supported in $(1/9,4/9)$ and equal to one on
a nonempty open subinterval. Set $s=|w|^2$, $\lambda_n=2^{-n}$, and
\begin{equation}
 G_n(t,w)=H_0(t,w)+\pi b(1-\lambda_n)\int_s^1\psi(u)\,du .
 \label{eq:ind9}
\end{equation}
The correction is constant on the inner region and zero near the boundary.
The inner vector field and return derivatives are unchanged. The two
bounding spheres of the annulus $1/3\le |w|\le 2/3$ are invariant.

On the annulus the time-one map is rotation in every plane through angle $2\pi\alpha_n(s)$, where
\[
       \alpha_n(s)=1+b-b(1-\lambda_n)\psi(s)\in(1,4/3).
\]
Neither $\alpha_n$ nor $2\alpha_n$ is an integer. Thus no point of
the annulus is fixed by the first or second iterate. Its spatial Hessian
is
\[
 D_w^2G_n=2\pi\alpha_n I + 4\pi\alpha'_n\,ww^T
           \ \ge\ (2\pi-4\pi b\un{\psi'})I .
\]
Choose $b$ with $4b\un{\psi'}<1$. This gives a lower bound $\pi I$
there, including in the limit. The earlier lower bound for $H_0$ applies
elsewhere.

Let $\lambda_n$ tend to zero. On the open plateau where $\psi=1$, the
rotation number becomes exactly one. The limiting map equals the identity
there, so all those fixed points have derivative $I$. For each fixed
$r$, the successive differences satisfy $\norm{G_{n+1}-G_n}_{C^r}=O_r(2^{-n})$.

Here the first two periods stabilize. The example fails the growing
hyperbolicity requirement, since rational rotation numbers in the transition
region give degenerate periodic circles. Also, \eqref{eq:ind3} and
the tail bound cannot both hold. A point on the plateau has positive
distance from the common finite-stage fixed set, yet the limiting map
fixes it. For large $n$, \eqref{eq:ind3} at $m=1$ thus forces the tail
to be at least $2e_n$.
\end{example}

\subsection{Minimal periods on the coordinate disks}\label{sec:periods}

We first prove a counting identity on a ball. Its main application
here is to the two-dimensional disks of Section~\ref{sec:prepare}.
A cycle is always counted once, independently of the choice of its
initial point.

\begin{lemma}\label{lem:signrec}
Let $g$ be a $C^1$ symplectic diffeomorphism of a closed $2r$-ball
with no periodic point on the boundary and only hyperbolic periodic
points. Write $a_m$ for the number of cycles of minimal period $m$ and
$s_m$ for their signed count, with sign $\sgn\det(I-Dg^m(x))$ at
any one point of each cycle. Then
\begin{equation}\label{eq:recur}
 s_1=1,\qquad s_m=0\quad(m>1\ \text{odd}),\qquad
 2s_{2m}=s_m-(-1)^r a_m\quad(m\ge1).
\end{equation}
\end{lemma}

\begin{proof}
Every fixed set of an iterate is finite by compactness and isolation.
For every $N\ge1$ the degree of $I-g^N$ is one, by the homotopy
$x-tg^N(x)$, $0\le t\le1$, which has no boundary zero. We take
the ball centered at zero. The degree is the sum of the local signs
\cite[Chapter~2]{RS}.

For a hyperbolic symplectic matrix $M$ the sign of $\det(I-M^k)$
is the sign for $k=1$ when $k$ is odd. This follows by considering
the real factors and grouping nonreal eigenvalues in conjugate pairs.
When $k$ is even that sign is $\tau=(-1)^r$. Indeed, precisely
$r$ multipliers lie outside the unit circle, counted with multiplicity.
The real exterior multipliers give negative factors, and the nonreal
exterior multipliers occur in pairs. All remaining factors have
positive product. These statements require no diagonalizability.

The $m$ points of a cycle have conjugate linearized returns at the
minimal period. Summing
first with their original signs and then correcting the even powers
gives
\[
  1=\sum_{m\mid N}m s_m+\sum_{2m\mid N}m(\tau a_m-s_m).
\]
Write the right hand side as $\sum_{k\mid N}C_k$ with $C_k=k s_k$
for odd $k$ and $C_{2m}=2m s_{2m}+m(\tau a_m-s_m)$.
Induction on $N$ gives $C_1=1$ and $C_k=0$ for every $k>1$,
which is \eqref{eq:recur}.
\end{proof}

\begin{lemma}\label{lem:planarperiods}
Let $g$ be an area-preserving $C^1$ diffeomorphism of the closed
unit disk which agrees near the boundary with $R_{2\pi\beta}$,
where $\beta\in(3/4,4/3)\setminus\mathbb Q$. Assume all periodic
points are hyperbolic and the origin is fixed with two negative real
multipliers. Every positive integer occurs as the minimal period of
a cycle of $g$. For odd $m>1$ there are at least two such cycles.
\end{lemma}

\begin{proof}
Replace the origin by its circle of oriented rays. Writing
$z=\sqrt{u}\,v$ with $0\le u\le1$ and $v\in S^1$, the induced
annulus map for $u>0$ is
\[
 (v,u)\longmapsto
 \left(\frac{g(\sqrt{u}\,v)}{|g(\sqrt{u}\,v)|},\ |g(\sqrt{u}\,v)|^2\right).
\]
At $u=0$ the map on directions is $v\mapsto Av/|Av|$, where
$A=Dg(0)$. Differentiability of $g$ and of its inverse makes the
extension a homeomorphism of the closed annulus.
In $(v,u)$ planar area is a constant multiple of product area.
The added boundary has measure zero. The map thus preserves
area and both boundary components. It preserves orientation since
it does so on the outer collar.

Normalize a lift by requiring that the outer translation number,
in turns, be $\beta$. The two rays of a real 1-dimensional invariant eigenspace
of $A=Dg(0)$ are interchanged. For the inner boundary lift $F$ there
are lifts
$x<y<x+1$ of these rays with $F(x)=y+k$ and $F(y)=x+k+1$
for some $k\in\Z$, by monotonicity. Hence $F^2(x)=x+2k+1$
and the translation number of $F$ is $c=k+1/2$. Consequently
\[
                   |\beta-c|>\tfrac16 .
\]
For each odd $m\ge3$ the rational number
\begin{equation}\label{eq:oddrational}
             c+\frac{\sgn(\beta-c)}{2m}
\end{equation}
lies strictly between $c$ and $\beta$. Its reduced denominator is
$m$, since its numerator over $m$ is
$km+(m\pm1)/2$, coprime to $m$. By the Poincar\'e--Birkhoff
theorem in the form of \cite[Theorem~4.1]{Fr}, a reduced rational
strictly between the boundary translation numbers gives a periodic
orbit with this translation number. For reversed ordering apply
the theorem to the inverse with the negative rational. Strict
inequalities exclude both boundary components. The resulting
point is fixed by the $m$th iterate, and a smaller minimal period
would contradict the reduced denominator. Hence $a_m>0$ for
every odd $m>1$.

We apply Lemma~\ref{lem:signrec} to the original disk with $r=1$.
Thus the rays on the added circle contribute no indices and we
need no differentiability there. For odd $m>1$ we have $s_m=0$,
so $a_m\ge2$ and $s_{2m}=a_m/2>0$. Also
$s_2=(1+a_1)/2>0$. Whenever $s_j>0$, the recurrence gives
$s_{2j}=(s_j+a_j)/2>0$. Iteration on the odd part of each integer
gives every even minimal period. The origin supplies period one.
\end{proof}

\subsubsection*{Application to the limiting map}
Let $H$ be the Hamiltonian of Proposition~\ref{prop:ind}
and $f=f_H$. The Hamiltonian satisfies \eqref{eq:local},
and every periodic point of $f$ is hyperbolic.
By \eqref{eq:ind1} the origin is the unique fixed point and the
$d$ two-cycles of Proposition~\ref{prop:base} are the only ones.
Every restriction $g_\ell=f_H|_{D_\ell}$ is a symplectic disk
diffeomorphism. The derivative of each iterate at a fixed point of that iterate
is the tangential block of the full return, so all its
periodic points are hyperbolic. The derivative at the origin on
$D_\ell$ is the unchanged negative hyperbolic block of the initial
model. On the outer collar $g_\ell$ is rotation by $2\pi\beta_\ell$.
Lemma~\ref{lem:planarperiods} applies.

Minimal periods computed on a disk agree with ambient minimal periods,
because the maps have identical iterates on that disk. Distinct
disks meet only at the fixed origin. Thus for every $m\ge2$ the
cycles obtained on different disks are distinct. This gives the
lower bounds of $d$ cycles for each $m\ge2$ and $2d$ for each
odd $m\ge3$.

\begin{remark}
The proof gives a choice of the perturbations with all minimal periods.
For arbitrary perturbations the coordinate disks may cease to be
invariant. On the full ball, \eqref{eq:recur} alone does not force any
odd period greater than one. In dimension two
Lemma~\ref{lem:planarperiods} also applies to the specific disk maps
of \cite[\S4]{Sh}, whose negative hyperbolic origin survives the
induction.
\end{remark}

\begin{proposition}\label{prop:quadratic}
For each disk $D_\ell$ the number of cycles of $g_\ell$ of minimal
period between $2$ and $M$ is bounded below by $b M^2$ for all
sufficiently large $M$, for some $b>0$.
\end{proposition}

\begin{proof}
Fix an open subinterval $I$ of length $L=1/6$ strictly between
the boundary translation numbers. Every reduced $p/q\in I$
gives a cycle of minimal period $q$. Distinct rationals give distinct
cycles, since the translation number for the chosen lift is constant
along a periodic orbit. For real $X\ge1$ the number of all pairs
$(p,q)\in\Z^2$ with $1\le q\le X$ and $p/q\in I$ is
\[
              A(X)=\sum_{q\le X}(Lq+O(1))
                          =\tfrac12 LX^2+O(X).
\]
The number of noncoprime pairs is at most
\[
 \sum_{j=2}^{\lfloor X\rfloor} A(X/j)
 \le \tfrac12 LX^2\sum_{j=2}^\infty j^{-2}+O(X\log(2X)).
\]
The series is strictly less than one by comparison with
$\sum_{j\ge2}1/(j(j-1))=1$. Excluding denominator one costs only
a bounded number of pairs. Subtraction proves the assertion.
\end{proof}

\subsection{Homoclinic intersections on a coordinate disk}\label{sub:diskhom}
The quadratic estimate uses only the annulus. To obtain an
exponential bound we first construct transverse homoclinic
points on the disks.
\begin{proposition}\label{prop:hom}
At every periodic point of $f|_{D_\ell}$ each unstable branch
meets each stable branch of the same point away from the orbit.
Every such intersection is transverse both on $D_\ell$ and in $D$.
\end{proposition}
\begin{proof}
Put $g=f|_{D_\ell}$. It is a $C^1$ diffeomorphism of a compact
disk preserving orientation and area. Its boundary is an
irrational rotation. At any periodic point $p$ of minimal period
$q$ the two multipliers of $Dg^q(p)$ are real, reciprocal and
off the unit circle. Use $g^{2q}$ to fix $p$ and each of its
four branches. Every fixed point of this iterate, in particular
every one in the closure of the branches, is a hyperbolic saddle.
The Hartman--Grobman theorem puts it in the topological normal
form of \cite[p.~2]{OC}, which allows negative real multipliers
at interior saddles. A connection in the sense of that paper
would require a whole branch in the intersection of two invariant
manifolds. This is impossible here. For two transverse immersed
curves the pairs of parameters giving intersections form a discrete
subset of a second countable space, hence are countable. They
cannot cover a branch. This argument applies to $g^{2q}$ since
its fixed point manifolds are the phase manifolds for $g$.

The disk has genus zero and its area is finite and positive on
open sets. By \cite[Theorem~4.1(51)]{OC}, any two adjacent
branches of $p$ intersect. Every pair consisting of a stable
and an unstable branch is adjacent. In particular all four
branches have homoclinic points, as also follows from
\cite[Corollary~4.9(74)]{OC}. A disk homoclinic point belongs to the
ambient stable and unstable manifolds of the same phase, where
Section~\ref{sub:converge} gives transversality.
\end{proof}

\begin{remark}
In transverse dimension two the single disk fills the section.
In higher dimensions the surface argument applies only on the
disks. The off-disk assertion uses the separate construction
in Proposition~\ref{prop:connect}. It asserts existence of a transverse
homoclinic point for each phase. We do not prescribe its location
in the stable or unstable manifold.
\end{remark}

\subsection{A subshift of finite type for the return map}
\label{sec:code}

A horseshoe for an iterate gives periodic points at certain
multiples of the iteration time. To prescribe every sufficiently
large minimal period, we construct a conjugacy for $f$ itself.
Symbol $\ell$ records a visit near a chosen homoclinic point
on $D_\ell$. Recall the subshift $(X_L,\sigma)$ from
Theorem~\ref{th:counts}.

\begin{lemma}\label{lem:code}
For some integer $L\ge2$ there is a compact hyperbolic set
$K\subset\intr D$ and a homeomorphism
\[
            \Theta\colon X_L\longrightarrow K,\qquad
            f\circ\Theta=\Theta\circ\sigma .
\]
The zero sequence maps to the origin. For each $\ell$,
\[
      \Theta^{-1}(K\cap D_\ell)= X_L\cap\{0,\ell\}^{\Z}.
\]
In particular a sequence with two distinct nonzero symbols gives
an orbit disjoint from $\D$.
\end{lemma}

\begin{proof}
For each $\ell$ choose a transverse homoclinic point $z_\ell$
of the origin in $D_\ell$ by Proposition~\ref{prop:hom}. Put
\[
         \Lambda=\{0\}\cup
         \{f^k z_\ell:k\in\Z,\ 1\le\ell\le d\}.
\]
This is a compact invariant set. We detail hyperbolicity since
we need it simultaneously in the ambient space and on the
individual disks. Along $z_k=f^k z_\ell$ the stable and unstable
tangents $E_k^s,E_k^u$ are complementary by transversality and
invariant under $Df$. On the positive tail $E_k^s\to E^s(0)$,
the stable space at the fixed point, by the local stable manifold
theorem. In continuous frames for $E_k^s$ and the fixed complement
$E^u(0)$, chosen to converge to adapted frames at zero, write
\[
  Df(z_k)=\begin{pmatrix} A_k&B_k\\0&D_k\end{pmatrix},
  \qquad \op{A_k},\op{D_k^{-1}}\le\lambda<1,\quad B_k\to0 .
\]
These bounds hold for all sufficiently large $k$ by continuity.
Writing $E_k^u$ as the graph of $L_k$ over the complement gives
$L_{k+1}=(A_kL_k+B_k)D_k^{-1}$. Thus
$\op{L_{k+1}}\le\lambda^2\op{L_k}+\lambda\op{B_k}$ and
$L_k\to0$. Applying the same argument to $f^{-1}$ gives convergence
of both tangents on the negative tail. In an adapted norm at zero
there is therefore a common strict contraction factor for $Df$
on the stable spaces and $Df^{-1}$ on the unstable spaces on
both sufficiently long tails. The finitely many intermediate
steps contribute a bounded factor to any product, uniformly
over the finitely many orbits. This proves hyperbolicity of
$\Lambda$ and the same proof applies to $\Lambda\cap D_\ell$
for the restricted map.

Each $z_\ell$ is isolated in $\Lambda$. Choose $\eta>0$ with
\[
       4\eta<\min_\ell\dist(z_\ell,\Lambda\setminus\{z_\ell\}),
              \qquad 4\eta<\min_\ell |z_\ell| .
\]
Decrease $\eta$ so that every compact invariant set in the
closed $\eta$-neighborhood of $\Lambda$ is hyperbolic and $4\eta$
is below the expansivity scale for orbits near $\Lambda$
\cite[Theorems~IX.1.1 and~X.2.1, Corollary~IX.1.2]{La}.
Two orbits shadowing the same pseudo-orbit in $\Lambda$ within
$2\eta$ are then identical. We can extend $f$ by its
rotation outside the ball. Only an interior neighborhood of
$\Lambda$ is used. Choose a common $\delta>0$ giving shadowing
to accuracy $\eta$ in the ambient space and for the individual
disk sets, decreasing $\eta$ first if needed.

Choose $N\ge1$ so large that for every $\ell$ both $f^{-N}z_\ell$
and $f^{N+1}z_\ell$ are within $\delta/3$ of zero. Put $L=2N+1$.
For $\alpha\in X_L$ replace each nonzero symbol $\alpha_j=\ell$
by the orbit segment
\[
              x_{j+k}(\alpha)=f^k z_\ell,\qquad -N\le k\le N,
\]
and fill the remaining positions by zero. The intervals are
disjoint. The only possible jumps have size less than $\delta$,
including a direct transition from the end of one segment to
the beginning of another. Denote by $\Theta(\alpha)$ the initial
point of the unique shadowing orbit.

The identity $x_k(\sigma\alpha)=x_{k+1}(\alpha)$ and uniqueness
of shadowing give $f(\Theta(\alpha))=\Theta(\sigma\alpha)$.
For a convergent sequence in the product topology on $X_L$, each
finite window of the associated pseudo-orbits eventually agrees
with the limiting window. By compactness, every accumulation point
of their shadowing points shadows the limiting pseudo-orbit with
error at most $\eta$. Uniqueness gives continuity of $\Theta$.

At time $j$ the true orbit is within $\eta$ of $z_\ell$ if
$\alpha_j=\ell$, and more than $3\eta$ away otherwise, since
no other entry of any segment equals $z_\ell$. Thus one recovers
every symbol from the orbit. This proves injectivity, and compactness
of $X_L$ makes $\Theta$ a homeomorphism onto $K=\Theta(X_L)$.
The set $K$ is hyperbolic by the choice of $\eta$. No local
maximality of $\Lambda$ is required.

The origin shadows the all-zero sequence. If the nonzero symbols
are all $\ell$, disk shadowing and ambient uniqueness place the
orbit in $D_\ell$. Since $z_\ell$ has distance
$|z_\ell|$ from every other coordinate disk, a visit at a symbol
$\ell$ excludes all those disks. Two different nonzero symbols,
together with two-sided invariance, exclude every disk at every
time.
\end{proof}

For $d\ge2$ let $Y_L\subset X_L$ consist of the sequences in
which every block of $18L$ consecutive symbols contains both $1$
and $2$. This extra condition forbids finitely many blocks, so
$Y_L$ is a subshift of finite type. By Lemma~\ref{lem:code} the
compact invariant set $\Theta(Y_L)$ is disjoint from $\D$.

\begin{proposition}\label{prop:count}
Put $B=6L$. For every $m\ge2B$ each $D_\ell$ contains at least
$\frac14\,2^{m/B}$ distinct cycles of minimal period $m$. If $d\ge2$
the same bound holds in the compact hyperbolic set $\Theta(Y_L)$
at positive distance from $\D$.
The periodic points constructed here have transverse homoclinic
points and are homoclinically related to the origin.
\end{proposition}
\begin{proof}
Write $m=kB+r$, $k\ge2$, $0\le r<B$. Choose
two nonzero symbols $i,j$, allowing $i=j$. Concatenate the
following blocks cyclically, with positions in each block
numbered from zero and all unspecified symbols zero.
\begin{center}
\begin{tabular}{@{}lccc@{}}
\hline
Block & Length & First position & Second position\\
\hline
One distinguished block & $B+r$ & $0$ carries $i$ & $L$ carries $j$\\
Each of $k-1$ further blocks & $B$ & $0$ carries $i$ & $2L+b$ carries $j$\\
\hline
\end{tabular}
\end{center}
Choose $b\in\{0,1\}$ independently in every further block.
The gaps within the further blocks are $2L$ or $2L+1$.
Gaps across blocks have lengths $5L+r$ or at least $4L-1$.
Thus every gap is at least $L$ and exactly one has length $L$. Every period must preserve
the initial position of that gap modulo $m$, so the minimal period
is $m$. The same position distinguishes a canonical starting
point under cyclic shifts. Thus distinct choices of the bits
give distinct cycles. Their number is
\begin{equation}\label{eq:exp}
                    2^{k-1}\ge \tfrac14\,2^{m/B}.
\end{equation}
For $i=j=\ell$ the cycles lie in $D_\ell$. For $i=1,j=2$
every interval of $3B$ consecutive positions contains both
symbols, since any two consecutive blocks have combined length
at most $3B$ and the window contains at least one full block.
Since $3B=18L$, the periodic sequences so obtained belong to
$Y_L$. Their images under $\Theta$ give the claimed cycles.

For any of these periodic sequences, join its negative tail to
the all-zero positive tail, or conversely, by a long string of
zeros. Agreement on a tail gives asymptotic orbits in that time
direction by uniform continuity of $\Theta$. Thus there are
heteroclinic points in both directions. Replacing a finite string
containing a nonzero symbol by zeros gives a distinct sequence
asymptotic to the original periodic sequence in both directions. These intersections are transverse by
Proposition~\ref{prop:ind}.
\end{proof}

\begin{proof}[Completion of the proof of Proposition~\ref{prop:local}]
Proposition~\ref{prop:ind} gives the Hessian bound, the
Kupka--Smale property and a transverse same-phase homoclinic
point for every periodic phase off the disks. It also preserves
the value and gradient of $H_0$ at the origin for all times,
both zero by Section~\ref{sec:prepare}.
Section~\ref{sec:periods} gives the fixed point, the two-cycles
and all minimal periods. Proposition~\ref{prop:hom} gives the disk
intersections. The exponential
bounds now follow from Proposition~\ref{prop:count}. The unique
short gap in each cyclic word already accounts for time translation.
For $d\ge2$ the set $\Theta(Y_L)$ supplies the bound off the disks.
The assertion about \emph{all} periodic points there uses the
separate construction of Proposition~\ref{prop:connect}.
\end{proof}

\section{Reeb flows and Finsler geodesic flows on spheres}\label{sec:geometry}

We give geometric realizations of the same local Hamiltonian model near
the closed orbits of two integrable flows. The calculation of the return map and of
the time between crossings is common to both constructions. The
convexity estimates concern different spaces, the ambient Euclidean
space in the first case and the original cotangent fibers in the
second.

\subsection{The standard contact sphere}\label{sec:contact}
We begin with the construction in $\C^n$, generalizing
\cite[Section~2.2]{Sh}.

Let $n\ge2$, $d=n-1$, $\T=\R/\Z$, and let $D$ be the closed unit ball
in $\C^d$. Choose $a_i>0$ sufficiently close to one so that for all
$i\ne j$,
\[
                \beta_{ij}=a_i/a_j\in(3/4,4/3)\setminus\mathbb Q .
\]
This only excludes countably many hyperplanes in an open box. For every
$i$ use Proposition~\ref{prop:local} to choose $H_i\in C^2(\T\times D)$
satisfying
\begin{equation}
 \begin{aligned}
 H_i(t,u)&=Q_i(u):=\pi\sum_{j\ne i}\beta_{ij}|u_j|^2
                         &&(|u|\ge4/5),\\
 D_u^2 H_i(t,u)&\ge(\pi/5)I &&(u\in D).
 \end{aligned} \label{eq:geo1}
\end{equation}
Write $f_i$ for the time-one map of $\dot u=J\nabla_u H_i$, where $J$
is multiplication by $\mathrm i$. We take the full construction
of Proposition~\ref{prop:local}, including its invariant manifolds
and compact hyperbolic sets. The lower bound in \eqref{eq:geo1} is
slightly weaker than \eqref{eq:local} and suffices here.

Use $\lambda_0=\tfrac12\sum_j(x_j\,dy_j-y_j\,dx_j)$, $\omega_0=d\lambda_0$,
and $E(z)=\sum_j |z_j|^2/a_j$. Extend $H_i$ to all $u$ by $Q_i$, and
write $g_i=H_i-Q_i$, supported in $|u|\le4/5$. Put $x=z_i\in\C$, $w=w_i=(z_j)_{j\ne i}$
and $t=t_i(x)=\arg(x)/(2\pi)\in\T$. Take a fixed smooth radial $\psi_i(x)\in[0,1]$
supported in an annulus away from zero and equal to one near $|x|=\sqrt{a_i}$.
Define
\begin{equation}
 \F(z)=E(z)+\sum_i \frac{\rho^2}{\pi a_i}
                         \psi_i(z_i)g_i(t_i,w_i/\rho).
 \label{eq:geo2}
\end{equation}
The summand is zero near $z_i=0$. Periodicity makes the angle well
defined across any choice of argument. Thus $\F$ is globally $C^2$.

Fix $b>0$ such that $|z_i|\ge b$ on each cutoff support. A nonzero
correction requires both $|z_i|\ge b$ and $|w_i|\le4\rho/5$. For $\rho<b$
these conditions are incompatible for two indices, since $|z_j|\le |w_i|$
for $j\ne i$. Uniformly,
\[
             \un{\F-E}=O(\rho^2),\qquad \un{D\F-DE}=O(\rho).
\]
Each spatial derivative in $w$ costs a factor $\rho^{-1}$. The cutoff
and the angle have uniformly bounded derivatives on the fixed annuli.

Let $\Sig=\{\F=1\}$ and $V_i=\Sig\cap\{|w_i|\le\rho\}$. On $V_i$, $E=1+O(\rho^2)$,
hence $|z_i|^2=a_i+O(\rho^2)$. Thus $\psi_i=1$ and every other cutoff
is zero there. These tubes are disjoint for small $\rho$, and the defining
equation reduces to
\begin{equation}
          \pi |z_i|^2=c_i-K_i(t,w),\qquad
          c_i=\pi a_i,\qquad K_i(t,w)=\rho^2 H_i(t,w/\rho).
 \label{eq:geo3}
\end{equation}
Conversely, for every $(t,w)\in\T\times\rho D$ the formula
\[
 \Phi_i(t,w)=\big(e^{2\pi\mathrm i t}\sqrt{a_i-K_i(t,w)/\pi},\,w\big)
\]
in the order $(z_i,w_i)$ lies in the same plateau and solves \eqref{eq:geo2}
at level one. Its inverse is $(t_i,w_i)$. Thus \eqref{eq:geo3} describes
the entire tube with no extra sheet, and the whole modification on
the level lies inside these tubes.

\subsubsection*{Convexity in the original coordinates}
Small $\rho$ gives no smallness of $D^2_{ww}(\F-E)$. Work on the support
of the $i$th correction, where there are no other corrections. Put
$u=w/\rho$, $L_i(x,u)=\psi_i(x)g_i(t_i(x),u)$ and $B_i=\pi a_i\F$.
Then
\[
           B_i=\pi|x|^2+Q_i(w)+\rho^2 L_i(x,u).
\]
In the original real $2+(2n-2)$ coordinates the exact Hessian is
\begin{equation}
 D^2 B_i=
 \begin{pmatrix}
  2\pi I_2+\rho^2 D^2_{xx}L_i & \rho D^2_{xu}L_i\\
  \rho D^2_{ux}L_i & C_i
 \end{pmatrix},
 \qquad
 C_i=(1-\psi_i)D^2Q_i+\psi_i D_u^2H_i . \label{eq:geo4}
\end{equation}
Here $D^2Q_i=\bigoplus_{j\ne i}2\pi\beta_{ij}I_2$. Therefore $C_i\ge\mu I$
with $\mu=\pi/5$, even when $0<\psi_i<1$. This uses the fact that $\psi_i$
depends only on the axial variable $x$.

Suppress the subscript $i$ and use a local lift of $t$. The other two blocks involve
\begin{align*}
 D_{xx}^2L={}&gD^2\psi+g_t(d\psi\otimes dt+dt\otimes d\psi)\\
             &+\psi\big(g_{tt}\,dt\otimes dt+g_tD^2t\big),\\
 D_{xu}^2 L={}&d\psi\otimes D_ug+\psi\,dt\otimes D_ug_t .
\end{align*}
Both norms are uniformly bounded by constants $A$ and $B$, respectively,
independent of $\rho$. The derivatives are evaluated away from the
angle singularity. For an axial vector $v$ and a transverse vector
$y$, Young's inequality applied to \eqref{eq:geo4} gives
\[
 D^2 B_i[(v,y),(v,y)]
 \ge \left[2\pi-\rho^2\!\left(A+\frac{2B^2}{\mu}\right)\right]|v|^2
                 +\frac{\mu}{2}|y|^2 .
\]
Choose $\rho$ so that $\rho^2(A+2B^2/\mu)\le\pi$. Outside all supports
$D^2\F=D^2E$. With $a_{\max}=\max_i a_i$ we obtain the global estimate
\begin{equation}
             {\quad D^2\F\ \ge\ \frac{1}{10a_{\max}}I
                              \quad\text{on }\R^{2n}.\quad} \label{eq:geo5}
\end{equation}
All norms here are Euclidean operator norms. The constants can depend
on the fixed dimension and the local models. There is no sum of errors
over axes at one point.

Write $\kappa=1/(10a_{\max})$. The defining function equals $E$ near
the origin and outside a compact set. Thus $\F(0)=0$, $D\F(0)=0$ and
\eqref{eq:geo5} gives
\[
     D\F(z)[z]=\int_0^1 D^2\F(sz)[z,z]\,ds\ \ge\ \kappa|z|^2 .
\]
The only critical point is the origin. Consequently $U_\rho=\{\F<1\}$
is bounded, contains the origin and is strictly convex, with regular
$C^2$ boundary $\Sig$.

Use the outward unit normal $\nu=\nabla\F/|\nabla\F|$ and the convention
$\II_z(v,v)=\langle D_v\nu,v\rangle$, positive on a round sphere. For
$v\in T_z\Sig$ the derivative of the normalizing factor contributes
zero. Therefore
\begin{equation}
 {\qquad \II_z(v,v)=\frac{D^2\F(z)[v,v]}{|\nabla\F(z)|}
                    \ \ge\ \frac{\kappa}{M}|v|^2.\qquad} \label{eq:geo6}
\end{equation}
Here $M$ is an upper bound for $|\nabla\F|$ on $\Sig$. It can be chosen
independently of sufficiently small $\rho$, since $E=1+O(\rho^2)$ on
the level and $D\F=DE+O(\rho)$. The opposite convention for the shape
operator reverses all curvature signs.

The Liouville field $Z=z/2$ satisfies $\iota_Z\omega_0=\lambda_0$ and
$D\F[Z]>0$ on $\Sig$. Thus $\lambda_0|_{\Sig}$ is contact. Every positive
ray intersects $\Sig$ exactly once, transversely. By the implicit function
theorem the radial parametrization $\iota(s)=r(s)s$, $s\in S^{2n-1}$,
is $C^2$, with $r>0$. Since $\lambda_0$ annihilates the radial direction,
\begin{equation}
  \iota^*(\lambda_0|_{\Sig})=r^2\alpha_{\std},\qquad
  \alpha_{\std}=\lambda_0|_{S^{2n-1}} . \label{eq:geo7}
\end{equation}
Its kernel is precisely $\xi_{\std}$. The formula also shows that this
pullback has $C^2$ coefficients despite differentiating a $C^2$ parametrization.
The Reeb field is $C^1$, enough for uniqueness, differentiability of
the flow and the linearized Poincar\'e map.

\subsection{The return map and the flow in a tube}\label{sub:susp}
Work in $V_i$ and abbreviate $K=K_i$, $c=c_i$, $H=H_i$, $u=w/\rho$.
Write $\lambda_w$ for the transverse Liouville form and $\omega_w=d\lambda_w$.
On the axial plane, $\lambda_0=\tfrac12|z_i|^2d\arg z_i=\pi|z_i|^2dt$.
Thus \eqref{eq:geo3} gives
\[
  \alpha=\Phi_i^*\lambda_0=(c-K)\,dt+\lambda_w,\qquad
  d\alpha=\omega_w+dt\wedge d_w K .
\]
In particular $K_t$ makes no contribution to $d\alpha$.
This expression makes sense on any tube $\T\times\rho D$ with
$K(t,w)=\rho^2H(t,w/\rho)$, a positive constant $c$, and the
quadratic collar of Proposition~\ref{prop:local}.

\begin{lemma}\label{lem:susp}
For sufficiently small $\rho$, the form $\alpha=(c-K)\,dt+\lambda_w$
is contact. The section $t=0$ has first return
$w\mapsto\rho f_H(w/\rho)$. Each cycle of minimal period $q$
corresponds to one simple Reeb orbit of period between $qc/2$
and $3qc/2$. Its linearized return on the contact distribution
is symplectically conjugate to the derivative of $f_H^q$.
\end{lemma}

\begin{proof}
We retain the indices of the tube in \eqref{eq:geo3}.
With $\iota_{X_K}\omega_w=-d_wK$ one has $X_K=J\nabla_w K$. The kernel
of $d\alpha$ is spanned by $Y=\partial_t+X_K$, since $d_wK(X_K)=0$
and $\omega_w$ is nondegenerate. Its normalization is
\begin{equation}
 \begin{aligned}
  b_i(t,w):=\alpha(Y)
      &= c-K+\tfrac12\langle w,\nabla_wK\rangle\\
      &= c+\rho^2\big(\tfrac12\langle u,\nabla_uH(t,u)\rangle-H(t,u)\big).
 \end{aligned} \label{eq:geo8}
\end{equation}
On the ellipsoid tube the same scalar measures radial
transversality. Indeed $\pi a_i\F=\pi|z_i|^2+K_i$ near $V_i$,
so $\pi a_i D\F[Z]=b_i$ on $V_i$ by \eqref{eq:geo3}.
In any of the tubes choose $\rho$ small enough for
$c/2\le b_i\le3c/2$. Then $\alpha$ is contact and its Reeb field
is $R=Y/b_i$. In Reeb time $s$ the lifted angle satisfies
\[
           \frac{2}{3c}\le\frac{dt}{ds}=dt(R)=\frac{1}{b_i}
                          \le\frac{2}{c}.
\]
Thus every slice of constant $t$ is transverse, including at the
collar. Using $t$ as the independent variable gives
\[
        \frac{dw}{dt}=\rho J\nabla_u H(t,w/\rho),\qquad
        \frac{du}{dt}=J\nabla_u H(t,u).
\]
On $4\rho/5\le|w|\le\rho$ the solution is coordinatewise rotation of
constant radii. By uniqueness, no solution can pass through this collar
from the interior to the exterior. Thus each tube is invariant in both
time directions.

The section $S_i=\{t=0\}\subset V_i$ is identified with $\rho D$. Its
first return occurs at lifted angle $t=1$. All iterates satisfy
\begin{equation}
   P_i^q(w)=\rho f_i^q(w/\rho), \qquad
   D(P_i^q)(w)=D(f_i^q)(w/\rho). \label{eq:geo9}
\end{equation}
The dilation is conformally symplectic and its scalar factors cancel
in the derivative. If $w$ has minimal return period $q$, the corresponding
simple Reeb orbit has period
\[
          T_q(w)=\int_0^q b_i(t,w(t))\,dt,\qquad
             \frac{qc_i}{2}\le T_q(w)\le\frac{3qc_i}{2}.
\]
Thus $T_q=qc_i+O(q\rho^2)$. The error can grow with the number of returns.

Let $x\in S_i$ be a periodic point of minimal period $q$. Write
$\varphi_s$ for the Reeb flow and $T=T_q(x)$. The equation
$t(\varphi_s(y))=q$ in the lift starting at zero has positive
$s$ derivative at $(T,x)$. The implicit function theorem therefore
gives a $C^1$ crossing time $T_q(y)$ for $y\in S_i$ near $x$.
Differentiating $P_i^q(y)=\varphi_{T_q(y)}(y)$ at $x$ gives
\[
       D(P_i^q)_x v=D\varphi_T(x)v+R(x)\,dT_q(x)[v]
                               \qquad(v\in T_xS_i).
\]
The tangent space of this section need not equal $\xi_x=\ker\alpha_x$.
Projection along the Reeb line gives a linear isomorphism
\[
       \Pi_x:T_xS_i\longrightarrow\xi_x,\qquad
       v\longmapsto v-\alpha_x(v)R(x).
\]
It is symplectic because $d\alpha(R,\cdot)=0$ and $d\alpha|_{S_i}=\omega_w$.
The Reeb flow preserves $\alpha$ and $R$. Hence the return-time term
disappears after projection and
\begin{equation}
      {\quad \Pi_x D(P_i^q)_x
             =\big(D\varphi_T(x)|_{\xi_x}\big)\Pi_x .\quad} \label{eq:geo10}
\end{equation}
Together with \eqref{eq:geo9} this identifies \emph{all} $2n-2$ multipliers
of the section return with those of the linearized Reeb flow on $\xi_x$.
The multiplier $1$ in the flow direction is excluded by this restriction.
Hyperbolicity persists under iteration because taking powers preserves
the strict inequalities $|\lambda|<1$ and $|\lambda|>1$.

In a tube, the lift of $t$ increases strictly. A closed orbit therefore
meets $S_i$ and winds a positive integer number of times. A shorter
closing would give a smaller positive return number. The $q$ points
in a simple cycle are precisely the crossings of one simple Reeb orbit.
The collar has no periodic point, since a nonzero coordinate there
would require $q\beta_{ij}\in\Z$.
\end{proof}

\begin{remark}\label{rem:flowtrans}
Let $M$ be the contact manifold of either geometric realization. Along
each closed orbit in a modified tube, including its iterates, the map
\[
      (0,\infty)\times M\longrightarrow M\times M,\qquad
                  (s,x)\longmapsto (x,\varphi_s(x))
\]
is transverse to the diagonal. Indeed at $\varphi_T(x)=x$
its differential modulo the diagonal is
\[
        (a,v)\longmapsto aR(x)+(D\varphi_T(x)-I)v .
\]
By \eqref{eq:geo10} and conjugacy along the orbit, the return
on $\xi_x$ is hyperbolic. Thus $D\varphi_T(x)-I$ maps $\xi_x$
isomorphically to itself and vanishes on the Reeb line.
Varying $s$ supplies that missing line. The kernel of the displayed
map consists of the pairs $(0,bR(x))$, $b\in\R$, corresponding
to time translation along the orbit. This calculation concerns
periodic points. It gives no transversality assertion for
intersections of stable and unstable manifolds.
\end{remark}

\subsubsection*{Invariant manifolds and entropy in a tube}
We suppress the index of the tube, write $S_0$ for the section
$t=0$, and put $P(w)=\rho f_H(w/\rho)$. In both geometric
realizations Lemma~\ref{lem:susp} supplies the uniform bounds
\begin{equation}\label{eq:roof}
       c/2\le b\le R:=3c/2,\qquad dt/ds=1/b .
\end{equation}

\begin{proposition}\label{prop:tube}
In a tube $V$ carrying the model of Proposition~\ref{prop:local},
the first return on a compact hyperbolic invariant set
$K_V\subset\intr S_V$ is topologically conjugate to $(X_L,\sigma)$
for some $L\ge2$. The flow through $K_V$ is conjugate to the
suspension over this shift with roof given by the first return time.
The stable and unstable manifolds of any two closed orbits
intersect transversely wherever they meet. Every closed orbit
has a transverse homoclinic orbit. The flow in the tube has
positive entropy and at least $A e^{hT}$ simple closed orbits
of period at most $T$ for some $A,h>0$ and all sufficiently
large $T$. For $d\ge2$ the same entropy and counting conclusions
hold on a compact invariant subset avoiding the coordinate
disks on the section.
\end{proposition}
\begin{proof}
\emph{Invariant manifolds.}
Write $\varphi_s$ for the flow. A point asymptotic in either
direction to a closed orbit in a tube must belong to that tube.
Indeed some iterate lies in its interior and the tube is invariant
in both directions. Thus closed orbits in distinct tubes have no
connecting orbits. Inside a tube, the trace on $S_0$ of the stable
manifold of a periodic orbit $\gamma$ is the union of the stable
manifolds of its section phases for $P$. The analogous statement
holds for unstable manifolds.

To see this locally, successive crossings of a trajectory
approaching $\gamma$ approach the finite cycle in $S_0$.
Disjoint neighborhoods of the phases and continuity give the
correct cyclic order from some crossing onwards. Conversely,
convergence to a phase cycle implies convergence to $\gamma$
between crossings by the uniform upper bound on the return
time and continuous dependence. The local stable manifold
theorem identifies the resulting germs. In fact the phase
errors in successive return times are summable by exponential
approach on the local stable disks and $C^1$ regularity of the
return time. Transport by finitely many returns gives the
identification at every intersection.

At a point $z$ of an intersection in $S_0$, the tangent spaces
of the two orbit manifolds are consequently
\[
  \R R_\alpha(z)\oplus T_z\Wu_P(a),\qquad
  \R R_\alpha(z)\oplus T_z\Ws_P(b_0),
\]
for the corresponding phases $a,b_0$, with $R_\alpha$ the Reeb
field. Their sum is the full tangent space of the energy level
by \eqref{eq:roof} and Proposition~\ref{prop:local}. The derivative of
the flow transports this equality to every point on the connecting
orbit. For any phase of a closed orbit in the tube,
Proposition~\ref{prop:local} gives a transverse homoclinic
point away from the periodic cycle. Its trajectory is a
nontrivial homoclinic orbit. The two tangent spaces displayed
above intersect precisely in the flow direction.

\smallskip
\noindent\emph{Conjugacy of the return and the flow.}
Let $\Theta\colon X_L\to K$ be the homeomorphism of
Lemma~\ref{lem:code}. In the coordinates of the section
$S_V=S_0$, put $\Theta_V(\alpha)=\rho\Theta(\alpha)$ and
$K_V=\rho K$. By \eqref{eq:geo9} we have
\[
 P_V\Theta_V(\alpha)=\rho f_H\Theta(\alpha)
                  =\Theta_V(\sigma\alpha).
\]
Dilation preserves the coordinate lines, so the characterization
of $K\cap D_\ell$ in Lemma~\ref{lem:code} carries over to $K_V$.
Let $\tau_V(\alpha)$ be the time from $\Theta_V(\alpha)$ to its
first return. This is continuous by transversality and takes
values in $[c/2,3c/2]$ by \eqref{eq:roof}.

The suspension space and its map to the tube are
\[
  X_L^{\tau_V}
   =\{(\alpha,s):\alpha\in X_L,\ 0\le s\le\tau_V(\alpha)\}/{\sim},
  \qquad [\alpha,s]\longmapsto\varphi_s(\Theta_V(\alpha)),
\]
where $(\alpha,\tau_V(\alpha))\sim(\sigma\alpha,0)$.
The return identity makes this map well defined and continuous.
Every point on a trajectory through $K_V$ has a unique most
recent section crossing, counting the point itself if it lies on
the section. Hence the representative with $0\le s<\tau_V(\alpha)$
is unique. Compactness gives a homeomorphism onto the union of
these trajectories. Denote this homeomorphism by $\mathcal H_V$.
For the suspension flow $\sigma_u^{\tau_V}$ given by translation in
the second coordinate with the above identifications, we have
\[
       \mathcal H_V\circ\sigma_u^{\tau_V}=\varphi_u\circ\mathcal H_V
                              \qquad(u\in\R).
\]
In particular, primitive shift orbits of length $m$ correspond
bijectively to simple orbits in this suspension with $m$ crossings.
Their periods are the sums of the $m$ successive roof values.

\smallskip
\noindent\emph{Counting and entropy.}
Set $h=(\log 2)/B$ for the chosen tube. Proposition~\ref{prop:count}
gives the bound on cycles of a given minimal period with $A=1/4$.
For large $T$ choose
$m=\lfloor T/R\rfloor$. All the corresponding simple orbits
have period at most $T$, giving in this tube
\[
           N_{\mathrm{tube}}(T)\ge \tfrac14 e^{-h}\exp\big((h/R)T\big).
\]
For $d\ge2$ the same estimate holds in the suspension over $Y_L$.
We prove the entropy statement directly, since orbit counts
alone need not provide separated sets. Take the representatives
of the words in Proposition~\ref{prop:count} starting at their
distinguished gaps. Any two differ in some position $0\le j<m$.
By the marker separation in Lemma~\ref{lem:code} their section
orbits at that iterate are at least $2\rho\eta$ apart in the
section coordinates. Thus the initial points are $(m,\rho\eta)$
separated for $P$.

There is an $\eps>0$, independent of $m$, such that the same
points are separated for the flow over $[0,mR]$ at scale $\eps$.
Indeed, if two flow trajectories starting in $S_0$ stay within
$\eps$, their angles modulo one stay within $\delta<1/4$ by
uniform continuity on the compact tube. Their lifted angles
starting at zero then stay within $\delta$ in $\R$. At the
$j$th crossing of the first orbit the second is within time
$R\delta$ of its own $j$th crossing by \eqref{eq:roof}.
Choose $\delta$ small and then $\eps$ small. Uniform continuity
of the flow for small times and of the section coordinates would
make every pair of corresponding section points closer than
$\rho\eta$, a contradiction. Consequently
\[
             \hent(\varphi_1)\ \ge\ \frac{\log 2}{BR}>0 .
\]
Here we use the continuous-time formula for $\hent(\varphi)$ in
Definition~\ref{def:entropy}.
For $d\ge2$ the same argument applies to the suspension over
$Y_L$, whose section points avoid every coordinate disk.
This finishes the proof.
\end{proof}

\begin{proof}[Proof of Theorem~\ref{th:existence}\textup{(i)}]
Equations~\eqref{eq:geo5}--\eqref{eq:geo7} give the required
convexity and the radial identification. On each $V_i$ apply
Lemma~\ref{lem:susp}. The tubes are disjoint, and the collar
of each is invariant in both time directions.

Outside all tubes, the defining function agrees locally with $E$. Since
$\lambda_0(J\nabla E)=E=1$ there, the Reeb flow is $z_j(s)=e^{2\mathrm i s/a_j}z_j(0)$.
At least two coordinates are nonzero, as each coordinate axis lies
inside its tube on the level. Closure would imply $s/(\pi a_j),s/(\pi a_k)\in\Z$
for two indices, contradicting $a_j/a_k\notin\mathbb Q$. This also
rules out closure in lower-dimensional coordinate planes. There are
no crossings between regions. All simple cycles in the tubes therefore
give distinct simple Reeb orbits up to cyclic shift, and all closed
Reeb orbits are hyperbolic. A connecting orbit cannot join
different invariant tubes. Proposition~\ref{prop:tube} gives
the Kupka--Smale and homoclinic assertions, positive topological
entropy and the exponential lower bound on $N(T)$. All these
properties survive radial pullback by \eqref{eq:geo7}.
\end{proof}

\subsection{An exact normal form near the Katok geodesics}\label{sec:katok}

We next construct the tubes needed for the geometric realization by a
Finsler metric.
The relevant coordinates must preserve the Liouville form, and their
relation to the original cotangent fibers will be used in
Section~\ref{sec:fmetric}.

\subsubsection*{The initial co-sphere}
Give $S^n\subset\R^{n+1}$ its round metric and split $\R^{n+1}$
into $k=\lfloor(n+1)/2\rfloor$ mutually orthogonal two-planes
and, if necessary, one line. Let $A$ be skew-symmetric, with
angular velocities $\epsilon_1,\dots,\epsilon_k>0$ on these planes
and zero on the remaining line. Choose the velocities so small that
all ratios of entries in different positions of the list
\begin{equation}\label{eq:weights}
 1+\epsilon_1,\ 1-\epsilon_1,\ \ldots,\
 1+\epsilon_k,\ 1-\epsilon_k
\end{equation}
are irrational and in $(3/4,4/3)$, adjoining the entry $1$ if
there is a remaining line. As before, only countably many proper
affine hyperplanes must be avoided in a sufficiently small box.

Consider the Katok co-norm \cite{Zi}
\begin{equation}\label{eq:katok}
 F_0^*(x,p)=|p|_{\mathrm{rd}}+p(Ax),\qquad (x,p)\in T^*S^n .
\end{equation}
Since $\op A<1$, this is positive away from the zero section.
In a fixed fiber the second derivative of the first term is positive
semidefinite with kernel $\R p$, while the second term is linear.
The identity
\[
 D^2_{pp}\big((F_0^*)^2/2\big)
       =d_pF_0^*\otimes d_pF_0^*+F_0^* D^2_{pp}F_0^*
\]
and Euler's formula give positive definiteness.
On $\Sigma_0^*=\{F_0^*=1\}$ the Hamiltonian field of $F_0^*$
is the Reeb field for the restriction of the canonical form
$\lambda_{\can}=p\,dx$. Here $\omega=d\lambda_{\can}$ and
$\iota_{X_G}\omega=-dG$.

\begin{lemma}\label{lem:axes}
The simple closed orbits of $\Sigma_0^*$ are exactly the two
oriented lifts of the great circle in each of the $k$ two-planes.
\end{lemma}
\begin{proof}
The round co-norm and $p(Ax)$ Poisson commute, since the cotangent
lift of $e^{sA}$ preserves the round metric. Identify a nonzero
covector with the unit vector $v=p^\sharp/|p|_{\mathrm{rd}}$ and its
length. On the unit co-sphere the length is determined by $(x,v)$.
Under the round flow $x+\ii v$ is multiplied by $e^{-\ii s}$,
so under the full flow it becomes
\[
             e^{-\ii s}e^{sA}(x+\ii v).
\]
In a complex eigenbasis the frequencies are the entries of
\eqref{eq:weights}, including the possible extra entry.
Two nonzero components in different eigenspaces would require
a rational ratio for a return. A vector in the complexification
of the remaining real line cannot have orthogonal real and
imaginary parts of unit length. The other 1-dimensional invariant eigenspaces
give precisely the stated circles. Both orientations are included.
\end{proof}

\subsubsection*{Reduction by the angle}
Fix one of these oriented circles. Use its orientation to measure
the angle $\theta\in\R/2\pi\Z$. Denote the signed velocity in the
chosen plane by $a=\pm\epsilon_i$ and the complementary rotation
generator by $B$. In a neighborhood of the circle set
\[
 x=(\sqrt{1-|u|^2}\,e^{\ii\theta},u),\qquad
 p=\tau\,d\theta+\eta\cdot du,\qquad P=\eta/\tau,\quad \tau>0 .
\]
Here $u\in\R^{n-1}$. The round metric is
\[
 (1-|u|^2)d\theta^2+|du|^2+
                  \frac{(u\cdot du)^2}{1-|u|^2}.
\]
The inverse of the $u$-block is $I-uu^T$. Consequently
\begin{equation}\label{eq:reduced}
 \begin{aligned}
 \lambda_{\can}&=\tau(d\theta+P\cdot du),\\
 F_0^*&=\tau\big(h(P,u)+a+P\cdot Bu\big),\\
 h(P,u)&=\sqrt{(1-|u|^2)^{-1}+|P|^2-(u\cdot P)^2}.
 \end{aligned}
\end{equation}

On $\tau=1$ the quotient by the angle has symplectic form
$\sum dP_j\wedge du_j$. The round co-geodesic flow preserves
$\tau$, has period $2\pi$, and reduces to the flow of $h$.
The central circle stays in the chart for a full period. By
compactness of the time interval this is true for all initial
conditions sufficiently close to it. Taking the saturation of a
smaller neighborhood gives a local circle action on an invariant
neighborhood of $(P,u)=0$. This action commutes with the rotations
of the complementary two-planes, which act simultaneously on
$P$ and $u$. Together they define a Hamiltonian torus action fixing
the origin.

\begin{lemma}\label{lem:normal}
There are coordinates $(t,\tau,w)$ on a tube about the chosen
oriented circle, with $t\in\T$, $w\in\C^{n-1}$, in which
\begin{equation}\label{eq:normal}
  \lambda_{\can}=2\pi\tau\,dt+\lambda_0(w),\qquad
  F_0^*=(1+a)\tau+\tfrac12\sum_j\nu_j|w_j|^2 .
\end{equation}
The entries $\nu_j$ consist of $1+\epsilon_l,1-\epsilon_l$
for $l\ne i$ and the possible extra $1$. The old fiber coordinate
$\tau$ is unchanged. For fixed $(\theta,u,\tau)$ the derivative
$D_\eta w$ is injective along the circle.
\end{lemma}

\begin{proof}
Apply equivariant Darboux linearization at the reduced fixed
point \cite[Section~17]{Ro}. For clarity, an invariant metric
first identifies a neighborhood with one in the linear
representation by its exponential map. The two invariant
symplectic forms there agree at zero. The radial homotopy operator
gives an invariant primitive of their difference vanishing to
second order. The Moser vector field defined by this primitive
and the segment of forms also vanishes to second order. On a
smaller invariant neighborhood its flow gives an equivariant
symplectic identification tangent to the identity.

The infinitesimal generators in the new coordinates are linear.
Their Hamiltonians are therefore exactly their quadratic Taylor
polynomials, including the constant terms. At zero the Hessian
of $h$ is $I$ in the order $(P,u)$, and that of $P\cdot Bu$ is
\[
                        \begin{pmatrix}0&B\\ B^T&0\end{pmatrix}.
\]
This symmetric matrix commutes with $J(P,u)=(-u,P)$.
On each complementary plane its square is $\epsilon_l^2 I$ and
its trace is zero. Its eigenvalues there are $\pm\epsilon_l$,
each of real multiplicity two. The remaining line, when present,
contributes a zero complex weight. A unitary change of reduced
coordinates now gives $z\in\C^{n-1}$ with
\[
          h=1+\tfrac12|z|^2,\qquad
          h+P\cdot Bu=1+\tfrac12\sum_j\nu_j|z_j|^2 .
\]
In particular there is no higher order remainder in this formula.

The one-form $P\cdot du-\lambda_0(z)$ is closed in the reduced
chart. Shrink the chart to a ball and write it as $dg(z)$, choosing
$g(0)=0$. Define
\[
             t=\frac{\theta+g(z)}{2\pi}\pmod1,\qquad
             w=\sqrt{\tau}\,z .
\]
These are coordinates on a whole circle tube because the shift is
independent of $\theta$. The radial term in $d(\sqrt{\tau}\,z)$
drops out of $\lambda_0$, giving
$\lambda_0(w)=\tau\lambda_0(z)$. Substitution in
\eqref{eq:reduced} proves \eqref{eq:normal}.
Finally $D_\eta w=\tau^{-1/2}D_Pz$ is injective since $z$ is a
coordinate system in $(P,u)$.
\end{proof}

The central orbit is $w=0$, $\tau=1/(1+a)$. Its unit level is
described by
\begin{equation}\label{eq:cosphere-old}
  2\pi\tau+H_\beta(w)=c,\qquad c=\frac{2\pi}{1+a},\qquad
  \beta_j=\frac{\nu_j}{1+a}.
\end{equation}
The frequency ratios qualify for Proposition~\ref{prop:local}.
For example, on $S^2$ the transverse ratio is $1/(1\pm\epsilon_1)$.
On $S^3$ the positively oriented first circle has the two ratios
$(1+\epsilon_2)/(1+\epsilon_1)$ and $(1-\epsilon_2)/(1+\epsilon_1)$.
When $\epsilon_2>\epsilon_1$ they lie on opposite sides of one.
This is one reason the mixed signs in Section~\ref{sec:low} matter.

\subsection{Geometric realization by a Finsler metric}\label{sec:fmetric}

In canonical coordinates on $T^*S^n$ take $\lambda_{\can}=p\,dx$ and
$\omega=d\lambda_{\can}$. Let $\Sigma^*$ be a $C^2$ hypersurface meeting
each positive fiber ray once, with outward local defining equation
$G=0$. We also require positive transversality to the radial
Liouville field $Z_p=p\partial_p$, namely
\begin{equation}
                      d_pG[p]>0 . \label{eq:geo11}
\end{equation}
Then $\lambda_{\can}|_{\Sigma^*}$ is contact. Its Reeb field is $X_G/d_pG[p]$
with $\iota_{X_G}\omega=-dG$. The radial identification with a reference
unit cotangent bundle pulls this form back to a positive multiple of
its standard contact form. This part uses no fiber curvature.

Let $F^*$ denote the positive, degree-one homogeneous gauge with $\Sigma^*=\{F^*=1\}$.
In addition to \eqref{eq:geo11}, the exact extra test for a strongly
convex Finsler co-sphere is
\begin{equation}
            D_{pp}^2 G[\eta,\eta]>0\quad
               (0\ne\eta\in\ker d_pG). \label{eq:geo12}
\end{equation}
Take these derivatives in the original linear fiber with $x$ fixed.
A general symplectic coordinate change may mix base and fiber. Positivity
on all ambient directions is unnecessary.

To see the equivalence, put $E^*=(F^*)^2/2$. On the unit level $d_pE^*=\lambda\,d_pG$
with $\lambda=1/d_pG[p]>0$. Differentiating along a curve within that
same fiber level gives $D^2_{pp} E^*[\eta,\eta]=\lambda D^2_{pp}G[\eta,\eta]$
for tangent $\eta$. By homogeneity,
\[
  D_{pp}^2E^*[p,p]=1,\qquad
  D_{pp}^2E^*[p,\eta]=d_pE^*[\eta]=0 .
\]
Thus \eqref{eq:geo12} is equivalent to $D_{pp}^2 E^*>0$ off the zero
section. The Legendre-dual energy $F^2/2$ then has inverse fiber Hessian
at corresponding vectors, giving the standard strongly convex Finsler
metric.
For background on this correspondence see \cite{DGZ,Tr}.

\subsubsection*{Modification in the orbit tubes}
Choose pairwise disjoint tubes as in Lemma~\ref{lem:normal}, one
for each oriented orbit of Lemma~\ref{lem:axes}. For the data
\eqref{eq:cosphere-old} of each tube take $H$ from
Proposition~\ref{prop:local}. Replace the graph over $|w|\le\rho$
by the equation
\begin{equation}\label{eq:newcosph}
        G_\rho=2\pi\tau+\rho^2H(t,w/\rho)-c=0 .
\end{equation}
All these graphs lie in the chosen charts for small $\rho$, since
$\tau=(1+a)^{-1}+O(\rho^2)$. They agree exactly with the old
graphs on $4\rho/5\le|w|\le\rho$. Denote the resulting closed
$C^2$ hypersurface by $\Sigma_\rho^*$.

The identification of the old graph with the new one at fixed
$(t,w)$ changes $\tau$ by
\[
 -\frac{\rho^2}{2\pi}\big(H(t,w/\rho)-H_\beta(w/\rho)\big).
\]
Its size is $O(\rho^2)$ and its first derivatives are $O(\rho)$.
The original charts and their inverses have bounded derivatives
on fixed smaller neighborhoods. Consequently the global identification
$\iota_\rho:\Sigma_0^*\to\Sigma_\rho^*$ is $C^1$ close to the inclusion.
This also holds at the seams, where the identification is the identity.

Consider the smooth radial projection
$\mathcal R(x,p)=(x,p/F_0^*(x,p))$ near the old co-sphere.
Its differential has kernel $\R(0,p)$ by homogeneity. The next
lemma verifies positive transversality to this line and gives a
separate estimate for the curvature of each fiber section.

\begin{lemma}\label{lem:vertical}
For sufficiently small $\rho$, the graph \eqref{eq:newcosph}
satisfies \eqref{eq:geo11} and \eqref{eq:geo12} in the original
linear cotangent fibers. The lower bound on unit vertical tangents
is independent of $\rho$.
\end{lemma}

\begin{proof}
Fix the base point $(\theta,u)$ and use the linear coordinates
$p=(\tau,\eta)$ on its fiber. Write $y=w/\rho$ and evaluate
derivatives of $H$ at $(t,y)$. Under $p\mapsto rp$ for $r$ near
one, the quotient $P=\eta/\tau$ and hence $t$ stay fixed, whereas
$w$ becomes $\sqrt r\,w$ by Lemma~\ref{lem:normal}. On the new
graph we obtain the exact identity
\begin{equation}\label{eq:fiberradial}
 \begin{aligned}
 d_pG_\rho[p]&=2\pi\tau+\tfrac12\rho^2 D_yH[y]\\
             &=c+\rho^2\big(\tfrac12 D_yH[y]-H\big)=b_i(t,w).
 \end{aligned}
\end{equation}
This is the positive scalar of \eqref{eq:geo8} for the current
tube, bounded below by $c/2$ uniformly for small $\rho$.

Take $V=(V_\tau,V_\eta)$ of Euclidean norm one in the original
linear fiber and put $s=D_pt[V]$, $b=D_pw[V]$. The derivatives
of $t,w$ through order two are uniformly bounded. Since $\tau$
is linear in this fiber,
\begin{align*}
 D_pG_\rho[V]
    &=2\pi V_\tau+\rho^2 H_t s+\rho D_yH[b],\\
 D^2_{pp}G_\rho[V,V]
    &= D_y^2H[b,b]+2\rho sD_yH_t[b]
                          +\rho D_yH[D_p^2w[V,V]]\\
    &\hspace{10mm}+\rho^2\big(H_{tt}s^2+H_t D_p^2t[V,V]\big).
\end{align*}
For a vertical unit tangent vector the first identity gives
$|V_\tau|=O(\rho)$.

By Lemma~\ref{lem:normal} and compactness of the central orbit
there is a constant $\sigma>0$ with
$|D_\eta w\,b'|\ge \sigma |b'|$ on a sufficiently small fixed
tube. Hence
\[
 |D_pw[V]|\ge \sigma |V_\eta|-|D_\tau w|\,|V_\tau|
                   \ge \sigma/2
\]
after reducing $\rho$. Applying \eqref{eq:local} gives
\[
       D_{pp}^2G_\rho[V,V]\ge
                \frac{7\pi}{30}\frac{\sigma^2}{4}-C\rho>0 .
\]
There are only finitely many tubes. Away from the modifications
the old co-sphere is strongly convex.
\end{proof}

By \eqref{eq:fiberradial} and transversality on the unchanged
region, $\mathcal R|_{\Sigma_\rho^*}$ is a local diffeomorphism.
To check that each positive fiber ray meets the new surface
exactly once, consider $\mathcal R\circ\iota_\rho$ on $\Sigma_0^*$.
It is a local diffeomorphism of a compact connected manifold and
hence a covering. It is $C^1$ close to the identity, so short
geodesics give a homotopy to the identity. Its induced map on
the fundamental group is surjective, and the covering has one
sheet. This proves the claimed global radial identification.

\begin{proof}[Proof of Theorem~\ref{th:existence}\textup{(ii)}]
Let $F_\rho^*$ be the gauge of $\Sigma_\rho^*$.
It is $C^2$ on the complement of the zero section by transversality
and the implicit function theorem. By Lemma~\ref{lem:vertical} the
energy $E_\rho^*=(F_\rho^*)^2/2$ has positive definite fiber Hessian
there. For each nonzero $v$ the function
$p\mapsto p(v)-E_\rho^*(x,p)$ has a unique maximizer. Indeed,
the energy is coercive of quadratic growth and strictly convex,
also along lines through zero by homogeneity. The maximizer is
nonzero and is characterized by $v=D_pE_\rho^*(x,p)$.
The inverse $p=p(x,v)$ is $C^1$ by the inverse function theorem.
Differentiating the dual energy gives
\[
 E_\rho(x,v)=p(v)-E_\rho^*(x,p),\qquad
 dE_\rho=p\,dv-\partial_xE_\rho^*(x,p)\,dx .
\]
Thus $E_\rho$ is $C^2$ off the zero section and its fiber Hessian
is the inverse of that of $E_\rho^*$ at the dual point.
The function $F_\rho=\sqrt{2E_\rho}$ is the required strongly
convex Finsler metric.

To check nonreversibility, choose $x$ outside the finite union of
the great circles with $Ax\ne0$. All modifications project into
arbitrarily small neighborhoods of those circles as $\rho\to0$.
A covector $p$ at this $x$ with $p(Ax)\ne0$ therefore still satisfies
$F_\rho^*(x,p)\ne F_\rho^*(x,-p)$. Duality preserves reversibility
in both directions.

On the unit level of $F_\rho^*$, homogeneity gives
$\lambda_{\can}(X_{E_\rho^*})=2E_\rho^*=1$. Hence its Hamiltonian
flow there is the Reeb flow. For clarity at this regularity, the
$C^1$ Legendre diffeomorphism $(x,p)\mapsto(x,D_pE_\rho^*)$
intertwines the equations in both directions. Indeed $p=D_vE_\rho$
and $\partial_x E_\rho=-\partial_x E_\rho^*$ at dual points, so
Hamilton's equations are equivalent to
\[
 \dot x=v,\qquad \frac{d}{ds}D_v E_\rho(x,v)=\partial_x E_\rho(x,v).
\]
The dual energies agree by Euler's identity. This gives the
unit-speed geodesic flow \cite[Section~2]{DGZ}, with uniqueness
and $C^1$ dependence inherited from the Hamiltonian flow, even
though the vector field in tangent coordinates need only be
continuous. The Legendre transform carries a
transverse section to a transverse section and conjugates their
first returns, so the derivatives at periodic points are similar.
The transversality in Remark~\ref{rem:flowtrans} is preserved
under this conjugacy. In the modified tubes, \eqref{eq:normal}
and \eqref{eq:newcosph} give the form
\[
       (c-\rho^2H(t,w/\rho))\,dt+\lambda_0(w).
\]
The boundary collars are invariant, and the unchanged exterior
has no closed orbit by Lemma~\ref{lem:axes}. Lemma~\ref{lem:susp}
and Proposition~\ref{prop:tube} now show that all closed
orbits are hyperbolic, all intersections of the orbit manifolds
are transverse, and each orbit has a transverse homoclinic
orbit. The Legendre conjugacy preserves these conclusions.
It also preserves topological entropy and identifies primitive
Reeb periods with the lengths of oriented prime geodesics.
The exponential estimate and positive entropy therefore follow
from the same proposition.
\end{proof}

\subsection{Orbit counts and return times}\label{sec:flow}

In both geometric realizations the integer period of a section cycle records
its number of crossings. We first give bounds that use only the
dynamics on a disk, then use the return time function to control
the periods of the simple orbits in the suspension over $X_L$.

\begin{corollary}\label{cor:growth}
In either construction every modified tube contains a simple closed
orbit with exactly $m$ section crossings for each integer $m\ge1$.
For $m\ge2$ there are at least $n-1$ such orbits per tube, and for
odd $m\ge3$ at least $2(n-1)$. For all sufficiently large $T$ each
flow has at least $C T^2$ simple closed orbits of period at most $T$,
where $C>0$ may depend on the constructed example. On the Finsler
sphere this counts oriented prime closed geodesics of length at
most $T$.
\end{corollary}

\begin{proof}
Proposition~\ref{prop:local} and Lemma~\ref{lem:susp} give the
statements for a fixed number of crossings. In a single tube with
constant $c$, all cycles with at most $\lfloor 2T/(3c)\rfloor$
crossings yield periods at most $T$. Apply
Proposition~\ref{prop:quadratic} to one of the invariant disks.
In the Finsler case the correspondence preserves periods and
identifies phase orbits with oriented unit-speed geodesics.
\end{proof}

\begin{remark}\label{rem:shortest}
In these normalizations one can also read off the shortest period.
The unique fixed point in each section is $w=0$. Since $H(t,0)=0$
and $\nabla_wH(t,0)=0$, its orbit has period $c$ by \eqref{eq:geo8}.
Choose $\rho$ small enough that the time per crossing exceeds $c/2$
strictly in every tube. Every other simple orbit in that tube then
has period greater than $c$. The shortest Reeb period in
Theorem~\ref{th:existence}\textup{(i)} equals $\pi\min_i a_i$. The shortest nonconstant
closed geodesic in Theorem~\ref{th:existence}\textup{(ii)} has length
$2\pi/(1+\max_i\epsilon_i)$. The distinct tube constants give
uniqueness up to time translation in each example.
\end{remark}

\begin{corollary}\label{cor:mean}
Let $c$ be the period of the central orbit in a given tube.
For each $\eps>0$ there is $h_\eps>0$ such that for every
sufficiently large $m$ at least $\tfrac14 e^{h_\eps m}$ simple
orbits $\gamma$ in this tube have precisely $m$ crossings and
\[
                       |T(\gamma)/m-c|<\eps .
\]
In particular, for every $0<\delta<1$ the number of simple
orbits with period in $[(1-\delta)T,T]$ grows at least
exponentially in $T$. For $d\ge2$ both conclusions hold also
away from the coordinate disks.
\end{corollary}
\begin{proof}
Write $\tau=\tau_V$ for the continuous roof function on $X_L$
from Proposition~\ref{prop:tube}. It takes value $c$ on the all-zero
sequence, since $H(t,0)=0$ and $\nabla_wH(t,0)=0$ are preserved
throughout the induction. Choose $a$ so that
$|\tau(\alpha)-c|<\eps/2$ whenever $\alpha$ vanishes on $[-a,a]$.
For $L'\ge L$ restrict the same conjugacy to $X_{L'}$.
In a cyclic word of length $m$ there are at most $m/L'$
nonzero positions. Thus in at most $(2a+1)m/L'$ positions
can the shifted word violate this zero condition. The average
return time differs from $c$ by at most
\[
              \eps/2+\frac{2a+1}{L'}\un{\tau-c}.
\]
Take $L'$ large enough to make this less than $\eps$. The proof
of Proposition~\ref{prop:count} with $B'=6L'$ gives the assertion
with $h_\eps=(\log 2)/B'$. For $d\ge2$ the same count holds in
$Y_{L'}\subset X_{L'}\subset X_L$. This choice of $L'$ may
depend on $\eps$. We use the same conjugacy $\Theta_V$ throughout.
For the interval assertion choose $0<\eps<c$ so that
$(c-\eps)/(c+\eps)>1-\delta$, and put $m=\lfloor T/(c+\eps)\rfloor$.
Then $(c-\eps)m>(1-\delta)T$ for all large $T$.
\end{proof}

\begin{proof}[Proof of Theorem~\ref{th:counts}]
Apply Proposition~\ref{prop:tube} in every tube of both
constructions. Take $L$ to be the largest of the finitely many
spacing parameters obtained. In a tube with parameter $L_0\le L$
restrict the conjugacy to $X_L\subset X_{L_0}$ and the roof
function to this same subshift. Its image in the section is still
compact, invariant and hyperbolic. Restriction preserves the
description of the coordinate disks in Lemma~\ref{lem:code}.
This gives the two conjugacies with a common base shift. The words of
Proposition~\ref{prop:count} apply with $B=6L$ in all tubes.

In each tube the projection to the angular coordinate has
positive speed. Its successive crossings in one primitive
period form a single cycle for the return, and each such
cycle determines one simple orbit. In the scaled section
coordinates the cycle is the image under $w\mapsto\rho w$ of
a cycle in Proposition~\ref{prop:local}. This gives all minimal
return periods. For $m\ge 2B$ the bound \eqref{eq:exp} is
$\tfrac14\exp((\log 2)m/B)$ in each coordinate disk. For
$d\ge2$ the same estimate holds on $\Theta_V(Y_L)$, disjoint
from the coordinate disks. The suspension estimate in
Proposition~\ref{prop:tube} gives the claimed growth in elapsed
time on that set. There are only finitely many tubes, so one
can take the largest threshold and the smallest positive
constants. In the Finsler case the Legendre map transports
the section and preserves the crossing numbers.
The uniqueness of the fixed point and the shortest-orbit
calculation in Remark~\ref{rem:shortest}, together with
Corollary~\ref{cor:growth}, give \textup{(i)}.
The estimate in each relative time interval follows from
Corollary~\ref{cor:mean}, using $Y_{L'}$ if $n\ge3$.
This proves \textup{(ii)} and \textup{(iii)}.
\end{proof}

\begin{remark}[Positive entropy and orbit counts]\label{rem:entropy}
Global positive entropy alone cannot give the bounds in each
tube in Theorem~\ref{th:counts}\textup{(ii)} and \textup{(iii)}.
In either construction, one tube carrying the model of
Proposition~\ref{prop:local} already gives positive entropy and
exponential growth of $N(T)$ by Proposition~\ref{prop:tube}.

In a second tube $V$ take $H_\beta\circ\psi$, where $\psi$ is
the time-one map of a smooth Hamiltonian supported in a ball in
$0<|w|<4/5$, off $\D$ if $d\ge2$. Choose the ball disjoint from
its image under $R_\beta=f_{H_\beta}$ and take $\psi\ne I$
sufficiently $C^2$ close to $I$. The collar and Hessian bounds
of Sections~\ref{sec:contact} and~\ref{sec:fmetric} persist.
By symplectic conjugacy the scaled return is
$\psi^{-1}R_\beta\psi$. Its only periodic point is the elliptic
origin, so $P_m(V)=0$ for every $m\ge2$.
\end{remark}

\textbf{Acknowledgments:} The author is grateful to Professor Yiming Long for his further remarks on the stability conjecture and to Yuwei Ou, Hui Liu, Huagui Duan and Qinglong Zhou for suggesting the problem studied in this paper.

\appendix
\section{Convexity and the choice of embedding}\label{sec:variants}
We finish by separating the hypotheses on the hypersurfaces in the two
geometric realizations from those on their return maps.

\subsection{Radial criteria}
Let $\Sigma=\{G=c\}\subset\R^{2n}$ be a regular $C^2$ level bounding
$\{G<c\}$. Use the outward unit normal $\nu=\nabla G/|\nabla G|$ and
the convention $\mathrm{II}(v,w)=\langle D_v\nu,w\rangle$, positive
on round spheres. Differentiating the normalized gradient and using
tangency gives
\[
 \mathrm{II}_z(v,w)=\frac{D^2G_z[v,w]}{|\nabla G(z)|}
 \quad(v,w\in T_z\Sigma=\ker dG_z).
\]
Thus positive definiteness is equivalent to $D^2G_z|_{\ker dG_z}>0$
at every point. Positivity on all ambient vectors is sufficient. For
an arbitrary defining function its normal second derivative is irrelevant.
Mere strict convexity of the set can allow zero principal curvatures,
as on $\sum_i z_i^4=1$ at a coordinate axis in real coordinates.

For a positive radial graph $X(x)=r(x)x$, $x\in S^{2n-1}$, let $p_\Sigma(z)=|z|/r(z/|z|)$
be its gauge and $K=p_\Sigma^2/2$. Then $\Sigma=\{K=1/2\}$. Euler's
identity gives $D^2K_z[z,v]=dK_z[v]$ and $D^2K_z[z,z]=1$ on $\Sigma$.
Thus the radial line is orthogonal to the tangent hyperplane for this
Hessian. Its degree-zero homogeneity yields
\begin{equation}
 \mathrm{II}>0\quad\Longleftrightarrow\quad D^2K_z>0\quad(z\ne0).
 \label{eq:lin11}
\end{equation}

Write $\lambda_0=\tfrac12\sum_j(x_j\,dy_j-y_j\,dx_j)$, $\alpha_0=\lambda_0|_{S^{2n-1}}$.
The radial pullback is $X^*\lambda_0=r^2\alpha_0=f\alpha_0$. With $g$
the round metric and $\nabla^2_S$ its Hessian, direct differentiation
gives
\[
 X^*\mathrm{II}
 =\frac{r^2g+2\,dr\otimes dr-r\nabla^2_S r}{\sqrt{r^2+|\nabla_S r|^2}}
 =\frac{r^3}{\sqrt{r^2+|\nabla_S r|^2}}\big(\nabla^2_S(r^{-1})+r^{-1}g\big).
\]
Consequently the exact criterion in this radial identification is
\begin{equation}
  {\quad \nabla^2_S(f^{-1/2})+f^{-1/2}g>0
                \quad\text{on }TS^{2n-1}.\quad} \label{eq:lin12}
\end{equation}
For $f=e^h$ this reads $g-\tfrac12\nabla_S^2h+\tfrac14\,dh\otimes dh>0$.
It tests all tangent directions, including those outside the contact
planes.

For a reference unit co-sphere write $p=b(x,\xi)\xi$ with $|\xi|=1$.
The canonical form $p\,dx$ pulls back to $b\alpha_{\rm ref}$. Thus
the fiberwise version of \eqref{eq:lin12} reads
\[
       \nabla^2_{S_x^*}(b^{-1})+b^{-1}g_{S_x^*}>0 ,
\]
where the sphere, Hessian and round metric here are those of the reference
unit fiber. The exponent is $-1$ because the canonical form scales
linearly under fiber dilation. On the Euclidean contact sphere $\lambda_0$
scales quadratically.

\begin{remark}
For smooth forms geometric convexity implies dynamical convexity,
with lower Conley--Zehnder index at least $n+1$ in the capping-disk
trivialization on $S^{2n-1}$, $n\ge2$ \cite[Section~1]{GM}.
For a nondegenerate orbit the bound passes to $C^2$ radial graphs
by smooth $C^2$ approximation preserving \eqref{eq:lin12},
persistence and local constancy of the index. The converse fails
even for smooth forms \cite{CE}. This index bound alone does not
determine the Floquet multipliers.
\end{remark}

\subsection{The role of the transverse Hessian}
Remove $D_u^2H_i\ge(\pi/5)I$ from \eqref{eq:geo1}, keeping the collar
and dynamical hypotheses. Each correction in \eqref{eq:geo2} is supported
on a fixed bounded annular region with $|z|\ge b>0$ where $2E(z)$ has
a uniform positive lower bound. On this region
\[
             D\F(z)[z]=2E(z)+O(\rho)>0
\]
for small $\rho$. Elsewhere $D\F(z)[z]=2E(z)>0$ for $z\ne0$. Thus $\Sig$
is a strictly star-shaped radial graph, meaning that the radial vector
is everywhere transverse and outward. Equations \eqref{eq:geo7}--\eqref{eq:geo10}
and the classification of the closed orbits still hold. This gives
a standard contact sphere without assuming geometric convexity.

At a point of \eqref{eq:geo3} write $z_i=r e^{2\pi\mathrm i t}$. For
a transverse vector $v$, hold the angle fixed and take an axial radial
component
\[
            \dot r=-\frac{\rho\langle\nabla_uH_i,v\rangle}{2\pi r}.
\]
The ambient vector $W=(\dot r\,e^{2\pi\mathrm i t},v)$ is tangent to
the level. Since a straight radial variation fixes $t$, the exact Euclidean
Hessian there satisfies
\[
  D^2(\pi a_i\F)[W,W]=D_u^2H_i[v,v]
              +\frac{\rho^2\langle\nabla_uH_i,v\rangle^2}{2\pi r^2}.
\]
A fixed negative transverse direction survives for small $\rho$. Shrinking
the tubes alone cannot establish positive curvature. The boundary of
a strictly convex body can also have zero normal curvature in some
direction, so the positive definite condition deserves its own proof.

If convexity is unnecessary, start at $H_0=Q_i$ with $Q_j^{\rm cut}=2^j$
as the successive period thresholds. The initial hypothesis for periods
below one is empty, and $Q_i$ has only the origin as a periodic point.
Its return avoids $+1$ by irrationality. The window $[1,2)$ satisfies
Lemma~\ref{lem:localize} with $q=1$ and $N=2$. Apply
Lemma~\ref{lem:linear} to each two-dimensional block at zero and
localize the direct sum with a common radial cutoff. Each block
ends negative hyperbolic since $\det(I-M)$ stays positive along
that path. The coordinate disks are preserved by evenness in every
plane. Protect the origin thereafter and use the induction of
Section~\ref{sec:limit} from cutoff two onward. The disk argument of
Lemma~\ref{lem:planarperiods} again yields every minimal period.
The full $C^2$ cost remains summable because $\sum_{j\ge0}\pi/2^j=2\pi$.
The displacement tolerances still exclude limiting periodic points
that were absent at finite stages. This route dispenses with the special
low-period model while retaining the other local lemmas. It provides
no positive spatial Hessian estimate or increase in regularity.

\begin{example}\label{ex:shear}
Start with the hypersurface constructed in Section~\ref{sec:contact}. We can introduce
a negative principal curvature without changing the periods or transverse
spectra. The following symplectic change of embedding leaves the characteristic
curves in bijection and preserves their actions.

Write $z_j=x_j+\mathrm i y_j$. Choose $z^*$ with every $x_j=0$, $y_1^*=\sqrt{a_1/2}$,
$y_2^*=\sqrt{a_2/2}$ and other $y_j=0$. This point lies on the unmodified
ellipsoid outside the tubes for small $\rho$. Both $e_{x_1}$ and $e_{x_2}$
are tangent. Fix $L>1/y_1^*$ and a smooth compactly supported cutoff
$\chi$ equal to one near zero. Put
\[
   g_\eps(s)=\tfrac12 Ls^2\chi(s/\eps),\qquad
   S_\eps(x,y)=(x,y+g_\eps(x_1)e_1).
\]
Here $e_1$ is the first coordinate vector of the $y$-space. This shear
is symplectic, fixes zero and is $C^1$ close to the identity as $\eps\to0$.
Its second derivative at $z^*$ stays large. In fact $g_\eps(0)=g_\eps'(0)=0$
and $g_\eps''(0)=L$.

The new equation is $\widetilde F=\F\circ S_\eps^{-1}=1$. At $z^*$
the tangent plane and normal are unchanged. Direct differentiation
yields
\[
  \widetilde F_{x_1x_1}(z^*)=\frac{2}{a_1}(1-y_1^* L)<0,\qquad
  \widetilde F_{x_2x_2}(z^*)=\frac{2}{a_2}>0 .
\]
Thus the new second fundamental form is indefinite. The surface remains
a transverse radial graph by $C^1$ closeness. Indeed radial transversality
stays outward, the origin remains inside, and a ray cannot cross the
boundary twice with every crossing outward.

The shear sends the characteristic line field to that of the new surface.
Orientation is preserved for small $\eps$ by closeness. Hence it conjugates
first-return maps on transported sections, including their derivatives
at periodic points. Furthermore
\[
 S_\eps^*\lambda_0-\lambda_0
    =d\left(\tfrac12 x_1g_\eps(x_1)-\int_0^{x_1}g_\eps(s)\,ds\right).
\]
All closed actions, hence Reeb periods, agree. This example concerns
Euclidean curvature of an embedding. The original geometric realization
on a convex hypersurface still exists. Thus a change of curvature in the chosen embedding alone
says nothing about intrinsic dynamical convexity.
\end{example}

\subsection{Regularity of the Legendre map}
A nonconvex fiber cannot be the unit co-ball of a norm. Even convexity
with zero curvature may be insufficient for regular Legendre duality.
For example, the smooth slit-space norm $(p_1^4+p_2^4)^{1/4}$ has degenerate
energy Hessian on a coordinate axis. Its dual $\ell^{4/3}$ norm is
not $C^2$ there. Neither \eqref{eq:geo11} nor \eqref{eq:geo12} imposes
a sign on flag curvature.

\begin{lemma}
Let $E$ be positive, $C^2$ and homogeneous of degree two on
a punctured real vector space of dimension at least two. If
$D^2E$ is nonsingular everywhere there, it is positive definite
everywhere.
\end{lemma}
\begin{proof}
Minimize $E$ on an auxiliary Euclidean unit sphere at $v$. Euler's
identity gives $\nabla E(v)=2E(v)v$. The second derivative test on
the sphere gives $D^2E(v)[u,u]\ge2E(v)|u|^2$ for $u\perp v$. The radial
entry is $2E(v)>0$ and the mixed entries vanish. The inertia is constant
on the connected punctured space.
\end{proof}
Thus requiring a nonsingular Legendre derivative at every nonzero
vector already forces strong convexity. In the proof of
Lemma~\ref{lem:vertical} only a uniform positive lower bound for
$D_y^2H[D_pw\,V,D_pw\,V]$ on unit vertical tangents was needed.
This observation can weaken the hypothesis on the model without
changing the criterion \eqref{eq:geo12} on the resulting co-sphere.

\begin{example}\label{ex:fibershear}
Start with the co-sphere of Theorem~\ref{th:existence}\textup{(ii)}. Let $G=0$ be
an outward defining equation. At a point $z_0$ choose a nonzero vertical
tangent $V$. In centered canonical coordinates choose a linear function
$\ell$ with
\[
          d\ell(V)=1,\qquad dG(X_\ell)=-d\ell(X_G)=1 .
\]
This is possible since $X_G$ has a nonzero base component by \eqref{eq:geo11},
whereas $V$ is vertical. Take a smooth cutoff $\chi$ equal to one near
zero, supported in a coordinate ball, and use the time-one Hamiltonian
map $\Psi$ generated by
\[
           K(z)=\tfrac{L}{6}\ell(z)^3\chi(z/\eps) .
\]
For fixed $L$ this map tends to the identity in $C^1$ since $D^2 K=O(L\eps)$.
Near zero $X_K=(L/2)\ell^2 X_\ell$, so $\Psi$ fixes zero, $D\Psi(0)=I$
and $D^2\Psi(0)[V,V]=L X_\ell$. Thus
\[
       D^2(G\circ\Psi^{-1})(0)[V,V]=D^2G(0)[V,V]-L .
\]
Choose $L$ large, then $\eps$ small. Take the support away from the
zero section. The image fails \eqref{eq:geo12} but retains \eqref{eq:geo11}
by compactness. Each positive fiber ray starts inside and can cross
only outward, hence meets the new surface exactly once. Its characteristic
curves and return maps are transported by $\Psi$. The resulting geometric
realization is a Reeb flow on a fiberwise nonconvex hypersurface. Classical Finsler
geodesic conclusions cannot be inferred for this new embedding.
\end{example}

\section*{Statements and declarations}
\subsection*{Use of generative AI}
ChatGPT (OpenAI) was used during the development and preparation of this
manuscript to explore mathematical constructions, formulate and expand
arguments, assist in checking proofs and references, and revise the
exposition and terminology. 
The author is responsible for verifying all AI-assisted arguments and references and for  the final manuscript.

\end{document}